\documentclass[11pt,a4paper,reqno]{amsart}
\usepackage[T1]{fontenc}
\usepackage{lmodern}
\usepackage{amssymb,mathtools}
\usepackage{enumitem}
\setlist[enumerate,1]{label=\textup{(\roman*)}}
\usepackage{xcolor}
\usepackage[unicode,bookmarksnumbered,colorlinks,linkcolor=blue,citecolor=blue,urlcolor=black]{hyperref}
\makeatletter
\g@addto@macro\@citestyle{\color{blue}}
\makeatother
\newcommand{\refpart}[1]{\textup{\textcolor{blue}{#1}}}
\renewcommand{\eqref}[1]{\textcolor{blue}{\textup{(\ref{#1})}}}
\allowdisplaybreaks[2]
\numberwithin{equation}{section}
\newtheorem{theorem}{Theorem}[section]
\newtheorem*{maintheorem}{Main Theorem}
\newtheorem{keytheorem}{Theorem}

\newtheorem{lemma}[theorem]{Lemma}
\newtheorem{proposition}[theorem]{Proposition}
\newtheorem{corollary}[theorem]{Corollary}
\theoremstyle{definition}
\newtheorem{remark}[theorem]{Remark}
\newtheorem*{fact}{Fact}
\theoremstyle{plain}
\hypersetup{pdftitle={Dimensions and spectra of graphs of Weierstrass-type functions},
            pdfauthor={Peizhi Liu}}
\title[Dimensions and spectra of Weierstrass graphs]{Dimensions of graphs of Weierstrass-type functions}
\author{Peizhi Liu}
\address{School of Mathematics and Statistics, Nanjing University of Science and Technology,
  Nanjing 210094, China}
\email{liupeizhi@njust.edu.cn}

\date{}
\begin{document}

\begin{abstract}
Let $\phi\colon\mathbb R\to\mathbb R$ be real analytic of period one.
For every real $b>1$ and $b^{-1}<\lambda<1$, we prove that the graph of
\[
 W(x)=\sum_{n=0}^{\infty}\lambda^n\phi(b^nx)
\]
has Hausdorff and Assouad dimensions equal to $2+\log_b\lambda$
and lower dimension one on every bounded interval of positive length
unless $W$ is real analytic. We also determine the Assouad and lower spectra.
\end{abstract}
\maketitle

\tableofcontents

\section{Introduction}\label{sec:intro}
\addtocontents{toc}{\protect\setcounter{tocdepth}{1}}

We consider the Weierstrass-type function
\begin{equation}
 W(x)=W^\phi_{\lambda,b}(x)=\sum_{n=0}^\infty\lambda^n\phi(b^nx),
 \qquad x\in\mathbb R,
\end{equation}
where $b>1$, $b^{-1}<\lambda<1$, and $\phi\colon\mathbb R\to\mathbb R$
is real analytic of period one. We assume throughout that
$W$ is not globally Lipschitz. For a bounded interval $I$ of positive
length, put
\[
 \Gamma_I=\{(x,W(x)):x\in I\},\qquad
 \alpha=-\log_b\lambda,\qquad D=2-\alpha.
\]
For $\phi(x)=\cos(2\pi x)$, $W$ is the classical Weierstrass function,
which is continuous and nowhere differentiable~\cite{hardy1916}.
The geometric study of these and related graphs goes back to Besicovitch and
Ursell~\cite{besicovitchursell1937}. In the classical case,
Mandelbrot's 1977 conjecture~\cite{mandelbrot1977} that
$\dim_{\mathrm H}\Gamma_I=D$ remained open for decades
(see, e.g., \cite{hunt1998,mandelbrot1982,mauldinwilliams1986}).
The local geometry of the graph presents further challenges.
Of particular interest are its Assouad and lower
dimensions~\cite[Question~17.11.1]{fraser}.

In this paper we settle the dimension problem for graphs of
Weierstrass-type functions.

\begin{maintheorem}
Suppose that $W$ is not real analytic.
For every bounded interval $I$ of positive length and every $0<\theta<1$,
\[
 1=\dim_{\mathrm L}\Gamma_I<\dim_{\mathrm H}\Gamma_I
 =\dim_{\mathrm A}\Gamma_I=\dim_{\mathrm A}^\theta\Gamma_I=D
\]
and
\[
 \dim_{\mathrm L}^\theta\Gamma_I=
 \begin{cases}
  \frac{D-\theta/\alpha}{1-\theta},&0<\theta<\alpha,\\
  1,&\alpha\le\theta<1.
 \end{cases}
\]
\end{maintheorem}

Here $\dim_{\mathrm H}$, $\dim_{\mathrm P}$ and
$\dim_{\mathrm B}$ denote the Hausdorff, packing and box
dimensions, respectively~\cite{falconer},
$\dim_{\mathrm A}$ and $\dim_{\mathrm L}$ the Assouad
and lower dimensions~\cite{fraser}, and
$\dim_{\mathrm A}^\theta$ and $\dim_{\mathrm L}^\theta$
the corresponding spectra~\cite{fraseryu}.

\begin{remark}\leavevmode
\begin{enumerate}
\item Hu and Lau~\cite{hulau1993} proved that
\[
 \dim_{\mathrm P}\Gamma_I=\dim_{\mathrm B}\Gamma_I=D.
\]
The author proved $\dim_{\mathrm H}\Gamma_I=D$ in~\cite{liu},
whose introduction gives a detailed historical account of the
Hausdorff dimension problem for graphs of Weierstrass-type
functions.
Here we give a different proof.

\item The lower and Assouad dimensions describe the graph at its
sparsest and densest, respectively.
The oscillation of $W$ on every sufficiently short interval $J$
is comparable to $|J|^\alpha$~\cite[Theorem~4.1]{hulau1993}.
This uniformity might suggest
\[
 \dim_{\mathrm L}\Gamma_I=D=\dim_{\mathrm A}\Gamma_I.
\]
The natural scaling of the graph is highly anisotropic.
One might therefore expect substantial variations in its
local geometry (cf.~\cite[Corollary~2.14]{fraser2014},
\cite{frasertodd} and the discussion in~\cite[Section~1]{garitsis}),
leading to
\[
 \dim_{\mathrm L}\Gamma_I<D<\dim_{\mathrm A}\Gamma_I.
\]
Surprisingly, we prove that neither alternative holds.
\end{enumerate}
\end{remark}

\subsection*{Zero sets of increments}
The geometry of the graph depends on how often $W$ returns to a given height at small scales.
To study these returns, we use the bilateral increments
(see Mauldin and Williams~\cite{mauldinwilliams1986}
and, for the zero-phase case, Hu and Lau~\cite[(1.3)]{hulau1993}).
The phase space is the compact group
$K_b=\overline{\mathbf q_b(\mathbb R)}\subset(\mathbb R/\mathbb Z)^{\mathbb Z}$,
where $\mathbf q_b(u)=(b^ju\bmod1)_{j\in\mathbb Z}$.
For $z\in K_b$, define the bilateral increment
\[
 \Delta_z(u)=\sum_{j\in\mathbb Z}\lambda^j
 \bigl(\phi(z_j+b^ju)-\phi(z_j)\bigr),
 \qquad u\in\mathbb R.
\]
Put
\[
 Z_z=\{u\in[-1,1]:\Delta_z(u)=0\},\qquad
 K_b^+=\{z\in K_b:\Delta_z\geq0\text{ on }\mathbb R\}.
\]
Then
\[
 W(x+b^{-n}u)-W(x)
 =\lambda^n\Delta_{\mathbf q_b(b^nx)}(u)+O(b^{-n})
 \qquad (|u|\leq1).
\]

In Section~\ref{phys:chapter} we establish the following geometric results.

\begin{theorem}\label{thm:graph-dimensions}
Let $\phi\colon\mathbb R\to\mathbb R$ be Lipschitz of period one.
Suppose that $W$ is not globally Lipschitz.
For every bounded interval $I$ of positive length and every $0<\theta<1$,
\begin{align*}
 &\dim_{\mathrm A}\Gamma_I=1+\max_{z\in K_b}\dim_{\mathrm H}Z_z,\\[4pt]
 &\dim_{\mathrm L}\Gamma_I\le1+\inf_{z\in K_b}\dim_{\mathrm H}Z_z,\\[4pt]
 &\dim_{\mathrm H}\Gamma_I\ge1+\frac{1-\alpha}{\alpha}
 \left(1-\max_{z\in K_b}\dim_{\mathrm H}Z_z\right),\\[6pt]
 D\le{}&\dim_{\mathrm A}^\theta\Gamma_I
 \le\ell_\theta+c_\theta\max_{z\in K_b}\dim_{\mathrm H}Z_z,\\[4pt]
 \ell_\theta\le{}&\dim_{\mathrm L}^\theta\Gamma_I
 \le\ell_\theta+c_\theta\max_{z\in K_b^+}\dim_{\mathrm H}Z_z,
\end{align*}
where
\[
 c_\theta=\min\left\{1,\frac{(1-\alpha)\theta}{\alpha(1-\theta)}\right\},
 \qquad \ell_\theta=D-(1-\alpha)c_\theta.
\]
\end{theorem}

Thus the proof of the Main Theorem reduces to showing that, for
real analytic $\phi$,
\[
 \max_{z\in K_b}\dim_{\mathrm H}Z_z=1-\alpha,\qquad
 \max_{z\in K_b^+}\dim_{\mathrm H}Z_z=0.
\]

A crucial feature of the bilateral increments is that their scaling
relation is \emph{exact}. Let $T\colon K_b\to K_b$ be the shift
$(Tz)_j=z_{j+1}$. For every $z\in K_b$, $x\in\mathbb R$ and $n\in\mathbb Z$,
\[
 \Delta_z(x+b^{-n}u)-\Delta_z(x)
 =\lambda^n\Delta_{T^n(z+\mathbf q_b(x))}(u).
\]
This scaling identity leads to a variational principle for the maximal
Hausdorff dimension of the zero sets $Z_z$.

\subsection*{A variational principle and conditional dimensions}

Let $\mathcal M_T(K)$ denote the set of $T$-invariant Borel
probability measures on $K$.
For $z\in K_b$, let $x\in[0,1)$ be the representative of $z_0$
and put
\[
 w=z-\mathbf q_b(x),\qquad V=\Delta_w(x).
\]

For ergodic $\nu\in\mathcal M_T(K_b)$, write
\[
 \nu_w=\operatorname{Law}_\nu(x\mid w),\qquad
 \nu_{w,V}=\operatorname{Law}_\nu(x\mid w,V).
\]
By Proposition~\ref{prop:conditional-dimensions}, the measures
$\nu_w$, $\nu_{w,V}$ and $(\Delta_w)_*\nu_w$ are almost surely
exact dimensional, with constant dimensions
\[
 d_\nu=\dim_{\mathrm H}\nu_w,\qquad
 e_\nu=\dim_{\mathrm H}\nu_{w,V},\qquad
 \gamma_\nu=\dim_{\mathrm H}\bigl((\Delta_w)_*\nu_w\bigr).
\]
For general $\nu\in\mathcal M_T(K_b)$ with ergodic decomposition
$\nu=\int\eta\,\mathrm d\kappa(\eta)$, put
\[
 d_\nu=\int d_\eta\,\mathrm d\kappa(\eta),\qquad
 e_\nu=\int e_\eta\,\mathrm d\kappa(\eta).
\]

\begin{keytheorem}[Variational principle]\label{thm:geometric-variational}
Let $\phi$ be Lipschitz of period one. For $K=K_b$ or $K_b^+$,
\[
 \max_{z\in K}\dim_{\mathrm H}Z_z
 =\max_{\nu\in\mathcal M_T(K)}e_\nu
 =\max_{\substack{\nu\in\mathcal M_T(K)\\ \nu\ \mathrm{ergodic}}}e_\nu.
\]
\end{keytheorem}

For Lipschitz $\phi$ and every ergodic $\nu\in\mathcal M_T(K_b)$,
the entropy formulas \eqref{eq:tr-rates} give
\[
 d_\nu=e_\nu+\alpha\gamma_\nu.
\]
Since $\gamma_\nu\leq1$, we have
\[
 e_\nu\geq\max\{0,d_\nu-\alpha\}.
\]
For real analytic $\phi$, equality always holds.

\begin{keytheorem}[A conditional dimension formula]\label{thm:sharp}
Let $\phi$ be real analytic of period one. For every ergodic
$\nu\in\mathcal M_T(K_b)$,
\[
 e_\nu=\max\{0,d_\nu-\alpha\}.
\]
\end{keytheorem}

By Theorems~\ref{thm:graph-dimensions},
\ref{thm:geometric-variational} and~\ref{thm:sharp},
\[
 \max_{\nu\in\mathcal M_T(K_b)}e_\nu=1-\alpha.
\]
The Main Theorem follows (see Section~\ref{sec:bands}).

Let $m_b$ be Haar probability on $K_b$ and $\widehat K_b$ its character
group. For $\nu\in\mathcal M_T(K_b)$, put
\[
 M(\nu)=\sup_{\substack{\chi\in\widehat K_b\\ \chi\ne1}}
 \left|\int\chi\,\mathrm d\nu\right|.
\]
Equivalently, $M(\nu)$ is the operator norm of convolution
by $\nu$ on the mean-zero subspace of $L^2(K_b,m_b)$.

\begin{keytheorem}[Rigidity and sharp stability]\label{thm:C}
Let $\phi$ be real analytic of period~one. Then $m_b$ is the unique
maximizer of $e_\nu$ over $\mathcal M_T(K_b)$, and
\begin{equation}\label{eq:optimal}
 \sup_{\substack{\nu\in\mathcal M_T(K_b)\\ M(\nu)\ge t}}e_\nu
 =1-\alpha-\frac{t^2}{\log b}+o(t^2)
 \qquad(t\downarrow0).
\end{equation}
\end{keytheorem}

\addtocontents{toc}{\protect\setcounter{tocdepth}{2}}
\section{Graph dimensions and zero sets of increments}\label{phys:chapter}

In this section $\phi$ is Lipschitz of period one unless
otherwise stated.
Balls are closed unless otherwise specified.
We write $|E|$ for Lebesgue measure and $\#E$ for cardinality.
All logarithms are natural unless otherwise indicated.
We write $A\lesssim B$ or $B\gtrsim A$ if $A\le CB$ for a constant
$C>0$ independent of the variables under consideration, and
$A\asymp B$ if $A\lesssim B\lesssim A$.

For a nonempty bounded set $E\subset\mathbb R^d$, let $N_r(E)$
be the least number of closed balls of radius $r$ in the maximum
norm needed to cover $E$. For $0<r<R$, put
\[
 N_{r,R}^{\max}(E)=\sup_{\xi\in E}N_r(E\cap B(\xi,R)),\qquad
 N_{r,R}^{\min}(E)=\inf_{\xi\in E}N_r(E\cap B(\xi,R)).
\]

\subsection{Thin bands and zero sets}
For an interval $J$, write
$\operatorname{osc}_J W=\sup_{x,y\in J}|W(x)-W(y)|$.
By Kaplan, Mallet-Paret and Yorke~\cite{kaplan1984} and
Hu and Lau~\cite[Theorem~4.1]{hulau1993},
there exists $\ell_{\mathrm{osc}}>0$ such that
\begin{equation}\label{eq:osc-W}
 \operatorname{osc}_J W\asymp |J|^\alpha
 \qquad(0<|J|\le\ell_{\mathrm{osc}}).
\end{equation}

To describe the graph at horizontal scale $b^{-n}$ and vertical scale
$\lambda^n$, we use the bilateral increments. Write $\mathbb T=\mathbb R/\mathbb Z$ and
let $\|t\|_{\mathbb T}$ denote the distance from $t$ to the nearest
integer. Recall that
\[
 \begin{gathered}
 \mathbf q_b(t)=(b^jt\bmod1)_{j\in\mathbb Z},\qquad
 (Tz)_j=z_{j+1},\\
 K_b=\overline{\mathbf q_b(\mathbb R)}\subset\mathbb T^{\mathbb Z},\qquad
 K_b^+=\{z\in K_b:\Delta_z\ge0\text{ on }\mathbb R\}.
 \end{gathered}
\]
For $z\in K_b$ and $u\in\mathbb R$, put
\begin{equation}\label{tr:definc}
 \Delta_z(u)=\sum_{j\in\mathbb Z}\lambda^j
 \bigl(\phi(z_j+b^ju)-\phi(z_j)\bigr).
\end{equation}
The series converges locally uniformly in $(z,u)$. When the generator
needs to be specified, we write $W^\phi$ and $\Delta_z^\phi$.
Write
\[
 Z_z=\{u\in[-1,1]:\Delta_z(u)=0\}
\]
and put
\[
 \beta=\sup_{z\in K_b}\dim_{\mathrm H}Z_z,\qquad
 \beta_+=\sup_{z\in K_b^+}\dim_{\mathrm H}Z_z.
\]

Reindexing \eqref{tr:definc} gives
\begin{equation}\label{phys:recenter-all}
 \Delta_z(x+b^{-n}u)-\Delta_z(x)
 =\lambda^n\Delta_{T^n(z+\mathbf q_b(x))}(u)
 \qquad(n\in\mathbb Z).
\end{equation}
By continuity and \eqref{phys:recenter-all} with $x=0$,
$K_b^+$ is a compact $T$-invariant subset of $K_b$.
Choosing $n$ with $1\le b^n|u-v|<b$ for $u\ne v$ and using
boundedness of $\Delta_z(t)$ on $K_b\times[-b,b]$, we obtain
\begin{equation}
 \sup_{z\in K_b}|\Delta_z(u)-\Delta_z(v)|\lesssim |u-v|^\alpha.
\end{equation}
The terms with $j<0$ in \eqref{tr:definc} give
\[
 \operatorname{Lip}(\Delta_0-W)
 \le\frac{\operatorname{Lip}(\phi)}{b\lambda-1}.
\]
Hence \eqref{phys:recenter-all} with $z=0$ gives, for each $K>0$,
\begin{equation}\label{eq:graph-rescale}
 W(x+b^{-n}u)-W(x)
 =\lambda^n\Delta_{\mathbf q_b(b^nx)}(u)+O_K(b^{-n})
 \qquad(|u|\le K).
\end{equation}
To see that $K_b^+\ne\varnothing$, choose
$x_n\in\mathbb R$ with $W(x_n)\le\inf_{\mathbb R}W+b^{-n}$.
Since $b\lambda>1$, \eqref{eq:graph-rescale} implies that
every limit point of $(\mathbf q_b(b^nx_n))_{n\ge1}$
belongs to $K_b^+$.

\begin{fact}[Invariance under Lipschitz perturbations]
For any two Lipschitz functions $\phi,\psi$ of period one,
\begin{equation}\label{eq:vanishing-increments}
 \begin{aligned}
 W^\phi-W^\psi\text{ is globally Lipschitz}
 &\iff \Delta_0^\phi=\Delta_0^\psi\\
 &\iff \Delta_z^\phi=\Delta_z^\psi\quad\text{for all }z\in K_b.
 \end{aligned}
\end{equation}
\end{fact}

\begin{proof}
By linearity it suffices to take $\psi=0$.
Since $\Delta_0-W$ is Lipschitz, $W$ is globally Lipschitz if and
only if $\Delta_0$ is. In this case \eqref{phys:recenter-all} gives
\[
 |\Delta_0(u)|=\lambda^{-n}|\Delta_0(b^{-n}u)|
 \le (b\lambda)^{-n}\operatorname{Lip}(\Delta_0)|u|\longrightarrow0.
\]
Thus $\Delta_0\equiv0$. By \eqref{phys:recenter-all} with $n=0$,
\[
 \Delta_{\mathbf q_b(x)}(u)=\Delta_0(x+u)-\Delta_0(x)=0.
\]
The conclusion follows by density of $\mathbf q_b(\mathbb R)$ in
$K_b$ and continuity in $z$.
\end{proof}

We now relate the covering numbers of thin bands to the
Hausdorff dimensions of the zero sets $Z_z$.

\begin{lemma}\label{lem:thin-bands}
Let $p>0$. Consider a sequence $(f,J,v,s)$ with $f=W$ or
$f=\Delta_y$ for some $y\in K_b$, $J$ a closed interval,
$v\in\mathbb R$ and $0<s<R=|J|\le2$. Suppose that
\[
 R/s\longrightarrow\infty,\qquad
 N_s\{t\in J:|f(t)-v|\le s^\alpha\}\ge(R/s)^{p-o(1)}.
\]
Then $Z_z$ supports a $p$-Frostman probability measure for some $z\in K_b$.
If $v=\min_J f$ throughout the sequence, $z$ may be chosen in $K_b^+$.
\end{lemma}

\begin{proof}
Put $Q=R/s$. Let $E$ be a maximal $s$-separated subset of
$\{t\in J:|f(t)-v|\le s^\alpha\}$ and choose $p'>0$ with $p'\to p$ and
$\#E\ge Q^{p'}(\log Q)^{3}$.

For $r=2^{-j}R$, $1\le j\le\log_2 Q$, partition
$\{t\in J:r/2\le\operatorname{dist}(t,\partial J)\le r\}$ into
$O_b(\log Q)$ intervals $L$ satisfying
\[
 b(\log Q)|L|\le\operatorname{dist}(L,\partial J).
\]
Together these $O_b((\log Q)^2)$ intervals cover all but at most
two points of $E$.
With $L_k$ a maximizer over all subintervals of $J$ subject to this bound,
\[
 \begin{aligned}
 1+\frac{|L_k|}{s}
 \ge\max_L\frac{\#(E\cap L)}{(1+|L|/s)^{p'}}
 \gtrsim_b\frac{\#E}{Q^{p'}(\log Q)^2}
 \ge\log Q\longrightarrow\infty.
 \end{aligned}
\]

Choose $x_k\in E_k:=E\cap L_k$ and $|L_k|\le R_k=b^{-n_k}<b|L_k|$.
Then $R_k\to0$, $s/R_k\to0$ and
$L_k\subset B(x_k,R_k)\subset B(x_k,R_k\log Q)\subset J$.
Along a subsequence, with $y=0$ for $f=W$,
\[
 \rho_k:=\frac1{\#E_k}\sum_{t\in E_k}\delta_{(t-x_k)/R_k}
 \xrightarrow{\mathrm w}\rho,\qquad
 z_k:=T^{n_k}(y+\mathbf q_b(x_k))\longrightarrow z.
\]
For an open interval $U$, maximality applied to $L_k\cap(x_k+R_kU)$ gives
\[
 \rho(U)\le\liminf_k\frac{\#(E_k\cap(x_k+R_kU))}{\#E_k}
 \le\liminf_k\left(\frac{s+R_k|U|}{s+|L_k|}\right)^{p'}
 \le(b|U|)^p.
\]
By \eqref{phys:recenter-all} and \eqref{eq:graph-rescale}, uniformly on $[-K,K]$ for each $K>0$,
\[
 \begin{aligned}
 &g_k(u):=\frac{f(x_k+R_ku)-v}{R_k^\alpha}
 =\Delta_{z_k}(u)+O_{K}\bigl(R_k^{1-\alpha}+(s/R_k)^\alpha\bigr)
 \longrightarrow\Delta_z(u),\\
 &\int|\Delta_z|\,\mathrm d\rho
 =\lim_k\int|g_k|\,\mathrm d\rho_k
 \le\lim_k(s/R_k)^\alpha=0.
 \end{aligned}
\]
Hence $\rho(Z_z)=1$. If $v=\min_J f$, $g_k(u)\ge0$ for $|u|\le\log Q$,
so~$z\in K_b^+$.
\end{proof}

\begin{corollary}\label{cor:thin-bands}
We have $\beta\ge1-\alpha$. For $(K,p)=(K_b,\beta)$ or $(K_b^+,\beta_+)$,
there exists $z\in K$ such that $Z_z$ supports a $p$-Frostman
probability measure. In particular, the suprema defining $\beta$ and
$\beta_+$ are attained.

For an interval $J$ and $0<s\le R=|J|\le2$, write
\[
 E_s(v)=\{t\in J:|W(t)-v|\le s^\alpha\}\qquad(v\in\mathbb R).
\]
With the convention $N_s(\varnothing)=0$, we have for every $\varepsilon>0$
\begin{equation}\label{eq:level-cover}
 \begin{aligned}
 &\left(\frac R s\right)^{1-\alpha}
 \lesssim\sup_{v\in\mathbb R}N_s(E_s(v))
 \lesssim_\varepsilon\left(\frac R s\right)^{\beta+\varepsilon},\\
 &N_s(E_s(\inf_J W))
 \lesssim_\varepsilon\left(\frac R s\right)^{\beta_++\varepsilon}.
 \end{aligned}
\end{equation}
\end{corollary}

\begin{proof}
If $p=0$, take $\delta_0$ on any $Z_z$ with $z\in K$. Otherwise,
choose $y_k\in K$ with $\dim_{\mathrm H}Z_{y_k}>p-1/k$
and then $s_k\downarrow0$ such that
\[
 N_{s_k}\{t\in[-1,1]:|\Delta_{y_k}(t)|\le s_k^\alpha\}
 \ge N_{s_k}(Z_{y_k})\ge (2/s_k)^{p-1/k}.
\]
Lemma~\ref{lem:thin-bands} with $f=\Delta_{y_k}$, $J=[-1,1]$ and $v=0$
gives a $p$-Frostman probability measure on some $Z_z$ with $z\in K$,
since $v=\min_J f$ when $K=K_b^+$. Thus $\dim_{\mathrm H}Z_z=p$.

Covering $W(J)$ by balls of radius $s^\alpha$ and using
the $\alpha$-H\"older continuity of $W$, we obtain
\[
 \sup_{v\in\mathbb R}N_s(E_s(v))
 \ge\frac{N_s(J)}{N_{s^\alpha}(W(J))}
 \gtrsim\left(\frac R s\right)^{1-\alpha}.
\]
For $J=[0,1]$ and $s\downarrow0$, the lower bound gives
$\beta\ge1-\alpha$ by Lemma~\ref{lem:thin-bands} with $p=1-\alpha$.

For both upper bounds we may take $J$ closed by continuity.
Suppose one of them fails for some $\varepsilon>0$ and let
$(K,p)$ be the corresponding pair. Since $N_s(J)\lesssim R/s$,
there is a sequence with $R/s\to\infty$ and
\[
 N_s(E_s(v))\ge(R/s)^{p+\varepsilon},
\]
where $v=\min_J W$ in the second case.
Lemma~\ref{lem:thin-bands} gives $\dim_{\mathrm H}Z_z\ge p+\varepsilon$
for some $z\in K$, a contradiction.
\end{proof}

For a bounded interval $I$
of positive length, $x\in I$ and $0<R^{1/\alpha}\le s\le R<1$, put
\[
 \begin{aligned}
 &E_{R,s}(x)=\{t\in I\cap[x-R,x+R]:|W(t)-W(x)|\le s^\alpha\},\\
 &\nu_I=(t\mapsto(t,W(t)))_*
 \left(\frac{\mathbf1_I(t)}{|I|}\,\mathrm dt\right).
 \end{aligned}
\]

\begin{remark}\label{rem:graph-mass}
If $\dim_{\mathrm H}Z_z\le d$ for all $z\in K_b$, then for
$\xi=(x,W(x))$, $s=R^{1/\alpha}$ and $\varepsilon>0$,
\eqref{eq:level-cover} on $[x-R,x+R]$ gives
\begin{equation}
 \begin{aligned}
 |I|\nu_I(B(\xi,R))
 &=|E_{R,s}(x)|\le 2sN_s(E_{R,s}(x))\\
 &\lesssim_\varepsilon s\left(\frac R s\right)^{d+\varepsilon}
 =R^{1+(1/\alpha-1)(1-d-\varepsilon)}.
 \end{aligned}
\end{equation}
\end{remark}

\subsection{Local covering estimates and the proof of Theorem~\ref*{thm:graph-dimensions}}

We use the following elementary covering estimates.

\begin{lemma}\label{lem:strip-cover}\leavevmode
\begin{enumerate}
\item For every interval $J\subseteq I$ of positive length and
$0<r\le\ell_{\mathrm{osc}}$ (see \eqref{eq:osc-W}),
\begin{equation}
 N_r(\Gamma_J)\asymp m+\frac{|J|^\alpha}r m^{1-\alpha},
 \qquad m=\lceil |J|/r\rceil.
\end{equation}
\item For $\xi=(x,W(x))\in\Gamma_I$, $0<r<R$ with $R$ sufficiently small
and $s=\max\{r,R^{1/\alpha}\}$,
\begin{equation}\label{eq:strip-cover}
 N_r(\Gamma_I\cap B(\xi,R))
 \lesssim \frac Rr\left(\frac sr\right)^{1-\alpha}N_s(E_{R,s}(x))
 \lesssim N_{r,R}^{\max}(\Gamma_I).
\end{equation}
\end{enumerate}
\end{lemma}

\begin{proof}
\textup{(i)} Divide $J$ into $m$ equal intervals $J_i$.
Each $r$-ball meets $O(1)$ strips $J_i\times\mathbb R$, so by
continuity and \eqref{eq:osc-W},
\[
 N_r(\Gamma_J)
 \asymp\sum_{i=1}^m\left(1+\frac{\operatorname{osc}_{J_i}W}{r}\right)
 \asymp m+\frac{|J|^\alpha}{r}m^{1-\alpha}.
\]

\textup{(ii)} Let $F$ be a maximal $5s$-separated subset of $E_{R,s}(x)$.
For $t\in F$ choose an interval $J_t\subseteq I$ of length $s$ containing $t$.
The $B(t,5s)$ cover the horizontal projection of $\Gamma_I\cap B(\xi,R)$,
and the $J_t$ are $3s$-separated. By \eqref{eq:osc-W} and \textup{(i)},
\begin{align*}
 N_r(\Gamma_I\cap B(\xi,R))
 &\lesssim \#F\,\frac sr\frac{\min\{R,r^\alpha\}}r
 \asymp \frac Rr\left(\frac sr\right)^{1-\alpha}N_s(E_{R,s}(x))\\
 &\asymp\frac R{s^\alpha}\sum_{t\in F}N_r(\Gamma_{J_t})
 =\frac R{s^\alpha}N_r\left(\bigcup_{t\in F}\Gamma_{J_t}\right)\\
 &\lesssim N_{r,R}^{\max}(\Gamma_I).
\end{align*}
\end{proof}

\begin{proposition}\label{prop:extremal-covers}
For $\varepsilon>0$ and $0<r<R$ with $R$ sufficiently small,
\begin{align}
 &1\lesssim\frac{N_{r,R}^{\max}(\Gamma_I)}{(R/r)^D}
 \lesssim_\varepsilon\left(\frac R{r_*}\right)^{\beta-(1-\alpha)+\varepsilon},\\
 &1\lesssim\frac{N_{r,R}^{\min}(\Gamma_I)}{(R/r)(r_*/r)^{1-\alpha}}
 \lesssim_\varepsilon\left(\frac R{r_*}\right)^{\beta_++\varepsilon},
\end{align}
where $r_*=\max\{r,R^{1/\alpha}\}$.
\end{proposition}

\begin{proof}
Recentering a minimal $R/2$-cover of $\Gamma_I$ on the graph
and doubling the radii gives, by Lemma~\ref{lem:strip-cover}\,\refpart{(i)},
\[
 N_{r,R}^{\max}(\Gamma_I)
 \ge\frac{N_r(\Gamma_I)}{N_{R/2}(\Gamma_I)}
 \asymp\frac{|I|r^{-D}}{|I|R^{-D}}
 =\left(\frac Rr\right)^D.
\]
For each $\xi=(x,W(x))\in\Gamma_I$, choose $J\subseteq I$ containing $x$
with $|J|=cR^{1/\alpha}$. For sufficiently small $c>0$, \eqref{eq:osc-W} gives
$\Gamma_J\subset B(\xi,R)$, whence
\[
 \begin{aligned}
 N_r(\Gamma_I\cap B(\xi,R))
 &\ge N_r(\Gamma_J)
 \gtrsim\frac{|J|^\alpha}r\left\lceil\frac{|J|}r\right\rceil^{1-\alpha}\\
 &\asymp\frac Rr\max\left\{1,\frac{R^{1/\alpha}}r\right\}^{1-\alpha}
 =\frac Rr\left(\frac{r_*}r\right)^{1-\alpha}.
 \end{aligned}
\]

For the upper bounds, \eqref{eq:level-cover} on $[x-R,x+R]$ gives
\begin{equation}\label{eq:peak-projection}
 N_s(E_{R,s}(x))\lesssim_\varepsilon (R/s)^{d+\varepsilon}
 \qquad(R^{1/\alpha}\le s\le R)
\end{equation}
with $d=\beta$ for all $x\in I$.
By Lemma~\ref{lem:strip-cover}\,\refpart{(i)} and $D>1$, $W$ is nowhere
monotone and hence attains a local minimum in $\operatorname{int}I$.
At each such point $x_*$, the second bound in \eqref{eq:level-cover} gives
\eqref{eq:peak-projection} with $d=\beta_+$ for all sufficiently small $R$.

Lemma~\ref{lem:strip-cover}\,\refpart{(ii)} and \eqref{eq:peak-projection} with $s=r_*$
give
\begin{align*}
 N_r(\Gamma_I\cap B(\xi,R))
 &\lesssim_\varepsilon\left(\frac R{r_*}\right)^{d+\varepsilon}
 \frac Rr\left(\frac{r_*}r\right)^{1-\alpha}\\
 &=\left(\frac Rr\right)^D
 \left(\frac R{r_*}\right)^{d-(1-\alpha)+\varepsilon}.
\end{align*}
\end{proof}

\begin{lemma}\label{lem:projection-content}
Let $E\subset\mathbb R^2$ be bounded and $0<s<\dim_{\mathrm L}E-1$.
For every sufficiently small ball $B=B(\xi,R)$ centered on $E$
with $E\cap B$ compact,
\[
 \mathcal H^s_\infty\bigl(\pi_1(E\cap B)\bigr)\gtrsim_{E,s}R^s,
 \qquad \pi_i(x_1,x_2)=x_i.
\]
\end{lemma}

\begin{proof}
Fix $1+s<q<\dim_{\mathrm L}E$ and $\delta\in(0,1/8)$ sufficiently small.
Put $r=\delta R$ and $A=E\cap B(\xi,R/2)$. Choose balls
$B_j=B(\xi_j,r)\subset B$ with $\xi_j\in A$ so that
$\pi_1\xi_1,\ldots,\pi_1\xi_m$ form a maximal $4r$-separated subset
of $\pi_1 A$. Since $A\subseteq\pi_1 A\times\pi_2 A$ and $q<\dim_{\mathrm L}E$,
\[
 m\ge N_{4r}(\pi_1 A)
 \ge\frac{N_{4r}(A)}{N_{4r}(\pi_2 A)}
 \ge c_{E,q}\frac{\delta^{-q}}{\delta^{-1}}\ge\delta^{-s}.
\]

For open interval covers $\mathcal J$ of $\pi_1(E\cap B)$, put
\[
H_n(B)=\inf_{\#\mathcal J\le n}\sum_{J\in\mathcal J}|J|^s.
\]
If $\#\mathcal J\le n$ and $\max_{J\in\mathcal J}|J|<r$, the $m\ge2$ sets
$\pi_1(E\cap B_j)$, being $2r$-separated, are covered by disjoint
subfamilies of size at most $n-1$. Induction from $H_0=+\infty$ gives
\[
 \begin{aligned}
 H_n(B)\ge\min\left\{r^s,\sum_{j=1}^m H_{n-1}(B_j)\right\}
 \ge\min\{r^s,m(\delta r)^s\}=r^s=(\delta R)^s.
 \end{aligned}
\]
By compactness, $H_n(B)\downarrow\mathcal H^s_\infty(\pi_1(E\cap B))$.
\end{proof}

\begin{proof}[Proof of Theorem~\ref{thm:graph-dimensions}]
Since $\beta\ge1-\alpha$ and $r_*\ge r$,
Proposition~\ref{prop:extremal-covers} gives
$\dim_{\mathrm A}\Gamma_I\le1+\beta$.
The bounds for the Assouad and lower spectra follow from
the same proposition by taking $r=R^{1/\theta}$ and noting
that $R/r_*=(R/r)^{c_\theta}$.
The Hausdorff dimension bound follows from
Remark~\ref{rem:graph-mass} with $d=\beta$
and the mass distribution principle.

It remains to prove that for every $z\in K_b$,
\[
 \dim_{\mathrm L}\Gamma_I\le1+\dim_{\mathrm H}Z_z
 \le\dim_{\mathrm A}\Gamma_I.
\]
Fix $z\in K_b$. For each open $U\ni z$, finitely many translates
$U-\mathbf q_b(u)$ cover $K_b$, so $\mathbf q_b^{-1}(U)$ is relatively
dense. Choose $R=b^{-k}\downarrow0$ and $x=x_R$ with $B(x,R)\subset I$
and $\mathbf q_b(x/R)\to z$.

Put $\xi=(x,W(x))$ and $F_R=(\pi_1(\Gamma_I\cap B(\xi,R))-x)/R$.
On $[-1,1]$ let $g_R(u)=R^{-\alpha}(W(x+Ru)-W(x))$.
By \eqref{eq:graph-rescale} and uniform continuity,
$\varepsilon_R:=\max\{R^{1-\alpha},\|g_R-\Delta_z\|_\infty\}\to0$.
For $\varepsilon_R\le\delta^\alpha<1$, we have on $[-1,1]$
\[
 \begin{aligned}
 Z_z\cup F_R
 &=\{\Delta_z=0\}\cup\{|g_R|\le R^{1-\alpha}\}\\
 &\subseteq\{|g_R|\le\varepsilon_R\}\\
 &\subseteq\{|g_R|\le\delta^\alpha\}
 =\frac{E_{R,\delta R}(x)-x}{R}\\
 &\subseteq\{|\Delta_z|\le\delta^\alpha+\varepsilon_R\}\\
 &\subseteq\{|\Delta_z|\le2\delta^\alpha\}.
 \end{aligned}
\]

For $t>\dim_{\mathrm A}\Gamma_I$, \eqref{eq:strip-cover} now gives
\[
 \delta^{-1}N_\delta(Z_z)
 \le\delta^{-1}N_{\delta R}(E_{R,\delta R}(x))
 \lesssim N_{\delta R,R}^{\max}(\Gamma_I)
 \lesssim_t\delta^{-t}.
\]
Hence $\dim_{\mathrm H}Z_z\le t-1$.

For $0<s<\dim_{\mathrm L}\Gamma_I-1$, Lemma~\ref{lem:projection-content} gives
\[
 \begin{aligned}
 1&\lesssim_{I,s} R^{-s}\mathcal H^s_\infty
 \bigl(\pi_1(\Gamma_I\cap B(\xi,R))\bigr)=\mathcal H^s_\infty(F_R)\\
 &\le\mathcal H^s_\infty\bigl(\{u\in[-1,1]:|\Delta_z(u)|\le2\delta^\alpha\}\bigr).
 \end{aligned}
\]
Letting $\delta\downarrow0$ and using continuity from above on compact
sets, we obtain $\mathcal H^s_\infty(Z_z)>0$, hence $\dim_{\mathrm H}Z_z\ge s$.
\end{proof}

\subsection{Proof of the Main Theorem}\label{sec:bands}

We now apply Theorems~\ref{thm:geometric-variational} and~\ref{thm:sharp}
to determine $\beta$ and $\beta_+$.

\begin{proof}[Proof of the Main Theorem]
Suppose $\phi$ is real analytic.
By Corollary~\ref{cor:thin-bands},
Theorem~\ref{thm:geometric-variational} for $K=K_b$
and Theorem~\ref{thm:sharp},
\begin{equation}\label{eq:largest-zero}
 1-\alpha\le\beta=\max_{z\in K_b}\dim_{\mathrm H}Z_z
 =\max_{\nu\ \mathrm{ergodic}}(d_\nu-\alpha)_+\le1-\alpha.
\end{equation}
For $K=K_b^+$, the same theorems give an ergodic
$\nu\in\mathcal M_T(K_b^+)$ with
\[
 \beta_+=\max_{z\in K_b^+}\dim_{\mathrm H}Z_z
 =e_\nu=d_\nu=(d_\nu-\alpha)_+=0.
\]
Since $K_b^+\ne\varnothing$, we have
$\min_{z\in K_b}\dim_{\mathrm H}Z_z=0$.
The result follows from Theorem~\ref{thm:graph-dimensions}.
\end{proof}

The Main Theorem determines the largest and smallest local covering
exponents over all centers. A natural question is: Which fixed centers
realize each of these extremes?

For $x\in I$ and $0<\theta<1$, let
\[
 D_\theta(x)=\lim_{R\downarrow0}
 \frac{\log N_r(\Gamma_I\cap B(\xi,R))}{\log(R/r)},
 \qquad \xi=(x,W(x)),\quad r=R^{1/\theta},
\]
whenever the limit exists.

\begin{corollary}
Suppose $\phi$ is real analytic. Then
\[
 D_\theta(x)=
 \begin{cases}
 \dim_{\mathrm A}^\theta\Gamma_I=D
 &\text{for Lebesgue-almost every }x\in I,\\
 \dim_{\mathrm L}^\theta\Gamma_I
 &\text{for every local extremum }x\text{ of }W\text{ in }\operatorname{int}I,
 \end{cases}
\]
simultaneously for all $0<\theta<1$.
\end{corollary}

\begin{proof}
Remark~\ref{rem:graph-mass} with $d=1-\alpha$ and a minimal $R/2$-cover
of $\Gamma_I$ give, for every $\varepsilon>0$,
\[
 \begin{aligned}
 &\sup_{\zeta\in\Gamma_I}\nu_I(B(\zeta,R))
 \lesssim_{\varepsilon,I}R^{D-\varepsilon},\\
 &\nu_I\{\zeta:\nu_I(B(\zeta,R))<R^{D+\varepsilon}\}
 \le R^{D+\varepsilon}N_{R/2}(\Gamma_I)\lesssim_I R^\varepsilon.
 \end{aligned}
\]
By Borel--Cantelli at dyadic scales and monotonicity,
$\nu_I(B(\xi,R))=R^{D+o(1)}$ as $R\downarrow0$
for Lebesgue-almost every $x\in I$. For each such $x$ and every
$0<\theta<1$, Proposition~\ref{prop:extremal-covers} gives
\[
 \begin{aligned}
 (R/r)^{D-o(1)}
 &\le \frac{\nu_I(B(\xi,R))}
           {\sup_{\zeta\in\Gamma_I}\nu_I(B(\zeta,2r))}\\
 &\le N_r(\Gamma_I\cap B(\xi,R))
 \le N_{r,R}^{\max}(\Gamma_I)=(R/r)^{D+o(1)}.
 \end{aligned}
\]

Let $x\in\operatorname{int}I$ be a local extremum of $W$.
Replacing $\phi$ by $-\phi$ if necessary, we may assume it is a minimum.
Proposition~\ref{prop:extremal-covers} and its proof with $d=\beta_+=0$ give
\[
 N_r(\Gamma_I\cap B(\xi,R))
 =N_{r,R}^{\min}(\Gamma_I)(R/r)^{o(1)}
 =(R/r)^{\dim_{\mathrm L}^\theta\Gamma_I+o(1)}.
\]
\end{proof}

\section{A variational principle for zero sets}

In this section $\phi$ is Lipschitz of period one unless otherwise
stated.

\subsection{Symbolic coding of the fibers}\label{sec:tr-law}

We introduce the conditioning variables and the finite coding used
in the variational principle.

\emph{Coordinates and carries.}
Fix a \emph{cut} $\vartheta\in[0,1)$. For $z\in K_b$, let
$\widetilde z_j$ denote the representative of $z_j$ in
$[\vartheta,\vartheta+1)$. Define the \emph{position} $x$, the
\emph{offset} $w$ and the \emph{height} $V$ by
\[
 x=\widetilde z_0,\qquad w=z-\mathbf q_b(x),\qquad V=\Delta_w(x).
\]
Let $\bar w_j\in[0,1)$ represent $w_j$. The \emph{carries} are
\[
 c_j=b\widetilde z_{j-1}-\widetilde z_j=c_1\circ T^{j-1}
 \qquad(j\in\mathbb Z).
\]
For time translates of an observable $F$ we write $F'=F\circ T$
and $F_j=F\circ T^j$. For a function-valued observable the shift
acts only on the phase. The subscripts in $z_j,w_j$ denote
coordinates, so we write $w\circ T^j$ in full.

Since $z=w+\mathbf q_b(x)$, \eqref{phys:recenter-all} with $n=0$ gives
\begin{equation}\label{eq:tr-level}
 \Delta_z(t)=\Delta_w(x+t)-V\qquad(t\in\mathbb R).
\end{equation}
By the definition of $c_1$,
\[
 x'=bx-c_1,\qquad w'=Tw+\mathbf q_b(c_1).
\]
Hence, by \eqref{phys:recenter-all} and \eqref{eq:tr-level}, for every $u\in\mathbb R$,
\[
 \begin{aligned}
 \Delta_w(u)-V
 &=\Delta_z(u-x)\\
 &=\lambda\Delta_{Tz}(b(u-x))\\
 &=\lambda\bigl(\Delta_{w'}(bu-c_1)-V'\bigr).
 \end{aligned}
\]
Taking $u=c_1/b$ gives
\begin{equation}\label{eq:tr-height}
 V=\Delta_w(c_1/b)+\lambda V'.
\end{equation}

\emph{Conditioning variables and fibers.}
We condition first on the past carries and the coordinates $w_j$
with $j\ge1$, and then also on the height. Put
\[
 \mathbf c^-=(c_0,c_{-1},\ldots),\qquad \Theta=(w_j)_{j\ge1},
 \qquad U=(\mathbf c^-,\Theta),\qquad \mathcal C=(U,V).
\]

\begin{lemma}\label{lem:tr-fibers}
Let $p,z\in K_b$ and put $t=x(p)-x(z)$.
\begin{enumerate}
\item $U$ determines $w$, and $(U,x)$ determines $z$.
\item We have
\[
 U(p)=U(z)\quad\Longleftrightarrow\quad
 \begin{cases}
 p=z+\mathbf q_b(t),\\
 \widetilde p_{-k}-\widetilde z_{-k}=b^{-k}t\quad(k\ge0).
 \end{cases}
\]
For each $z$, the set $\{x(p):U(p)=U(z)\}$ is an interval.
\item If $U(p)=U(z)$, then
\[
 V(p)-V(z)=\Delta_z(t),\qquad
 \mathcal C(p)=\mathcal C(z)\iff\Delta_z(t)=0.
\]
\end{enumerate}
\end{lemma}

\begin{proof}
\textup{(i)} Iterating the definition of the carries gives
\[
 \widetilde z_{-k}=b^{-k}x+\sum_{j=0}^{k-1}b^{j-k}c_{-j}
 \qquad(k\ge1).
\]
Thus $\mathbf c^-$ determines every negative coordinate of $w$.
The claim follows since $w_0=0$ and $z=w+\mathbf q_b(x)$.

\textup{(ii)} By \textup{(i)}, $U$ and $(\mathbf c^-,w)$ determine
each other. The preceding identity and the definitions give
\[
 \begin{aligned}
 &\mathbf c^-(p)=\mathbf c^-(z)
 \iff \widetilde p_{-k}-\widetilde z_{-k}=b^{-k}t\quad(k\ge0),\\
 &w(p)=w(z)\iff p=z+\mathbf q_b(t).
 \end{aligned}
\]
For fixed $z$, the differences $x(p)-x(z)$ with $U(p)=U(z)$ form the interval
\[
 \bigcap_{k\ge0}b^k\bigl([\vartheta,\vartheta+1)-\widetilde z_{-k}\bigr).
\]

\textup{(iii)} Since $w(p)=w(z)$, \eqref{eq:tr-level} gives
\[
 V(p)-V(z)=\Delta_{w(z)}(x(z)+t)-V(z)=\Delta_z(t).
\]
\end{proof}

\emph{Finite coding.}
Partition a bounded interval containing all carries into finitely many
intervals of length strictly less than one. Let $S$ be the index
of the interval containing $c_1$, so $S\circ T^j$ codes $c_{j+1}$. Write
\[
 S_j=S\circ T^j,\qquad \mathbf S_n=(S_0,\ldots,S_{n-1}),
\]
with $\mathbf S_0$ the empty word. We write $\simeq$ for equality of
the generated $\sigma$-algebras, modulo null sets when a measure is
specified.

\begin{lemma}\label{lem:tr-carries}
Let $n\ge1$.
\begin{enumerate}
\item We have
\[
 (\Theta,\mathbf S_n)\simeq(\Theta,c_1,\ldots,c_n)
 \simeq(\Theta_n,c_1,\ldots,c_n).
\]
\item For $F=U$ or $\mathcal C$,
\[
 F_n\simeq(F,c_1,\ldots,c_n)\simeq(F,\mathbf S_n).
\]
\end{enumerate}
\end{lemma}

\begin{proof}
\textup{(i)} Since $w'=Tw+\mathbf q_b(c_1)$ and $w_0=0$, we have in $\mathbb T$
\[
 w_1=-c_1,\qquad w_{j+1}=w_j\circ T-b^jc_1\qquad(j\ge1).
\]
For fixed $\Theta$, distinct values of $c_1$ differ by nonzero
integers and are therefore distinguished by $S$. Hence
\[
 (\Theta,S)\simeq(\Theta,c_1)\simeq(\Theta',c_1).
\]
Iteration gives \textup{(i)}.

\textup{(ii)} Since $(\mathbf c^-)'=(c_1,\mathbf c^-)$, part \textup{(i)} gives
\[
 U'\simeq(U,c_1)\simeq(U,S).
\]
By Lemma~\ref{lem:tr-fibers}\,\refpart{(i)}, $U$ determines $w$, so
\eqref{eq:tr-height} gives
\[
 \mathcal C'\simeq(\mathcal C,c_1)\simeq(\mathcal C,S).
\]
Iterating these equivalences proves \textup{(ii)}.
\end{proof}

\begin{lemma}\label{lem:word-count}
Let $n\ge1$.
\begin{enumerate}
\item For fixed $\Theta$, each word $\mathbf S_n$ confines $x$ to
an interval of length $b^{-n}$.
\item For every $C_*>0$, every $\Theta_*$ and every interval $J$
of length at most $C_*b^{-n}$,
\[
 \#\{\mathbf S_n(z):\Theta(z)=\Theta_*,\ x(z)\in J\}
 \lesssim_{C_*} n+1.
\]
\end{enumerate}
\end{lemma}

\begin{proof}
\textup{(i)} By Lemma~\ref{lem:tr-carries}\,\refpart{(i)},
$(\Theta,\mathbf S_n)$ determines $c_1,\ldots,c_n$, and
\[
 x=\sum_{j=1}^n b^{-j}c_j+b^{-n}\widetilde z_n
 \in\sum_{j=1}^n b^{-j}c_j+b^{-n}[\vartheta,\vartheta+1).
\]

\textup{(ii)} For $1\le j\le n$,
\[
 \widetilde z_j=\bar w_j+b^jx
 -\lfloor\bar w_j+b^jx-\vartheta\rfloor.
\]
For fixed $\Theta$, the function $x\mapsto\widetilde z_j$ has at most
$1+b^j|J|$ jumps in $J$. Off the union of these jump sets,
\[
 \frac{\mathrm d}{\mathrm dx}c_j=b\cdot b^{j-1}-b^j=0
 \qquad(1\le j\le n).
\]
Hence, by right continuity,
\[
 \#\{\mathbf S_n(z):\Theta(z)=\Theta_*,\ x(z)\in J\}
 \le 1+\sum_{j=1}^n(1+b^j|J|)
 \le n+1+\frac{bC_*}{b-1}.
\]
\end{proof}

\subsection{Exact dimensionality and entropy formulas}

We establish the exact dimensionality of the conditional
measures and derive entropy
formulas for their dimensions
(Proposition~\ref{prop:conditional-dimensions}).

\emph{Conditional information.}
For finite-valued $X$, write
\[
 \imath_\nu(X\mid Y)
 =-\sum_a\mathbf1_{\{X=a\}}\log_2\mathbb P_\nu(X=a\mid Y),
 \quad H_\nu(X\mid Y)=\mathbb E_\nu\imath_\nu(X\mid Y).
\]
We use $0\log_2 0=0$ and omit the subscript when the law is clear. Put
\[
 I(X;Z\mid Y)=H(X\mid Y)-H(X\mid Y,Z).
\]
For general $X,Z$ take the supremum of
$I(\mathcal P(X);\mathcal Q(Z)\mid Y)$ over finite measurable
partitions $\mathcal P,\mathcal Q$ of their respective ranges.

Let $\mathcal D_m$ be the partition of $\mathbb R^n$ into cubes
$2^{-m}(j+[0,1)^n)$, $j\in\mathbb Z^n$, and $[x]_m$ the cube
containing $x$. On $\mathbb T$ we use representatives in $[0,1)$.
For a probability $\rho$ on $\mathbb R^n$ and a bounded random
vector $X$ in $\mathbb R^n$,
\[
 \begin{aligned}
 &H(\rho,\mathcal D_m)
 =-\sum_{J\in\mathcal D_m}\rho(J)\log_2\rho(J),\\
 &H_\nu([X]_m\mid Y)
 =\mathbb E_\nu H\bigl(\operatorname{Law}_\nu(X\mid Y),\mathcal D_m\bigr).
 \end{aligned}
\]
We use the same entropy notation for translates of $\mathcal D_m$.
For probabilities $\rho,\eta$ on a Euclidean space, the bounded
Lipschitz distance is
\[
 d_{\mathrm{BL}}(\rho,\eta)
 =\sup_{\|f\|_\infty,\operatorname{Lip}(f)\le1}
 \left|\int f\,\mathrm d\rho-\int f\,\mathrm d\eta\right|.
\]
For a finite signed measure $\sigma$ on a measurable space $X$,
write $\|\sigma\|_{\mathrm{TV}}=|\sigma|(X)$.

\emph{Entropy rates.}
Let $\mathcal M_T(K_b)$ denote the set of $T$-invariant Borel
probability measures on $K_b$. Fix a cut.
For $F=U$ or $\mathcal C$ and any probability measure $\nu$ on $K_b$,
the chain rule and Lemma~\ref{lem:tr-carries}\,\refpart{(ii)} give
\begin{equation}\label{eq:word-chain}
 H_\nu(\mathbf S_n\mid F)
 =\sum_{j=0}^{n-1}H_\nu(S_j\mid F_j)
 =\sum_{j=0}^{n-1}H_{(T^j)_*\nu}(S\mid F).
\end{equation}

Now let $\nu\in\mathcal M_T(K_b)$. Then
\begin{equation}\label{eq:word-entropy}
 H_\nu(\mathbf S_n\mid F)=nH_\nu(S\mid F).
\end{equation}
For all such $\nu$ define
\begin{equation}\label{eq:tr-rates}
 d_\nu=\frac{H_\nu(S\mid U)}{\log_2 b},\qquad
 e_\nu=\frac{H_\nu(S\mid U,V)}{\log_2 b},\qquad
 \gamma_\nu=\frac{I_\nu(S;V\mid U)}{-\log_2\lambda}.
\end{equation}
By Lemma~\ref{lem:tr-carries}\,\refpart{(ii)} with \(n=1\), these quantities are
independent of the choice of the partition defining \(S\),
provided that each interval has length less than one.
We have
\[
 d_\nu=e_\nu+\alpha\gamma_\nu.
\]
By Lemma~\ref{lem:word-count}\,\refpart{(ii)} there are $O((n+1)b^n)$ possible
words on each $U$-fiber. Hence \eqref{eq:word-entropy} gives
$0\le e_\nu\le d_\nu\le1$.

If $\nu$ is ergodic, the chain rule and the ergodic theorem give
\begin{equation}
 \frac{\imath_\nu(\mathbf S_n\mid F)}n
 =\frac1n\sum_{j=0}^{n-1}\imath_\nu(S\mid F)\circ T^j
 \longrightarrow H_\nu(S\mid F)
\end{equation}
almost surely and in $L^1(\nu)$.

We call $\rho$ exact dimensional and write $\dim\rho=d$ if, for
$\rho$-almost every $y$, the limit of $\log\rho(B(y,r))/\log r$
as $r\downarrow0$ exists and equals $d$. Then $\dim_{\mathrm H}\rho=d$.

Recall that
\[
 x=b^{-1}c_1+b^{-1}x',\qquad
 V=\Delta_w(c_1/b)+\lambda V'.
\]
Since $(U,S)$ determines $w$ and $c_1$, and
$U'\simeq(U,S)$, both recursions fall under the following lemma.

\begin{lemma}\label{lem:affine-information}
Let $T$ be an ergodic probability-preserving transformation and
write $F'=F\circ T$. Let $U,S,V$ take values in a standard Borel
space, a finite set and a bounded subset of $\mathbb R^n$, respectively.
Suppose that for some measurable $t$ and $0<c<1$,
\[
 V=t(U,S)+cV',\qquad
 \operatorname{Law}(V'\mid U,S)=\operatorname{Law}(V'\mid U').
\]
Then $\rho=\operatorname{Law}(V\mid U)$ is almost surely exact
dimensional with
\[
 \dim\rho=\frac{I(S;V\mid U)}{-\log_2 c}.
\]
\end{lemma}

\begin{proof}
For $C$ larger than the diameter of the range of $V$, put
\[
 \begin{aligned}
 &B_k=B(V,Cc^k),\qquad M_k=\rho(B_k),\\
 &\rho^{(s)}(A)=\mathbb P(S=s,V\in A\mid U),\qquad
 \rho^{(s)}(\mathbb R^n)=\mathbb P(S=s\mid U).
 \end{aligned}
\]
By invariance and the hypothesis on $V'$,
$\operatorname{Law}(V'\mid U,S)=\rho\circ T$.
Thus for $k\ge1$ the recursion gives
\[
 \begin{aligned}
 &\rho^{(S)}(B_k)=2^{-\imath(S\mid U)}(M_{k-1}\circ T),\\
 &g_k:=\log_2\frac{M_{k-1}\circ T}{M_k}
 =\imath(S\mid U)+\log_2\frac{\rho^{(S)}(B_k)}{M_k}.
 \end{aligned}
\]
Applying Feng and Hu~\cite[Proposition~3.5]{fenghu} to the law of
$(U,S,V)$, with conditioning on $U$, partition by $S$ and projection
onto $V$, gives
\[
 g_k\longrightarrow\imath(S\mid U)-\imath(S\mid U,V)
 \quad\text{a.s.},\qquad \sup_{k\ge1}|g_k|\in L^1.
\]
Since $M_0=1$, telescoping and Maker's ergodic theorem~\cite{maker} give almost surely
\[
 \begin{aligned}
 -\frac1{k}\log_2 M_k
 &=\frac1{k}\sum_{j=0}^{k-1}g_{k-j}\circ T^j\\
 &\longrightarrow H(S\mid U)-H(S\mid U,V)\\
 &=I(S;V\mid U).
 \end{aligned}
\]
The conclusion follows by monotonicity between consecutive radii
and disintegration over $U$.
\end{proof}

We now establish the exact dimensionality of the conditional measures.

\begin{proposition}\label{prop:information-rates}
For every cut and every ergodic $\nu\in\mathcal M_T(K_b)$, the
conditional laws
\[
 \operatorname{Law}_\nu(x\mid U),\qquad
 \operatorname{Law}_\nu(x\mid U,V),\qquad
 \operatorname{Law}_\nu(V\mid U)
\]
are almost surely exact dimensional with dimensions $d_\nu$, $e_\nu$
and $\gamma_\nu$, respectively.
\end{proposition}

\begin{proof}
For $F=U$ or $\mathcal C$ we have $F'\simeq(F,S)$ by
Lemma~\ref{lem:tr-carries}\,\refpart{(ii)}. Since $(U,x)$ determines $S$,
$I_\nu(S;x\mid F)=H_\nu(S\mid F)$. Apply
Lemma~\ref{lem:affine-information} to $x$ given $F$ with $c=b^{-1}$
and to $V$ given $U$ with $c=\lambda$, and use \eqref{eq:tr-rates}.
\end{proof}

In particular, $0\le\gamma_\nu\le1$ for ergodic $\nu$.
For later use, we record the corresponding information rates.
By Lemma~\ref{lem:dyadic-information}, almost surely and in $L^1(\nu)$,
\begin{align}
 &\frac{\imath_\nu([x]_m\mid U)}m\longrightarrow d_\nu,\qquad
 \frac{\imath_\nu([x]_m\mid U,V)}m\longrightarrow e_\nu,
 \label{eq:position-rate}\\
 &\frac{\imath_\nu([V]_m\mid U)}m\longrightarrow\gamma_\nu.
 \label{eq:height-rate}
\end{align}
Taking expectations gives the same limits with $H_\nu$ in place of
$\imath_\nu$.

We now pass from conditioning on $U$ to conditioning on $w$.

\begin{lemma}\label{lem:offset-rates}
For any cut and $\nu\in\mathcal M_T(K_b)$,
\begin{equation}
 d_\nu=\lim_{m\to\infty}\frac{H_\nu([x]_m\mid w)}m,\qquad
 e_\nu=\lim_{m\to\infty}\frac{H_\nu([x]_m\mid w,V)}m.
\end{equation}
The three rates $d_\nu,e_\nu,\gamma_\nu$ are independent of the cut.
\end{lemma}

\begin{proof}
Take $(G,F)=(w,U)$ or $((w,V),\mathcal C)$. Given $c_1$, $w$ and $w'$ determine
each other, as do $(w,V)$ and $(w',V')$. Hence, by
Lemma~\ref{lem:tr-carries}\,\refpart{(i)},
\[
 (G,\mathbf S_j)\simeq(G\circ T^j,c_1,\ldots,c_j),\qquad
 (G,\mathbf c^-)\simeq F.
\]
Let $n=\lceil m/\log_2 b\rceil$.
Lemma~\ref{lem:word-count},
the chain rule and invariance give
\[
 \begin{aligned}
 H_\nu([x]_m\mid G)
 &=H_\nu(\mathbf S_n\mid G)+O(\log n)\\
 &=\sum_{j=0}^{n-1}
 H_\nu\bigl(S\mid G,(c_{-k})_{0\le k<j}\bigr)+O(\log n)\\
 &=\frac{m}{\log_2 b}H_\nu(S\mid F)+o(m),
 \end{aligned}
\]
where the last step follows by martingale convergence.

Let hats denote the variables at cut zero. With $j=-\lfloor x\rfloor\in\{-1,0\}$,
\begin{equation}
 \widehat x=x+j,\qquad \widehat w=w-\mathbf q_b(j),\qquad
 \widehat V=V-\Delta_w(-j).
\end{equation}
Since $(G,j)\simeq(\widehat G,j)$ and integer translations
preserve the dyadic grid,
\[
 \begin{aligned}
 &H_\nu([x]_m\mid G,j)=H_\nu([\widehat x]_m\mid\widehat G,j),\\
 &\big|H_\nu([x]_m\mid G)-H_\nu([\widehat x]_m\mid\widehat G)\big|
 \le H_\nu(j)\le1.
 \end{aligned}
\]
Thus $d_\nu,e_\nu$ and $\gamma_\nu=(d_\nu-e_\nu)/\alpha$
are independent of the cut.
\end{proof}

\begin{proposition}\label{prop:conditional-dimensions}
For every ergodic $\nu\in\mathcal M_T(K_b)$, the measures $\nu_w$,
$(\Delta_w)_*\nu_w$ and $\nu_{w,V}$ defined at cut zero in
Section~\ref{sec:intro} are almost surely exact dimensional, with
dimensions $d_\nu,\gamma_\nu$ and $e_\nu$, respectively.
\end{proposition}

\begin{proof}
Fix an ergodic $\nu$. By Fubini and Borel--Cantelli, choose
a cut $\vartheta$ such that for $\nu$-almost every $z$,
\[
 \#\{U(y):w(y)=w(z)\}
 \le 1+\sum_{k\ge1}
 \mathbf1_{\{\|z_{-k}-\vartheta\|_{\mathbb T}\le b^{-k}\}}
 <\infty.
\]
Indeed, for fixed $w$, as $x$ varies in $[\vartheta,\vartheta+1)$,
each $w_{-k}+b^{-k}x$ traces an arc of length $b^{-k}$ in $\mathbb T$.
The past carries can change only when one of these arcs crosses $\vartheta$.

By the differentiation theorem, a finite mixture is exact
dimensional of dimension $d$ if and only if each component
of positive weight is exact dimensional of dimension $d$.

Take $(X,G,F)=(x,w,U),(V,w,U)$ or $(x,(w,V),\mathcal C)$.
Since $F$ determines $G$ and the preceding bound gives
almost sure finite support of $\operatorname{Law}_\nu(F\mid G)$,
\[
 \operatorname{Law}_\nu(X\mid G)
 =\mathbb E_\nu[\operatorname{Law}_\nu(X\mid F)\mid G]
\]
is a finite mixture. Moreover, with hats and $j$ as in
the proof of Lemma~\ref{lem:offset-rates}, $(G,j)\simeq(\widehat G,j)$ and
$\widehat X-X$ is determined by $(G,j)$.
Thus, by Proposition~\ref{prop:information-rates}, the criterion for finite mixtures above
and invariance of local dimension under translations, we obtain
\[
 \begin{aligned}
 \dim\operatorname{Law}_\nu(\widehat X\mid\widehat G)
 &=\dim\operatorname{Law}_\nu(\widehat X\mid\widehat G,j)\\
 &=\dim\operatorname{Law}_\nu(X\mid G,j)\\
 &=\dim\operatorname{Law}_\nu(X\mid G)\\
 &=\dim\operatorname{Law}_\nu(X\mid F),
 \end{aligned}
\]
with all measures almost surely exact dimensional.
The dimensions are independent of the cut by
Lemma~\ref{lem:offset-rates}.
\end{proof}

\subsection{Proof of Theorem~\ref*{thm:geometric-variational}}

The key step in proving Theorem~\ref{thm:geometric-variational} is to
construct an invariant measure $\mu$ with $e_\mu\ge p$ from a
$p$-Frostman measure on a single zero set
(Lemma~\ref{lem:zero-entropy}).

Let $\mu=\int\nu\,\mathrm d\kappa(\nu)$ be the ergodic decomposition
of $\mu\in\mathcal M_T(K_b)$ and let $\nu_z^{\mathrm{erg}}$ denote the
ergodic component of $z$. Since
\[
 T^{-j}z-T^{-j}w=\mathbf q_b(b^{-j}x)\longrightarrow0,
\]
the ergodic theorem gives, for $\mu$-almost every $z$,
\[
 \nu_z^{\mathrm{erg}}
 =\lim_{N\to\infty}\frac1N\sum_{j=0}^{N-1}\delta_{T^{-j}z}
 =\lim_{N\to\infty}\frac1N\sum_{j=0}^{N-1}\delta_{T^{-j}w}
 \quad\text{weakly}.
\]
By Lemma~\ref{lem:tr-fibers}\,\refpart{(i)}, $U$ determines $w$ and
hence $\nu_z^{\mathrm{erg}}$. Thus, for every cut $\vartheta$ and
$F=U$ or $\mathcal C$, disintegration over the ergodic components gives
\begin{equation}
 H_\mu(S\mid F)=H_\mu(S\mid F,\nu_z^{\mathrm{erg}})
 =\int H_\nu(S\mid F)\,\mathrm d\kappa(\nu).
\end{equation}
In particular, by \eqref{eq:tr-rates},
\begin{equation}\label{eq:affine}
 d_\mu=\int d_\nu\,\mathrm d\kappa(\nu),\qquad
 e_\mu=\int e_\nu\,\mathrm d\kappa(\nu).
\end{equation}

\begin{lemma}\label{lem:mean-entropy}
Let $X_{n,j}$ take values in a fixed finite set and
$Y_{n,j}$ in a compact metric space $K$. Suppose that
\[
 \operatorname{Law}(X_n,Y_n)
 :=\frac1n\sum_{j=0}^{n-1}
 \operatorname{Law}(X_{n,j},Y_{n,j})
 \longrightarrow\operatorname{Law}(X,Y)
 \quad\text{weakly}.
\]
Then
\begin{equation}
 \limsup_{n\to\infty}\frac1n\sum_{j=0}^{n-1}
 H(X_{n,j}\mid Y_{n,j})\le H(X\mid Y).
\end{equation}
\end{lemma}

\begin{proof}
Let $(\mathcal P_k)$ be refining finite Borel partitions of $K$
with mesh tending to zero and $\operatorname{Law}(Y)$-null
boundaries. For each $k$, by concavity and weak convergence,
\[
 \begin{aligned}
 \frac1n\sum_{j=0}^{n-1}H(X_{n,j}\mid Y_{n,j})
 &\le H(X_n\mid Y_n)\\
 &\le H(X_n\mid\mathcal P_k(Y_n))\\
 &\xrightarrow[n\to\infty]{}
 H(X\mid\mathcal P_k(Y)).
 \end{aligned}
\]
By martingale convergence,
\[
 H(X\mid\mathcal P_k(Y))\downarrow H(X\mid Y)
 \qquad(k\to\infty).
\]
\end{proof}

\begin{lemma}\label{lem:zero-entropy}
Let $K=K_b$ or $K_b^+$, $z\in K$ and $p\ge0$. For a $p$-Frostman
probability $\rho$ on $Z_z$, let $\mu$ be any weak accumulation point of
\[
 \mu_n=\frac1n\sum_{j=0}^{n-1}(T^j)_*\eta,
 \qquad \eta=(t\mapsto z+\mathbf q_b(t))_*\rho.
\]
\begin{enumerate}
\item $\mu\in\mathcal M_T(K)$ and $e_\mu\ge p$.
\item $e_\nu\ge p$ for some ergodic component $\nu$ of $\mu$.
\end{enumerate}
\end{lemma}

\begin{proof}
Write $y(t)=z+\mathbf q_b(t)$. Pass to a subsequence with $\mu_n\to\mu$ weakly.
By \eqref{phys:recenter-all},
\[
 \Delta_{y(t)}(u)=\Delta_z(t+u)-\Delta_z(t)=\Delta_z(t+u)
 \qquad(t\in Z_z,\ u\in\mathbb R).
\]
Thus $y(Z_z)\subseteq K$, so $\mu_n(K)=1$ and $\mu\in\mathcal M_T(K)$ by telescoping.

Since $|y_{-k}([-1,1])|\le 2b^{-k}$ for $k\ge0$, almost every cut
belongs to only finitely many of these sets by Borel--Cantelli.
Choose such a cut $\vartheta$ with
$\mu\{\zeta:\zeta_0=\vartheta\}=0$.

Thus $[-1,1]$ admits a finite partition into intervals $J$
on each of which $\widetilde y_{-k}(t)-b^{-k}t$ is constant
for every $k\ge0$.
For $s,t\in J\cap Z_z$,
\[
 x(y(t))-x(y(s))=t-s,\qquad
 \Delta_{y(s)}(t-s)=\Delta_z(t)-\Delta_z(s)=0.
\]
By Lemma~\ref{lem:tr-fibers}\,\refpart{(ii)--(iii)},
$\mathcal C\circ y$ is constant on each $J\cap Z_z$.
Hence $H_\eta(\mathcal C)<\infty$.

Choose the endpoints defining $S$ outside the atoms of $(c_1)_*\mu$,
so that $(S,\mathcal C)$ is continuous $\mu$-a.e.
Since $\mathcal C$ determines $\Theta$, Lemma~\ref{lem:word-count}\,\refpart{(i)}
and the Frostman bound give
\[
 \max_{\mathbf s,c}\eta\{\mathbf S_n=\mathbf s,\mathcal C=c\}
 \le\sum_J\sup_u\rho(J\cap B(u,b^{-n}))\lesssim_{\rho,z,\vartheta} b^{-np}.
\]

By \eqref{eq:word-chain}, Lemma~\ref{lem:mean-entropy} and \eqref{eq:tr-rates},
\[
 \begin{aligned}
 np\log_2 b-O(1)
 &\le -\log_2\max_{\mathbf s,c}\eta\{\mathbf S_n=\mathbf s,\mathcal C=c\}\\
 &\le H_\eta(\mathbf S_n,\mathcal C)
 =H_\eta(\mathbf S_n\mid\mathcal C)+H_\eta(\mathcal C)\\
 &=\sum_{j=0}^{n-1}H_{(T^j)_*\eta}(S\mid\mathcal C)+O(1)\\
 &\le nH_\mu(S\mid\mathcal C)+o(n)=ne_\mu\log_2 b+o(n).
 \end{aligned}
\]
Thus $e_\mu\ge p$, proving \textup{(i)}.
Part~\textup{(ii)} follows from \eqref{eq:affine}.
\end{proof}

\begin{proof}[Proof of Theorem~\ref{thm:geometric-variational}]
Let $K=K_b$ or $K_b^+$. By \eqref{eq:affine}, it suffices to
consider ergodic measures.

For every ergodic $\nu\in\mathcal M_T(K)$, disintegration at
cut zero and \eqref{eq:tr-level} give $\nu_{w,V}(x+Z_z)=1$
for $\nu$-almost every $z$. Hence, by
Proposition~\ref{prop:conditional-dimensions},
\[
 e_\nu=\dim_{\mathrm H}\nu_{w,V}
 \le\dim_{\mathrm H}Z_z
 \le\max_{\zeta\in K}\dim_{\mathrm H}Z_\zeta=:p.
\]

This bound is attained. Indeed, by Corollary~\ref{cor:thin-bands},
some $Z_\zeta$ with $\zeta\in K$ supports a $p$-Frostman
probability measure. Lemma~\ref{lem:zero-entropy}\,\refpart{(ii)}
then gives an ergodic $\nu_*\in\mathcal M_T(K)$ with $e_{\nu_*}\ge p$.
\end{proof}

For ergodic $\mu$, \eqref{eq:tr-rates} gives
\[
 e_\mu-\max\{0,d_\mu-\alpha\}
 =\min\{e_\mu,\alpha(1-\gamma_\mu)\}\ge0.
\]
Thus the equality in Theorem~\ref{thm:sharp} fails precisely when
\begin{equation}\label{eq:gap}
 e_\mu>0,\qquad \gamma_\mu<1.
\end{equation}
For real analytic $\phi$, \eqref{eq:gap} is excluded in
Sections~\ref{alg:section} and~\ref{sec:contracting} for algebraic $b$
and in Section~\ref{tr:section} for transcendental $b$.

\section{A polynomial identity for the slope}\label{alg:section}

Suppose that \(b\) is algebraic of degree \(k\).
We introduce coordinates adapted to the spectral decomposition of
the companion matrix of the minimal polynomial of \(b\).
Under \eqref{eq:gap}, a projection
argument forces the slope of the $C^1$ remainder of the increment
to be a polynomial in the stable coordinate
(Proposition~\ref{prop:alg-slope}). By comparing two independent samples conditional on
the future carries and the neutral coordinate, we show that the
conditional law of the stable coordinate has no atoms. In Section~\ref{sec:contracting} we vary
the stable coordinate and magnify in the horizontal direction to
exclude the slope identity.

Let $P_b(X)=\sum_{i=0}^k l_iX^i$ be the primitive irreducible
polynomial of $b$ with $l_0>0$. By the definition of $K_b$,
\[
 \sum_{i=0}^k l_i z_{j+i}=0\quad\text{in }\mathbb T
 \qquad(z\in K_b,\ j\in\mathbb Z).
\]
Fix a cut and an ergodic $\mu\in\mathcal M_T(K_b)$.
In this section and Section~\ref{sec:contracting}, write
$x^{\mathrm{sc}},w^{\mathrm{sc}},V^{\mathrm{sc}},\Theta^{\mathrm{sc}},U^{\mathrm{sc}}$
for the scalar variables of Section~\ref{sec:tr-law} with this cut.
We retain $c_j$ for the scalar carries.

\subsection{Spectral decomposition and the slope}\label{sec:alg-chart}

We first express the phases in \eqref{tr:definc} in terms of the
horizontal and stable coordinates.

Let $M$ be the companion matrix with ones on the superdiagonal
and last row $-(l_0,\ldots,l_{k-1})/l_k$, and put
$\mathbf z_j=(\widetilde z_j,\ldots,\widetilde z_{j+k-1})^\top$.
The phase recurrence gives the bounded integer-valued carries
\[
 E_{j+1}=-\sum_{i=0}^k l_i\widetilde z_{j+i}=E_1\circ T^j
 \qquad(j\in\mathbb Z).
\]
With $\mathbf e_k$ the last coordinate vector, we have
\[
 \mathbf z_{j+1}=M\mathbf z_j-\frac{E_{j+1}}{l_k}\mathbf e_k.
\]
Write $\mathbf E^-=(E_0,E_{-1},\ldots)$, $\mathbf E^+=(E_1,E_2,\ldots)$
and denote their initial words of length $n$ by $\mathbf E_n^-$
and $\mathbf E_n^+$, respectively, with $\mathbf E_0^\pm$ empty.

The eigenvalues of $M$ are the roots of $P_b(X)$, which are simple
and nonzero. Put $v_b=(1,b,\ldots,b^{k-1})^\top$ and write
\begin{equation}\label{eq:alg-split}
 \begin{aligned}
  &\mathbb R^k=\mathbb Rv_b\oplus V_+\oplus V_0\oplus V_{\mathrm s},\\
  &\mathbf z_0=xv_b+t_++t_0+y,\\
  &\frac{1}{l_k}\mathbf e_k=\eta_b v_b+\eta_++\eta_0+\eta_{\mathrm s},
 \end{aligned}
\end{equation}
where $V_+,V_0,V_{\mathrm s}$ are the real $M$-invariant subspaces
corresponding to the other expanding roots, the roots of
modulus one and the contracting roots, respectively.
In suitable Euclidean coordinates, $M|_{V_0}$ is orthogonal.
Put $A=M|_{V_{\mathrm s}}$.

Projecting the recurrence for $\mathbf z_j$ onto the summands in
\eqref{eq:alg-split} gives
\[
 \begin{aligned}
 &x'=bx-E_1\eta_b,\\
 &t_+'=Mt_+-E_1\eta_+,\\
 &t_0'=Mt_0-E_1\eta_0,\\
 &y'=Ay-E_1\eta_{\mathrm s}.
 \end{aligned}
\]
Since the vectors $\mathbf z_j$ are uniformly bounded, iteration gives
\[
 x=\eta_b\sum_{j\ge1}b^{-j}E_j,\qquad
 y=-\sum_{j\ge0}E_{-j}A^j\eta_{\mathrm s}.
\]
Similarly, $\mathbf E^+$ determines $t_+$. Put
\[
 B=(\mathbf E^+,t_0).
\]
Then $B$ determines $x,t_+$ and $B'$, and
$B\circ T^{-1}\simeq(B,E_0)$.

\emph{Phases.}
Let $\pi_1:\mathbb R^k\to\mathbb R$ denote the first coordinate
in the original companion matrix basis. For $u\in\mathbb R$ and
$s\in V_{\mathrm s}$, put
\[
 \theta_j(u,s)=z_j+b^j(u-x)+\pi_1A^j(s-y)\qquad(j\in\mathbb Z),
\]
where all phase identities are understood in $\mathbb T$.
Composition with $T$ acts on the sample $z$ alone, leaving the
arguments of a random function fixed.
Thus the phase in the $j$th term of $\Delta_z(h)$ is
\[
 \theta_j(x+h,y)=z_j+b^jh.
\]
Put $w_j^\circ=\theta_j(0,0)$, so that
\[
 \theta_j(u,s)=b^ju+w_j^\circ+\pi_1A^js.
\]
By \eqref{eq:alg-split} and the coordinate recursions,
\[
 \begin{aligned}
 &w_0^\circ=\pi_1(t_++t_0),\\
 &w_j^\circ\circ T=w_{j+1}^\circ+E_1(b^j\eta_b+\pi_1A^j\eta_{\mathrm s})
 \qquad(j\in\mathbb Z).
 \end{aligned}
\]
Given $t_+,t_0$, the words $\mathbf E_n^+$ and $\mathbf E_n^-$ determine
$w_n^\circ$ and $w_{-n}^\circ$, respectively.
In particular, $B$ determines the functions $\theta_j$ for $j\ge0$.

\emph{The slope.}
Write $\theta_j=\theta_j(u,s)$ and put $\delta=1-\alpha$. Then
\[
 \partial_u\bigl(\lambda^j\phi(\theta_j)\bigr)=b^{\delta j}\phi'(\theta_j).
\]
The derivatives above are summable over $j<0$. For $j\ge0$ we expand
$\phi'(\theta_j(u,s))$ in $s$ at $0$.

Group the contracting roots by modulus and write
\[
 V_{\mathrm s}=\bigoplus_i V_i,\qquad
 A=\bigoplus_i b^{-\tau_i}O_i,\qquad O=\bigoplus_i O_i,
\]
where the blocks are indexed by positive integers in strictly
increasing order of $\tau_i>0$. Choose Euclidean
coordinates in which the $V_i$ are mutually orthogonal and each
$O_i$ is orthogonal on $V_i$. Write $s=(s_i)_i$, with $s_i\in V_i$.
Each differentiation in $s_i$ contributes a factor $b^{-\tau_i j}$.
For $\mathbf a=(\mathbf a_i)_i$ with
$\mathbf a_i\in\mathbb Z_{\ge0}^{\dim V_i}$, put
\[
 |\mathbf a|_\tau=\sum_i\tau_i|\mathbf a_i|.
\]
We call $|\mathbf a|_\tau$ the weight of both $s^{\mathbf a}$ and
$\partial_s^{\mathbf a}$.
For a nonzero polynomial $P$, let $\operatorname{wt}P$ be the
largest weight of a monomial with nonzero coefficient in $P$,
and set $\operatorname{wt}0=-\infty$.
The weighted Taylor truncation at $s=0$ is
\[
\mathcal T_{\le t} f(s)
=
\sum_{|\mathbf a|_\tau\le t}
\frac{\partial_s^{\mathbf a}f(0)}{\mathbf a!}
s^{\mathbf a}.
\]

For $j\ge0$ the coefficient of $s^{\mathbf a}$ in the Taylor expansion
of $b^{\delta j}\phi'(\theta_j)$ at $s=0$ is
$O(b^{(\delta-|\mathbf a|_\tau)j})$. We therefore put
\begin{equation}\label{eq:alg-T}
 \begin{aligned}
 &F(u,s)=\sum_{j<0}b^{\delta j}\phi'(\theta_j)
 +\sum_{j\ge0}b^{\delta j}(1-\mathcal T_{\le\delta})\phi'(\theta_j),\\
 &Z=F(x,y).
 \end{aligned}
\end{equation}

\begin{lemma}\label{lem:alg-taylor}\leavevmode
\begin{enumerate}
\item The series in \eqref{eq:alg-T} converge absolutely and uniformly on
$\mathbb R\times\{s\in V_{\mathrm s}:\|s\|\le R\}$ for every $R>0$. For some $\zeta>0$,
$F$ is $\zeta$-H\"older in $u$ and the sum over $j\ge0$ is Lipschitz in $s$
on each such set. All estimates are uniform in $z\in K_b$.
\item There is a polynomial $Q_B$ of weight at most $\delta$, with
$B$-measurable coefficients, such that
\begin{equation}
 b^\delta Z\circ T=Z+Q_B(y).
\end{equation}
\end{enumerate}
\end{lemma}

\begin{proof}
\textup{(i)} Since $\tau_i>0$, choose $0<\zeta<1$ and an integer $K\ge1$ such that
\[
 \{\mathbf a:|\mathbf a|_\tau\le\delta\}
 =\{\mathbf a:|\mathbf a|_\tau<\delta+\zeta\}
 \subseteq\{\mathbf a:|\mathbf a|\le K\}.
\]
For $j\ge0$ and $g=\phi',\phi''$ put $f(s)=g(\theta_j(u,s))$.
Write $T_K$ for Taylor truncation at $0$ through total degree $K$. Then
\[
 \begin{aligned}
 &(1-\mathcal T_{\le\delta})f(s)
 =(1-T_K)f(s)+
 \sum_{\substack{|\mathbf a|\le K\\|\mathbf a|_\tau>\delta}}
 \frac{\partial_s^{\mathbf a}f(0)}{\mathbf a!}s^{\mathbf a},\\
 &\nabla_s(1-T_K)f
 =(1-T_{K-1})\nabla_s f.
 \end{aligned}
\]
Hence by Taylor's formula, on $\{\|s\|\le R\}$,
\[
 \begin{aligned}
 b^{\delta j}\big\|(1-\mathcal T_{\le\delta})f\big\|_{C^1}
 &\lesssim_R b^{\delta j}
 \sum_{\substack{|\mathbf a|\le K+1\\|\mathbf a|_\tau>\delta}}
 \big\|\partial_s^{\mathbf a}f\big\|_\infty
 \lesssim_R
 \sum_{\substack{|\mathbf a|\le K+1\\|\mathbf a|_\tau>\delta}}
 b^{(\delta-|\mathbf a|_\tau)j}
 \lesssim_R b^{-\zeta j}.
 \end{aligned}
\]
Hence the convergence and the Lipschitz bound. For $0<t=|u-u'|\le1$,
\[
 \begin{aligned}
 |F(u,s)-F(u',s)|
 \lesssim_R t\sum_{j<0}b^{(1+\delta)j}
 +\sum_{j\ge0}b^{-\zeta j}\min\{1,b^jt\}
 \lesssim_R t^\zeta.
 \end{aligned}
\]

\textup{(ii)} Write $F_{\le N}$ for the sum in \eqref{eq:alg-T} over
$j\le N$. For $N\ge0$ put
\[
 P_N(s)=\sum_{j=0}^N b^{\delta j}
 \mathcal T_{\le\delta}\phi'(\theta_j(x,s)).
\]
For $N\ge1$, since $(\theta_{j-1}\circ T)(x',As-E_1\eta_{\mathrm s})=\theta_j(x,s)$,
\[
 \begin{aligned}
 Q_{B,N}(s)
 &:=P_N(s)-b^\delta(P_{N-1}\circ T)(As-E_1\eta_{\mathrm s})\\
 &=b^\delta(F_{\le N-1}\circ T)(x',As-E_1\eta_{\mathrm s})-F_{\le N}(x,s)\\
 &\xrightarrow[N\to\infty]{\mathrm{(i)}}
 b^\delta(F\circ T)(x',As-E_1\eta_{\mathrm s})-F(x,s)=:Q_B(s).
 \end{aligned}
\]
Since $AV_i=V_i$ for every $i$ and $B$ determines $P_N,E_1,B'$,
\[
 \operatorname{wt}Q_{B,N}\le\delta,\qquad
 \sigma(Q_{B,N})\subseteq\sigma(P_N,E_1,B')\subseteq\sigma(B).
\]
By finite dimensionality $Q_{B,N}\to Q_B$ coefficientwise.
Taking $s=y$ gives $b^\delta Z\circ T-Z=Q_B(y)$.
\end{proof}

\begin{proposition}\label{prop:alg-slope}
Under \eqref{eq:gap}, the slope $Z$ itself satisfies
\begin{equation}\label{eq:slope-only}
 Z=P_B(y)\qquad\text{almost surely},
\end{equation}
where $P_B$ is a polynomial of weight at most $\delta$ with
$B$-measurable coefficients.
\end{proposition}

We prove \eqref{eq:slope-only} in Section~\ref{sec:alg-projection}.
In Section~\ref{sec:alg-resampling} we use polynomial cancellation
along a sequence with $(T^m z,O^m)\to(z,I)$ to deduce the following corollary.

\begin{corollary}\label{cor:alg-nonzero}
Under \eqref{eq:gap}, the conditional law of $y$ given $B$ is
almost surely non-atomic.
\end{corollary}

\subsection{Conditional measures in stable and horizontal coordinates}

To prove
Proposition~\ref{prop:alg-slope} we first determine the polynomial
relations satisfied by $y$ conditional on $B$.

\emph{Conditional measures in the stable coordinate.}
Put
\[
 \nu_B=\operatorname{Law}_\mu(y\mid B),\qquad
 \mathcal A(B)=\operatorname{aff}(\operatorname{supp}\nu_B).
\]
Write $L(B)$ for the direction space of $\mathcal A(B)$ and put
$L_i(B)=L(B)\cap V_i$.
These spaces are measurable since $L(B)$ is the range of the
covariance matrix of $\nu_B$ and $\mathcal A(B)$ its translate
by the mean of $\nu_B$.

\begin{lemma}\label{lem:alg-span}
For almost every $B$ and every polynomial $P:V_{\mathrm s}\to\mathbb R$,
\[
 P|_{\operatorname{supp}\nu_B}\equiv0
 \quad\Longleftrightarrow\quad
 P|_{\mathcal A(B)}\equiv0.
\]
Moreover, $L(B)=\bigoplus_i L_i(B)$ and
\[
 \mathcal A(B')=A\mathcal A(B)-E_1\eta_{\mathrm s},\qquad
 L_i(B')=O_iL_i(B).
\]
\end{lemma}

\begin{proof}
Put $K(B)=\operatorname{supp}\nu_B$, $K=K(B)$ and $L=L(B)$.
Since $B$ determines $B'$ and $E_1$, conditioning
$y'=Ay-E_1\eta_{\mathrm s}\in K(B')$ on $B$ gives
\[
 \begin{aligned}
 &AK(B)-E_1\eta_{\mathrm s}\subseteq K(B'),\\
 &A\mathcal A(B)-E_1\eta_{\mathrm s}\subseteq \mathcal A(B').
 \end{aligned}
\]
Since $A$ is invertible and $\dim\mathcal A(B')$ has the same law
as $\dim\mathcal A(B)$, the second inclusion is an equality almost surely. In particular,
\[
 L_i(B')=AL(B)\cap V_i=A(L(B)\cap V_i)=O_iL_i(B).
\]

Grouping the terms in $s$ by weight, write
\[
 P(p+s)=\sum_t P_{p,t}(s),\qquad
 P_{p,t}(A^Ns)=b^{-tN}P_{p,t}(O^Ns).
\]

\textbf{Claim.} Almost surely, for every polynomial $P$ on $V_{\mathrm s}$,
\[
 P|_K=0\quad\Longrightarrow\quad
 P_{p,t}(q-p)=0\qquad(p,q\in K,\ \text{all }t).
\]

Apply Poincar\'e recurrence to
\[
 (z,R)\longmapsto(T^{-1}z,OR)
 \quad\text{on}\quad K_b\times\overline{\langle O\rangle}
\]
with the product of $\mu$ and normalized Haar measure. Use the
preimages of a countable base under $(z,R)\mapsto(\nu_{B(z)},y(z),R)$.
Since $O^NR\to R$ implies $O^N\to I$, Fubini's theorem gives, for
almost every $z$, a sequence $N\to\infty$ along which
\[
 \nu_{B_{-N}}\longrightarrow\nu_B\quad\text{weakly},\qquad
 y_{-N}\longrightarrow y,\qquad O^N\longrightarrow I.
\]

Suppose some $P$ vanishing on $K$ violates the claim for $p=y$. Choose
\[
 t=\min\{w:P_{y,w}|_{K-y}\not\equiv0\},\qquad
 q\in K\quad\text{with}\quad P_{y,t}(q-y)\ne0.
\]
By weak convergence there are $q_N\in K(B_{-N})$ with $q_N\to q$.
Put $s_N=q_N-y_{-N}$.
By the iterated support inclusion,
\[
 A^Ns_N\in A^N(K(B_{-N})-y_{-N})\subseteq K-y,\qquad
 O^Ns_N\longrightarrow q-y.
\]
Thus $P_{y,w}(A^Ns_N)=0$ for $w<t$ and
\[
 \begin{aligned}
 0=b^{tN}P(y+A^Ns_N)
  =\sum_{w\ge t}b^{-(w-t)N}P_{y,w}(O^Ns_N)
  \longrightarrow P_{y,t}(q-y)\ne0.
 \end{aligned}
\]

Since the same sequence of return times $N$ works for all $P$, disintegration of $\mu$ shows
that for almost every $B$ and $\nu_B$-almost every $p$ the conclusion
holds for all $P$ simultaneously. Continuity in $p$ extends the claim to $K$.

For $p\in K$ and $a\in L^\perp$, apply the claim to
$P(s)=\langle a,s-p\rangle$. Since the $\tau_i$ are distinct,
\[
 \begin{aligned}
 &0=P_{p,\tau_i}(q-p)=\langle a_i,q_i-p_i\rangle
     \qquad(q\in K),\\
 &q_i-p_i\in L_i(B),\qquad
 L=\operatorname{span}(K-p)=\bigoplus_i L_i(B).
 \end{aligned}
\]

For $P|_K=0$, the claim and the weighted
Euler identity give
\[
 0=\sum_t t P_{p,t}(q-p)
  =\sum_i\tau_i\langle q_i-p_i,\nabla_i P(q)\rangle
  \qquad(p,q\in K).
\]
Since $\operatorname{span}(q-K)=L$, taking $v\in L_i(B)$ gives
\[
 0=\sum_j\tau_j\langle v_j,\nabla_jP(q)\rangle
  =\tau_i\partial_v P(q).
\]
Thus $\partial_v P|_K=0$ for all $v\in L$.
Iteration and Taylor's formula give
\[
 P(q+v)=\sum_{j\ge0}\frac{\partial_v^j P(q)}{j!}=0
 \qquad(q\in K,\ v\in L).
\]
\end{proof}

\emph{Conditional measures in the horizontal coordinate.}
Put
\[
 \Theta=(t_+,t_0,(w_j^\circ)_{j\ge0},\mathcal A(B)),\qquad
 U=(\mathbf E^-,\Theta).
\]
By Section~\ref{sec:alg-chart},
$B\simeq(\mathbf E^+,\Theta)$ and $U$ determines $y$ and all the
functions $\theta_j$. Put $w=z-\mathbf q_b(x)$ and $V=\Delta_w(x)$.
By \eqref{eq:alg-split},
\[
 \begin{aligned}
 &x^{\mathrm{sc}}-x=\pi_1(t_++t_0+y),&
 &w=w^{\mathrm{sc}}+\mathbf q_b(x^{\mathrm{sc}}-x),\\
 &w_j=w_j^\circ+\pi_1A^jy,&
 &\theta_j(u,y)=b^ju+w_j.
 \end{aligned}
\]

\begin{lemma}\label{lem:alg-max}
We have
\[
 U'\simeq(U,E_1),\qquad V=\Delta_w(E_1\eta_b/b)+\lambda V'.
\]
The conditional laws
\[
 \nu_U=\operatorname{Law}_\mu(x\mid U),\qquad
 \operatorname{Law}_\mu(x\mid U,V),\qquad
 \operatorname{Law}_\mu(V\mid U)
\]
are almost surely exact dimensional with dimensions $d_\mu$, $e_\mu$
and $\gamma_\mu$, respectively.
\end{lemma}

\begin{proof}
By Section~\ref{sec:alg-chart} and Lemma~\ref{lem:alg-span},
using $w_0^\circ=\pi_1(t_++t_0)$, we have
\[
 (\Theta',E_1)\simeq(\Theta,E_1),\qquad
 (\mathbf E^-)'=(E_1,\mathbf E^-),\qquad U'\simeq(U,E_1).
\]
Since $w'=Tw+\mathbf q_b(E_1\eta_b)$, the height recursion follows from
\eqref{phys:recenter-all} with $n=1$ at $E_1\eta_b/b$.

\textbf{Claim.} $U\simeq U_{k-1}^{\mathrm{sc}}$.

For $p,z\in K_b$ put $t=x(p)-x(z)$.
By Lemma~\ref{lem:tr-fibers}\,\refpart{(ii)}
at time $k-1$ and the recurrence for $\mathbf z_j$,
\[
 \begin{aligned}
 U_{k-1}^{\mathrm{sc}}(p)=U_{k-1}^{\mathrm{sc}}(z)
 &\iff p=z+\mathbf q_b(t),\quad
          \mathbf p_j-\mathbf z_j=b^jtv_b\quad(j\le0)\\
 &\iff w(p)=w(z),\quad \mathbf p_0-\mathbf z_0=tv_b,\quad
          \mathbf E^-(p)=\mathbf E^-(z).
 \end{aligned}
\]
Here \eqref{eq:alg-split} gives the coefficient $t$ of $v_b$ in
$\mathbf p_0-\mathbf z_0$, and the second equivalence uses $M^{-1}v_b=b^{-1}v_b$.
Since $(\mathbf E^-,t_+,t_0)$ determines $y$ and $(w_j^\circ)_{j<0}$,
\[
 U_{k-1}^{\mathrm{sc}}\simeq
 (\mathbf E^-,t_+,t_0,(w_j^\circ)_{j\ge0}).
\]

Write $\pi_H$ for orthogonal projection onto $H$
and put $\Lambda=\pi_{L(B)}$. By Lemma~\ref{lem:alg-span},
\[
 L(B')=OL(B),\qquad \Lambda\circ T^m=O^m\Lambda O^{-m}.
\]
By Lemma~\ref{lem:tr-carries}\,\refpart{(ii)} and the definition of $c_j$,
\[
 U_m^{\mathrm{sc}}\simeq(U^{\mathrm{sc}},c_1,\ldots,c_m),\qquad
 x^{\mathrm{sc}}=\sum_{j=1}^m b^{-j}c_j+b^{-m}\widetilde z_m.
\]
Since $(U^{\mathrm{sc}},x^{\mathrm{sc}})$ determines $z$ by
Lemma~\ref{lem:tr-fibers}\,\refpart{(i)}, we have
$\sigma(U_m^{\mathrm{sc}})\uparrow\sigma(z)$.
Hence by stationarity, orthogonality and martingale convergence,
\[
 \begin{aligned}
 \mathbb E\|\Lambda-\mathbb E(\Lambda\mid U^{\mathrm{sc}})\|^2
 &=\mathbb E\|\Lambda\circ T^m-\mathbb E(\Lambda\circ T^m\mid U_m^{\mathrm{sc}})\|^2\\
 &=\mathbb E\|\Lambda-\mathbb E(\Lambda\mid U_m^{\mathrm{sc}})\|^2
 \longrightarrow0.
 \end{aligned}
\]
Thus $U^{\mathrm{sc}}$ determines $L(B)$ and $U_{k-1}^{\mathrm{sc}}$
determines $\mathcal A(B)=y+L(B)$ almost surely. This proves the claim.

On each $U_{k-1}^{\mathrm{sc}}$-fiber, by
\eqref{phys:recenter-all} and \eqref{eq:tr-level},
\[
 \begin{aligned}
 &x^{\mathrm{sc}}(T^{k-1}p)-x^{\mathrm{sc}}(T^{k-1}z)
 =b^{k-1}t,\\
 &\begin{aligned}[t]
   V(p)-V(z)&=\Delta_z(t)\\
   &=\lambda^{k-1}\bigl(V^{\mathrm{sc}}(T^{k-1}p)-V^{\mathrm{sc}}(T^{k-1}z)\bigr).
 \end{aligned}
 \end{aligned}
\]
Thus $(U,V)\simeq(U^{\mathrm{sc}},V^{\mathrm{sc}})\circ T^{k-1}$.
Since similarities preserve exact dimensionality and dimension,
the assertions follow from stationarity and Proposition~\ref{prop:information-rates}.
\end{proof}

By iteration,
\[
 \begin{aligned}
 &(\Theta,\mathbf E_j^+)\simeq(\Theta_j,\mathbf E_j^+),&
 &U_j\simeq(U,\mathbf E_j^+),\\
 &(\Theta,\mathbf E_j^-)\simeq(\Theta_{-j},\mathbf E_j^-),&
 &B_{-j}\simeq(B,\mathbf E_j^-).
 \end{aligned}
\]
The chain rule and stationarity give
\begin{equation}\label{eq:alg-mutual}
 \begin{aligned}
 &I(\mathbf E_n^+;\mathbf E^-\mid\Theta)
 =\sum_{j=0}^{n-1}\big(H(E_1\mid\Theta,\mathbf E_j^-)
                         -H(E_1\mid U)\big)=o(n),\\
 &I(\mathbf E_n^-;\mathbf E^+\mid\Theta)
 =\sum_{j=0}^{n-1}\big(H(E_0\mid\Theta,\mathbf E_j^+)
                         -H(E_0\mid B)\big)=o(n),
 \end{aligned}
\end{equation}
where the estimates follow by martingale convergence and averaging.

\subsection{Mass on hyperplanes and the slope identity}\label{sec:alg-projection}

By Lemma~\ref{lem:alg-span} and ergodicity,
the dimensions of the $L_i(B)$ are almost surely constant.
Choose an orthonormal basis of each $L_i(B)$ measurably as a
function of the subspace. In these coordinates on
$L(B)=\bigoplus_i L_i(B)$, we write $\mathbf a_i\in\mathbb Z_{\ge0}^{\dim L_i(B)}$
for the exponents of the coordinates of $\pi_{L_i(B)}s$. Put
\[
 \mathbf m(s)=
 \bigl((\pi_{L(B)}s)^{\mathbf a}\bigr)_{|\mathbf a|_\tau\le\delta}
 \qquad(s\in V_{\mathrm s}).
\]
The index $\mathbf a=0$ gives the constant entry $1$.
Since $\pi_{L(B)}$ restricts to a translation from $\mathcal A(B)$
onto $L(B)$, the entries of $\mathbf m$ form a basis for the
polynomials of weight at most $\delta$ on $\mathcal A(B)$.

Identify linear functionals with vectors and put
\begin{equation}\label{eq:alg-mark}
 \Pi=(Z,\mathbf m(y)),\qquad
 \sigma_B=\operatorname{Law}_\mu(\Pi\mid B).
\end{equation}
Note that $1\le\|\Pi\|\lesssim1$.

We prove the following projection estimate in \S\ref{sec:alg-magnifications}.

\begin{lemma}\label{lem:alg-magnifications}
Under \eqref{eq:gap},
\[
 \mathbb E\big[\max_H\sigma_B(H)\big]>0,
\]
where $H$ ranges over all linear hyperplanes.
\end{lemma}

\begin{proof}[Proof of Proposition~\ref{prop:alg-slope}]
By Lemma~\ref{lem:alg-span} and $AV_i=V_i$ for all $i$,
\[
 \mathcal A(B')=A\mathcal A(B)-E_1\eta_{\mathrm s},\qquad
 \operatorname{wt}\big(P(A\,\cdot-E_1\eta_{\mathrm s})\big)=\operatorname{wt}P
\]
for every polynomial $P$ on $V_{\mathrm s}$.
Hence the entries of $(\mathbf m\circ T)(As-E_1\eta_{\mathrm s})$ form another basis
for the polynomials of weight at most $\delta$ on $\mathcal A(B)$.
By Lemma~\ref{lem:alg-taylor}\,\refpart{(ii)}, we may therefore write,
for $s\in\mathcal A(B)$,
\[
 (\mathbf m\circ T)(As-E_1\eta_{\mathrm s})=M_B\mathbf m(s),\qquad
 b^{-\delta}Q_B(s)=u_B^\top\mathbf m(s),
\]
where $M_B,u_B$ are $B$-measurable and $M_B$ is invertible.
Taking $s=y$, we obtain
\[
 \Pi\circ T
 =\begin{pmatrix}
 b^{-\delta}(Z+Q_B(y))\\
 (\mathbf m\circ T)(Ay-E_1\eta_{\mathrm s})
 \end{pmatrix}
 =\begin{pmatrix} b^{-\delta}&u_B^\top\\0&M_B\end{pmatrix}\Pi.
\]

For each $N\ge1$, iteration gives $\Pi=R(\Pi\circ T^{-N})$, where
$R$ is invertible and determined by $B_{-N}$.
By stationarity and $B_{-N}\simeq(B,\mathbf E^-_N)$,
\[
 \operatorname{Law}_\mu(\Pi\mid B,\mathbf E^-_N)
 =R_*\operatorname{Law}_\mu(\Pi\circ T^{-N}\mid B_{-N})
 =R_*\sigma_{B_{-N}}.
\]
Since $\max_H(R_*\sigma)(H)=\max_H\sigma(R^{-1}H)=\max_H\sigma(H)$,
the ergodic theorem for $T^{-1}$ gives
\[
 \begin{aligned}
 &\frac1n\sum_{N=1}^n
 \max_H\mu\{\Pi\in H\mid B,\mathbf E^-_N\}\\
 &\quad=\frac1n\sum_{N=1}^n\max_H\sigma_{B_{-N}}(H)
 \longrightarrow\mathbb E\big[\max_H\sigma_B(H)\big]
 \qquad\text{almost surely}.
 \end{aligned}
\]
By disintegration and Lemma~\ref{lem:alg-magnifications}, fix $B$
for which this convergence holds $\mu(\cdot\mid B)$-almost surely
and $\sigma_B(H_0)>0$ for some hyperplane $H_0$.
For this $B$, conditioning on $\mathbf E^-_N=e$ amounts to
normalizing the restriction of $\mu(\cdot\mid B)$ to
$\{\mathbf E^-_N=e\}$ whenever this set has positive conditional measure.
Since $(B,\mathbf E^-)$ determines $\Pi$, martingale convergence
and averaging give, almost surely on $\{\Pi\in H_0\}$,
\[
 \begin{aligned}
 1=\mathbf1_{H_0}(\Pi)
 &=\lim_{N\to\infty}\mu\{\Pi\in H_0\mid B,\mathbf E^-_N\}\\
 &=\lim_{n\to\infty}\frac1n\sum_{N=1}^n
   \mu\{\Pi\in H_0\mid B,\mathbf E^-_N\}\\
 &\le\lim_{n\to\infty}\frac1n\sum_{N=1}^n
   \max_H\mu\{\Pi\in H\mid B,\mathbf E^-_N\}\\
 &=\mathbb E\big[\max_H\sigma_B(H)\big]\le1.
 \end{aligned}
\]
Hence $\max_H\sigma_B(H)=1$ almost surely.

For almost every $B$, let $(a,v)\ne0$ be normal to a hyperplane
of full $\sigma_B$-measure. Since the entries of $\mathbf m$ are linearly
independent on $\mathcal A(B)$, Lemma~\ref{lem:alg-span} and continuity give
\[
 u^\top\mathbb E[\mathbf m(y)\mathbf m(y)^\top\mid B]u
 =\int |u^\top\mathbf m(s)|^2\,\mathrm d\nu_B(s)>0
 \qquad(u\ne0).
\]
Under $\mu(\cdot\mid B)$, $aZ+v^\top\mathbf m(y)=0$, so
\[
 \mathbb E[\mathbf m(y)\mathbf m(y)^\top\mid B]v
 =\mathbb E[\mathbf m(y)(v^\top\mathbf m(y))\mid B]
 =-a\mathbb E[\mathbf m(y)Z\mid B].
\]
By positive definiteness, $a\ne0$ and $Z=P_B(y)$, where
\[
 P_B(s)=-v^\top\mathbf m(s)/a
 =\mathbf m(s)^\top
 \mathbb E[\mathbf m(y)\mathbf m(y)^\top\mid B]^{-1}
 \mathbb E[\mathbf m(y)Z\mid B]
\]
has $B$-measurable coefficients and weight at most $\delta$.
\end{proof}

\subsection{Recurrence and polynomial cancellation}\label{sec:alg-resampling}

For $q\ge1$ we work on $(K_b^q,\mathbb P)$, where
\[
 \mathbb P=\int\mu(\cdot\mid B=\beta)^{\otimes q}\,\mathrm d(B_*\mu)(\beta).
\]
The coordinate maps $z^{(1)},\ldots,z^{(q)}$ each have law $\mu$ and are
independent given their common value of $B$.
Put $z=z^{(1)}$ and write $X^{(\iota)}=X(z^{(\iota)})$ for any
observable $X$ on $K_b$. A hat denotes evaluation at a second
tuple $(\widehat z^{(\iota)})_{\iota=1}^q$, in particular
$\widehat X^{(\iota)}=X(\widehat z^{(\iota)})$ and
$\widehat X=\widehat X^{(1)}$. By $B$-measurability,
\[
 (x^{(\iota)},\Theta^{(\iota)},\mathbf m^{(\iota)})
 =(x,\Theta,\mathbf m)\qquad(1\le\iota\le q).
\]
Put $S_z=(\operatorname{supp}\nu_U)-x
=\{t:x+t\in\operatorname{supp}\nu_U\}$.

\begin{proposition}\label{prop:alg-cancellation}
Suppose that $Z=P_B(y)$ almost surely, with $P_B$ as in
Proposition~\ref{prop:alg-slope}. Almost surely there are integers
$m_j\to\infty$ with
\[
 (T^{m_j}z,O^{m_j})\longrightarrow(z,I)
\]
such that for every $t\in S_z$ there are $t_j\to t$ with the following
property. For every $(\omega_1,\ldots,\omega_q)\in\mathbb R^q$ satisfying
\[
 \sum_{\iota=1}^q \omega_\iota\mathbf m(y^{(\iota)})=0,
\]
we have
\begin{equation}
 \sum_{\iota=1}^q \omega_\iota
 F^{(\iota)}(x+b^{-m_j}t_j,y^{(\iota)})=o(b^{-a m_j})
 \qquad(a>0).
\end{equation}
\end{proposition}

We first prove the following recurrence lemma.

\begin{lemma}\label{lem:alg-recurrence}
Let $W_K$ be finite-valued measurable functions on $K_b^q$ with
\[
I(B;W_K\mid U)=o(K),
\]
and let $\Omega_0\subseteq K_b^q$ satisfy
$\mathbb P(\Omega_0)=1$. Almost surely there are integers
$m_j,K_j\to\infty$ with
\[
 K_j\ge jm_j,\qquad (T^{m_j}z,O^{m_j})\longrightarrow(z,I)
\]
such that for every $t\in S_z$ there are points
$(\widehat z^{(1)},\ldots,\widehat z^{(q)})\in\Omega_0$, depending
on $t$ and $j$, with
\[
 (\widehat U,\widehat W_{K_j})=(U,W_{K_j}),\qquad
 b^{m_j}(\widehat x-x)\longrightarrow t.
\]
\end{lemma}

\begin{proof}
Fix a compatible metric $d$ on $K_b$. For $j\ge1$ write
\[
 \begin{aligned}
 &p_j(U)=\operatorname{Law}_\mu(\mathbf E_j^+\mid U),\\
 &p_{j,m,K}=\operatorname{Law}_{\mathbb P}(\mathbf E_j^+\circ T^m\mid U_m,W_K).
 \end{aligned}
\]

\textbf{Claim.}
Almost surely, for each $j\ge1$ there are integers $N>m\ge j$ with
\[
 \begin{aligned}
 &d(T^mz,z)+|x_m-x|+\|O^m-I\|<1/j,\\
 &\operatorname{supp}p_j(U)\subseteq\operatorname{supp}p_{j,m,jN}.
 \end{aligned}
\]

Fix $j\ge1$ and choose $0<\varepsilon_j<\min\{p_j(U)(e):p_j(U)(e)>0\}$.
Let $R_j$ consist of the integers $m\ge j$ satisfying the first
inequality in the claim and
\[
 p_j(U_m)(e)>\varepsilon_j\qquad(e\in\operatorname{supp}p_j(U)).
\]
As in the proof of Lemma~\ref{lem:alg-span}, consider
\[
 (z,Q)\longmapsto(Tz,OQ)
 \quad\text{on}\quad K_b\times\overline{\langle O\rangle}
\]
with $\mu\times m_O$, where $m_O$ is Haar probability.
For the preimages $\Omega$ of a countable base under
$(z,Q)\mapsto(z,x,p_j(U),Q)$, Birkhoff's theorem gives
\[
 \lim_{N\to\infty}\frac1N\sum_{m=0}^{N-1}\mathbf1_{\Omega}(T^mz,O^mQ)>0
 \quad\text{a.e. on }\Omega.
\]

By Fubini's theorem, for $\mu$-almost every $z$ we may fix $Q$ for
which the above holds for every $\Omega\ni(z,Q)$. Since
$\|O^mQ-Q\|=\|O^m-I\|$, by the choice of $\varepsilon_j$ we may take
such an $\Omega$ with
\[
 \{m\ge j:(T^mz,O^mQ)\in \Omega\}\subseteq R_j.
\]
Hence
\[
 \liminf_{N\to\infty}\frac{\#(R_j\cap[0,N))}{N}
 \ge\lim_{N\to\infty}\frac1N
 \sum_{m=j}^{N-1}\mathbf1_{\Omega}(T^mz,O^mQ)>0.
\]

Since $T_*\mu=\mu$,
$p_j(U_m)=\operatorname{Law}_{\mathbb P}(\mathbf E_j^+\circ T^m\mid U_m)$.
For $K=jN$, Pinsker's inequality and the chain rule with
$U_m\simeq(U,\mathbf E_m^+)$ give
\[
 \begin{aligned}
 \sum_{m=0}^{N-1}\mathbb E_{\mathbb P}\|p_{j,m,K}-p_j(U_m)\|_{\mathrm{TV}}^2
 &\lesssim\sum_{m=0}^{N-1}I(\mathbf E_j^+\circ T^m;W_K\mid U_m)\\
 &=\sum_{m=0}^{N-1}\sum_{r=m}^{m+j-1}I(E_{r+1};W_K\mid U_r)\\
 &\le jI(\mathbf E_{N+j-1}^+;W_K\mid U)\\
 &\le jI(B;W_K\mid U)=o(N).
 \end{aligned}
\]
Hence by Fatou's lemma, almost surely for every $j\ge1$,
\[
 \liminf_{N\to\infty}\frac1N\sum_{m=0}^{N-1}
 \|p_{j,m,jN}-p_j(U_m)\|_{\mathrm{TV}}^2=0.
\]

Since $R_j$ has positive lower density and the preceding liminf is zero, we may choose $N$ such that
\[
 \sum_{m=0}^{N-1}\|p_{j,m,jN}-p_j(U_m)\|_{\mathrm{TV}}^2
 <\varepsilon_j^2\#(R_j\cap[0,N)).
\]
Hence for some $m\in R_j\cap[0,N)$,
\[
 \|p_{j,m,jN}-p_j(U_m)\|_{\mathrm{TV}}<\varepsilon_j.
\]
For every $e\in\operatorname{supp}p_j(U)$,
\[
 \begin{aligned}
 p_{j,m,jN}(e)
 &\ge p_j(U_m)(e)-\|p_{j,m,jN}-p_j(U_m)\|_{\mathrm{TV}}\\
 &>\varepsilon_j-\varepsilon_j=0.
 \end{aligned}
\]
This proves the claim.

For each $j$ choose $N>m_j\ge j$ as in the claim and put $K_j=jN$.
Fix $t\in S_z$. Since $x+t\in\operatorname{supp}\nu_U$, compactness of the product of the finite carry alphabets
and uniform convergence of the series for $x$ give
$(e_r)_{r\ge1}\in\operatorname{supp}\operatorname{Law}_\mu(\mathbf E^+\mid U)$
with
\[
 x+t=\eta_b\sum_{r\ge1}b^{-r}e_r.
\]
By the claim, for every $j\ge1$,
\[
 (e_1,\ldots,e_j)\in\operatorname{supp}p_j(U)
 \subseteq\operatorname{supp}p_{j,m_j,K_j}.
\]

Disintegrating $\mathbb P$ over
$(U_m,W_K)\simeq(U,\mathbf E_m^+,W_K)$ for all $m,K$ and using
$\mathbb P(\Omega_0)=1$, we may therefore choose, for $m=m_j$ and
$K=K_j$, a point $(\widehat z^{(1)},\ldots,\widehat z^{(q)})\in\Omega_0$
with
\[
 (\widehat U,\widehat{\mathbf E}_{m+j}^+,\widehat W_K)
 =\bigl(U,(E_1,\ldots,E_m,e_1,\ldots,e_j),W_K\bigr).
\]
Hence
\[
 \begin{aligned}
 b^m(\widehat x-x)
 &=\widehat x_m-x_m\\
 &=x+t-x_m+\eta_b\sum_{r>j}b^{-r}(\widehat E_{m+r}-e_r)\\
 &=t+O(j^{-1}+b^{-j})\longrightarrow t.
 \end{aligned}
\]
\end{proof}

\begin{proof}[Proof of Proposition~\ref{prop:alg-cancellation}]
Since $y^{(\iota)}\in\mathcal A(B)$ for all $\iota$, the condition on
$\omega_1,\ldots,\omega_q$ is equivalent to
\[
 \sum_{\iota=1}^q \omega_\iota P(y^{(\iota)})=0
 \qquad\text{for every polynomial $P$ of weight at most $\delta$}.
\]

Fix $R$ such that $\|y\|\le R$ on $K_b$ and put
\[
 W_K=\left(
 \mathbf1_{\{\sup_{\|s\|\le R}\|\nabla P_B(s)\|\le K\}},
 (\mathbf E_K^{-,(\iota)})_{\iota=2}^q
 \right).
\]
By conditional independence given $B$, subadditivity and \eqref{eq:alg-mutual},
\[
 \begin{aligned}
 I(B;W_K\mid U)
 &\le 1+H\bigl((\mathbf E_K^{-,(\iota)})_{\iota=2}^q\mid U\bigr)\\
 &\quad-H\bigl((\mathbf E_K^{-,(\iota)})_{\iota=2}^q\mid B,U\bigr)\\
 &\le 1+(q-1)\bigl(H(\mathbf E_K^-\mid\Theta)-H(\mathbf E_K^-\mid B)\bigr)\\
 &=1+(q-1)I(\mathbf E_K^-;\mathbf E^+\mid\Theta)\\
 &=o(K).
 \end{aligned}
\]

Apply Lemma~\ref{lem:alg-recurrence} with $W_K$ and the set of full $\mathbb P$-measure
\[
 \Omega_0=\{\operatorname{wt}P_B\le\delta\}\cap\bigcap_{\iota=1}^q
 \bigl\{(B^{(\iota)},x^{(\iota)},\Theta^{(\iota)},Z^{(\iota)})
 =(B,x,\Theta,P_B(y^{(\iota)}))\bigr\}.
\]
Fix $t\in S_z$ and write $m=m_j$, $K=K_j$. Choose $t_j\to t$ and
$(\widehat z^{(1)},\ldots,\widehat z^{(q)})\in\Omega_0$ with
\[
 (\widehat U,\widehat W_K,\widehat x)=(U,W_K,x+b^{-m}t_j).
\]
By the definition of $\Omega_0$,
\[
 \widehat F^{(\iota)}(\widehat x,\widehat y^{(\iota)})
 =P_{\widehat B}(\widehat y^{(\iota)})\qquad(1\le\iota\le q).
\]
By $U=(\mathbf E^-,\Theta)$ and the definition of $W_K$,
\[
 (\widehat\Theta,\widehat{\mathbf E}_K^{-,(\iota)})
 =(\Theta,\mathbf E_K^{-,(\iota)})\qquad(1\le\iota\le q).
\]

Fix $\iota$ and omit the superscript $(\iota)$ throughout the following estimates. Choose $0<\rho<\delta$
with $\|A^r\|\lesssim b^{-\rho r}$ for $r\ge0$.
By Section~\ref{sec:alg-chart}, $\widehat\theta_n=\theta_n$ for $n\ge-K$,
and for $0\le r\le K$,
\[
 \begin{aligned}
 \|A^{-r}(\widehat y-y)\|
 =\|\widehat y_{-r}-y_{-r}\|
 =\|A^{K-r}(\widehat y_{-K}-y_{-K})\|
 \lesssim b^{-\rho(K-r)}.
 \end{aligned}
\]
By the definition of $F$ and Lemma~\ref{lem:alg-taylor}\,\refpart{(i)},
\[
 \begin{aligned}
 &|F(\widehat x,y)-\widehat F(\widehat x,\widehat y)|\\
 &\lesssim\sum_{r>K}b^{-\delta r}
 +\sum_{r=1}^K b^{-\delta r}\|A^{-r}(\widehat y-y)\|
 +\|\widehat y-y\|\\
 &\lesssim b^{-\delta K}
 +b^{-\rho K}\left(1+\sum_{r=1}^K b^{-(\delta-\rho)r}\right)\\
 &\lesssim b^{-\rho K}.
 \end{aligned}
\]
Since $\widehat W_K=W_K$, for all large $j$,
$\sup_{\|s\|\le R}\|\nabla P_{\widehat B}(s)\|\le K$.
Thus, for $1\le\iota\le q$,
\[
 \begin{aligned}
 F^{(\iota)}(x+b^{-m}t_j,y^{(\iota)})
 &=\widehat F^{(\iota)}(\widehat x,\widehat y^{(\iota)})+O(b^{-\rho K})\\
 &=P_{\widehat B}(\widehat y^{(\iota)})+O(b^{-\rho K})\\
 &=P_{\widehat B}(y^{(\iota)})+O(Kb^{-\rho K}).
 \end{aligned}
\]
Since $P_{\widehat B}$ has weight at most $\delta$ and $K\ge jm$,
\begin{align*}
 \left|\sum_{\iota=1}^q \omega_\iota F^{(\iota)}(x+b^{-m}t_j,y^{(\iota)})\right|
 &\le\left|\sum_{\iota=1}^q \omega_\iota P_{\widehat B}(y^{(\iota)})\right|
 +CKb^{-\rho K}\sum_{\iota=1}^q|\omega_\iota|\\
 &=o(b^{-am})\qquad(a>0).
\end{align*}
\end{proof}

\begin{proof}[Proof of Corollary~\ref{cor:alg-nonzero}]
Take $q=2$.
By conditional independence given $B$,
\[
 \mathbb P\{y^{(1)}=y^{(2)}\mid B\}
 =\int\nu_B(\{s\})\,\mathrm d\nu_B(s).
\]
It suffices to prove that
$\mathbb P\{y^{(1)}=y^{(2)}\}=\mathbb P\{z=z^{(2)}\}=0$.

\textbf{Claim 1.} $\Delta_{z^{(2)}}=\Delta_z$ almost surely on $\{y^{(1)}=y^{(2)}\}$.

Suppose $y^{(1)}=y^{(2)}=p$ and put $R=\Delta_z-\Delta_{z^{(2)}}$.
By Section~\ref{sec:alg-chart},
\[
 z_j=\theta_j^{(1)}(x,p)=\theta_j^{(2)}(x,p)=z_j^{(2)}
 \qquad(j\ge0),
\]
and by \eqref{eq:alg-T},
\[
 \begin{aligned}
 R'(h)
 &=\sum_{j<0}b^{\delta j}
 \bigl(\phi'(z_j+b^jh)-\phi'(z_j^{(2)}+b^jh)\bigr)\\
 &=F^{(1)}(x+h,p)-F^{(2)}(x+h,p).
 \end{aligned}
\]
The summands in the series for $R'$ are uniformly $O(b^{\delta j})$ in a strip about $\mathbb R$, so $R'$ is real analytic.

By Lemma~\ref{lem:alg-max} and \eqref{eq:gap}, almost surely
\[
 \dim_{\mathrm H}S_z\ge d_\mu\ge e_\mu>0.
\]
Fix $0\ne t\in S_z$. Since $\mathbf m^{(1)}(p)=\mathbf m^{(2)}(p)$,
Propositions~\ref{prop:alg-slope} and~\ref{prop:alg-cancellation}
with $(\omega_1,\omega_2)=(1,-1)$ give $m_j\to\infty$ and $t_j\to t$ with
\[
 R'(b^{-m_j}t_j)=o(b^{-am_j})=o(|b^{-m_j}t_j|^a)
 \qquad(a>0).
\]
Thus $R'\equiv0$, since otherwise $R'$ would have finite order of
vanishing at $0$. Hence $R\equiv R(0)=0$, proving Claim~1.

\textbf{Claim 2.}
$\mathbb P\{y^{(1)}=y^{(2)}\}=\mathbb P\{z=z^{(2)}\}$.

Suppose $y^{(1)}=y^{(2)}$ and $h=z^{(2)}-z\in K_b\setminus\{0\}$.
Since $h_j=0$ for $j\ge0$, we have
\[
 \overline{\langle h_j:j\in\mathbb Z\rangle}=\mathbb T.
\]
Indeed, otherwise the closed subgroup generated by the $h_j$ is finite, so $h$ has finite order.
Take $g\in\langle h\rangle$ of prime order $r$ and put
\[
 N=\max\{j:g_j\ne0\},\qquad i_0=\min\{i:r\nmid l_i\},
\]
where $i_0$ exists by primitivity of $P_b(X)$. The phase recurrence at $N-i_0$ gives
\[
 0=\sum_{i=0}^k l_i g_{N-i_0+i}
 =\sum_{i=i_0}^k l_i g_{N-i_0+i}
 =l_{i_0}g_N\ne0.
\]

Put $H=\overline{\langle T^nh:n\in\mathbb Z\rangle}$. Then
\[
 \{g_j:g\in H\}
 =\overline{\langle h_{j+n}:n\in\mathbb Z\rangle}
 =\mathbb T\qquad(j\in\mathbb Z).
\]
By Claim~1 and~\eqref{phys:recenter-all},
\[
 \Delta_{T^n(z^{(2)}+\mathbf q_b(s))}
 =\Delta_{T^n(z+\mathbf q_b(s))}
 \qquad(n\in\mathbb Z,\ s\in\mathbb R).
\]
By density of $\mathbf q_b(\mathbb R)$ in $K_b$ and continuity of $a\mapsto\Delta_a$,
\[
 \Delta_{a+T^nh}=\Delta_a
 \qquad(a\in K_b,\ n\in\mathbb Z).
\]
Thus $\Delta_g=\Delta_0$ for all $g\in H$. With $m_H$ denoting
Haar probability on $H$,
\[
 \begin{aligned}
 \Delta_0(u)
 =\int_H\Delta_g(u)\,\mathrm dm_H(g)
 =\sum_{j\in\mathbb Z}\lambda^j\int_{\mathbb T}
 \bigl(\phi(v+b^ju)-\phi(v)\bigr)\,\mathrm dv=0.
 \end{aligned}
\]
By \eqref{eq:vanishing-increments} with $\psi=0$, this would make
$W$ globally Lipschitz, a contradiction.

\textbf{Claim 3.} $\mathbb P\{z=z^{(2)}\}=0$.

Since $x=b^{-1}(E_1\eta_b+x')$ and $U'\simeq(U,E_1)$,
Lemmas~\ref{lem:affine-information} and~\ref{lem:alg-max} give
\[
 0<d_\mu\log_2 b=I(E_1;x\mid U)\le H(E_1\mid U).
\]
For fixed $\mathbf E_N^+$, the map
\[
 t_0\longmapsto t_0\circ T^N=M^Nt_0-\sum_{j=1}^N E_j M^{N-j}\eta_0
\]
is an isometry since $M|_{V_0}$ is orthogonal. Thus, given $\mathbf E_N^+$, each of $[t_0]_r$
and $[t_0\circ T^N]_r$ determines the other up to $O(1)$ choices. By stationarity and the chain rule, uniformly in $r,N$,
\[
 \begin{aligned}
 &H(\mathbf E_N^+\mid[t_0]_r)-H(\mathbf E_N^-\mid[t_0]_r)\\
 &\quad=H(\mathbf E_N^+\mid[t_0]_r)-H(\mathbf E_N^+\mid[t_0\circ T^N]_r)\\
 &\quad=H([t_0]_r\mid\mathbf E_N^+)-H([t_0\circ T^N]_r\mid\mathbf E_N^+)\\
 &\quad=O(1).
 \end{aligned}
\]
Let $r\to\infty$ for fixed $N$. Since $(t_0,\mathbf E_j^+)\simeq(t_0\circ T^j,\mathbf E_j^+)$,
the chain rule, stationarity and martingale convergence give
\[
 \begin{aligned}
 NH(E_1\mid U)
 &=H(\mathbf E_N^+\mid U)\le H(\mathbf E_N^+\mid t_0)\\
 &=H(\mathbf E_N^-\mid t_0)+O(1)\\
 &=\sum_{j=0}^{N-1}H(E_0\mid t_0,\mathbf E_j^+)+O(1)\\
 &=NH(E_0\mid B)+o(N).
 \end{aligned}
\]
Since $B\circ T^{-1}\simeq(B,E_0)$, the chain rule and the ergodic
theorem give
\[
 \frac1N\imath_\mu(\mathbf E_N^-\mid B)
 =\frac1N\sum_{j=0}^{N-1}\imath_\mu(E_0\mid B)\circ T^{-j}
 \longrightarrow H(E_0\mid B)>0\quad\mu\text{-a.s.}
\]
By conditional independence given $B$, $\operatorname{Law}_{\mathbb P}(z^{(2)}\mid z)=\mu(\cdot\mid B)$, so
\[
 \begin{aligned}
 \mathbb P\{z^{(2)}=z\mid z\}
 &\le\mathbb P\{\mathbf E_N^{-,(2)}=\mathbf E_N^-\mid z\}\\
 &=2^{-\imath_\mu(\mathbf E_N^-\mid B)}
 \longrightarrow0\quad\mu\text{-a.s.}
 \end{aligned}
\]
\end{proof}

\subsection{Projection entropy and exceptional directions}\label{sec:alg-magnifications}

With the multi-indices of $\mathbf m$ in Section~\ref{sec:alg-projection},
put $m=1+\#\{\mathbf a:|\mathbf a|_\tau\le\delta\}$, so that
$\Pi\in\mathbb R^m$.

\begin{fact}
There is a uniformly bounded, uniformly $\alpha$-H\"older vector-valued
function $\mathbf H_\Theta:\mathbb R\to\mathbb R^{m-1}$, determined by $\Theta$ and satisfying
$\mathbf H_\Theta(0)=0$, such that almost surely
\begin{equation}\label{eq:alg-split-graph}
 \Delta_w(u)=\mathbf m(y)\cdot\mathbf H_\Theta(u)
             +\int_0^u F(t,y)\,\mathrm dt
 \qquad(u\in\mathbb R).
\end{equation}
\end{fact}

\begin{proof}
For $j\in\mathbb Z$ put
\[
f_j(u,s)=\lambda^j\bigl(\phi(\theta_j(u,s))-\phi(\theta_j(0,s))\bigr).
\]
Since $\theta_j(t,y)=w_j+b^jt$ and
$\partial_t f_j(t,s)=b^{\delta j}\phi'(\theta_j(t,s))$,
integrating \eqref{eq:alg-T} termwise using
Lemma~\ref{lem:alg-taylor}\,\refpart{(i)} gives
\[
 \Delta_w(u)=\int_0^u F(t,y)\,\mathrm dt+P_\Theta(u,y),
 \qquad
 P_\Theta(u,s)=\sum_{j\ge0}(\mathcal T_{\le\delta}f_j)(u,s).
\]

For $j\ge0$ and multi-indices in the coordinates of $V_{\mathrm s}$,
$A|_{V_i}=b^{-\tau_i}O_i$ gives
$\|\partial_s^{\mathbf a}f_j(\cdot,0)\|_\infty
\lesssim b^{-(\alpha+|\mathbf a|_\tau)j}$ for $|\mathbf a|_\tau\le\delta$.
Thus the series for $P_\Theta(u,\cdot)$ converges coefficientwise,
uniformly in $u$. In the basis of Section~\ref{sec:alg-projection}, write
\[
 P_\Theta(u,s)=\mathbf m(s)\cdot\mathbf H_\Theta(u)
 \qquad(s\in\mathcal A(B)).
\]
Since $\Theta$ determines $(w_j^\circ)_{j\ge0}$ and $\mathcal A(B)$,
it determines both $P_\Theta$ and the basis $\mathbf m$, hence
$\mathbf H_\Theta$. At $u=0$ all coefficients vanish. Taking $s=y$
gives \eqref{eq:alg-split-graph} almost surely.

Since $\mathcal A(B)=\pi_{L(B)^\perp}y+L(B)$ and $\|y\|\lesssim1$,
expansion in the chosen orthonormal coordinates and the chain rule
give, for $r=|u-v|>0$,
\[
 \begin{aligned}
 \|\mathbf H_\Theta(u)-\mathbf H_\Theta(v)\|
 &\lesssim\sum_{j\ge0}\sum_{|\mathbf a|_\tau\le\delta}
 \bigl|\partial_s^{\mathbf a}f_j(u,0)-\partial_s^{\mathbf a}f_j(v,0)\bigr|\\
 &\lesssim\sum_{j\ge0}\sum_{|\mathbf a|_\tau\le\delta}
 b^{-(\alpha+|\mathbf a|_\tau)j}\min\{1,b^jr\}\\
 &\lesssim r\sum_{\substack{j\ge0\\b^jr\le1}} b^{(1-\alpha)j}
       +\sum_{\substack{j\ge0\\b^jr>1}} b^{-\alpha j}
 \lesssim\min\{1,r^\alpha\}.
 \end{aligned}
\]
\end{proof}

By \eqref{eq:alg-split-graph} we may write
\[
 \Delta_w(u)=g_U(u,\mathbf H_\Theta(u)),\qquad
 g_U(u,v)=\mathbf m(y)\cdot v+\int_0^u F(t,y)\,\mathrm dt.
\]
Since
\[
 Dg_U(u,v)=(F(u,y),\mathbf m(y)),
\]
Lemma~\ref{lem:alg-taylor}\,\refpart{(i)} gives
$\|Dg_U\|_{C^\zeta}\lesssim1$.
In particular, putting $Y=(x,\mathbf H_\Theta(x))\in\mathbb R^m$, we have
\begin{equation}\label{eq:alg-linearization}
 V=g_U(Y),\qquad Dg_U(Y)=(Z,\mathbf m(y))=\Pi.
\end{equation}

Since $U$ determines $g_U$, Lemma~\ref{lem:alg-max} gives, for
$\rho_U=\operatorname{Law}_\mu(Y\mid U)$,
\[
 (g_U)_*\rho_U=\operatorname{Law}_\mu(V\mid U),\qquad
 \dim\bigl((g_U)_*\rho_U\bigr)=\gamma_\mu
 \qquad\text{almost surely}.
\]
Let $a$ be uniform on $[0,1)^m$, independently of $z\sim\mu$.
Under the joint law of $(z,a)$, for $i\ge0$ put
\[
 \begin{aligned}
 &\xi_i=2^i(Y-a)-\lfloor2^i(Y-a)\rfloor,\\
 &\widetilde\rho_i=\operatorname{Law}(\xi_i\mid U,a,[Y-a]_i),\\
 &\rho_i=\operatorname{Law}(\xi_i\mid\Theta,a,[Y-a]_i),
 \end{aligned}
\]
where the integer part is taken coordinatewise.
Since $B$ determines $(\Theta,Y)$, \eqref{eq:alg-mark} gives
\[
 \operatorname{Law}(\rho_i,\Pi\mid B,a)=\delta_{\rho_i}\times\sigma_B.
\]

For a linear functional $\pi:\mathbb R^m\to\mathbb R$ and a probability
$\rho$ on $[0,1]^m$, put
\[
 h_\ell(\pi,\rho)=2^\ell\int_0^{2^{-\ell}}
 H(\pi_*\rho,t+\mathcal D_\ell)\,\mathrm dt
 \qquad(\ell\ge1).
\]

Each cell of $t+\mathcal D_\ell$ meets at most two cells of
$\mathcal D_\ell$, and conversely. Averaging in $t$ gives
\[
 \big|h_\ell(\pi,\rho)-H(\pi_*\rho,\mathcal D_\ell)\big|\le1.
\]

Fix $\ell$. If $\pi_j\to\pi$ and $d_{\mathrm{BL}}(\rho_j,\rho)\to0$,
then $(\pi_j)_*\rho_j\xrightarrow{\mathrm w}\pi_*\rho$ with uniformly
bounded supports. For almost every $t$,
$(\pi_*\rho)(t+2^{-\ell}\mathbb Z)=0$, so
\[
 H((\pi_j)_*\rho_j,t+\mathcal D_\ell)
 \longrightarrow H(\pi_*\rho,t+\mathcal D_\ell).
\]
Thus $h_\ell$ is continuous by dominated convergence and uniformly
continuous on $\{\pi:\|\pi\|\le R\}\times\mathcal P([0,1]^m)$
by compactness.

\begin{lemma}\label{lem:mag-local}
We have
\begin{equation}
 \lim_{\ell\to\infty}\limsup_{L\to\infty}\frac1L\sum_{i=0}^{L-1}
 \mathbb E\int\left|\frac{h_\ell(\pi,\rho_i)}{\ell}-\gamma_\mu\right|
 \,\mathrm d\sigma_B(\pi)=0.
\end{equation}
\end{lemma}

\begin{proof}
Put $\mathcal G_i=\sigma(U,a,[Y-a]_i)$ and $X=[V]_{i+\ell}$.
Since $a+[Y-a]_i=Y-2^{-i}\xi_i+2^{-i}[0,1)^m$, the
definition of $\widetilde\rho_i$ and \eqref{eq:alg-linearization} give
\[
 \begin{aligned}
 &\operatorname{Law}(Y\mid\mathcal G_i)
 =(p\mapsto Y+2^{-i}(p-\xi_i))_*\widetilde\rho_i,\\
 &2^ig_U(Y+2^{-i}(p-\xi_i))
 =\Pi p+(2^iV-\Pi\xi_i)+O(2^{-i\zeta})
 \end{aligned}
\]
uniformly for $p\in[0,1)^m$. For fixed $(U,a,Y)$ and $i\zeta\ge\ell$,
each of
\[
 [\Pi p]_\ell,\qquad
 [g_U(Y+2^{-i}(p-\xi_i))]_{i+\ell}
\]
determines the other up to $O(1)$ choices. Hence
\[
 \begin{aligned}
 h_\ell(\Pi,\widetilde\rho_i)
 &=H(\Pi_*\widetilde\rho_i,\mathcal D_\ell)+O(1)\\
 &=H(\operatorname{Law}(V\mid\mathcal G_i),\mathcal D_{i+\ell})+O(1)\\
 &=\mathbb E\bigl(\imath(X\mid\mathcal G_i)\mid\mathcal G_i\bigr)+O(1).
 \end{aligned}
\]

Take $n=\lfloor i/(\alpha\log_2 b)\rfloor$, so $\lambda^n\asymp2^{-i}$.
The recursion $x'=bx-E_1\eta_b$ and \eqref{phys:recenter-all} give
\[
 \begin{aligned}
 &x=\eta_b\sum_{r=1}^n b^{-r}E_r+b^{-n}(x\circ T^n),\\
 &V=\Delta_w\left(\eta_b\sum_{r=1}^n b^{-r}E_r\right)
       +\lambda^n(V\circ T^n).
 \end{aligned}
\]
The $\alpha$-H\"older bound on $\mathbf H_\Theta$ and the Lipschitz
bound on $g_U$ give, respectively,
\[
 H([Y-a]_i\mid\Theta,a,\mathbf E_n^+)=O(1),\qquad
 H([V]_i\mid\mathcal G_i)=O(1).
\]
By Lemma~\ref{lem:alg-max}, $U_n\simeq(U,\mathbf E_n^+)$.
Since $2^{-i-\ell}\lambda^{-n}\asymp2^{-\ell}$,
\eqref{eq:info-tail}, \eqref{eq:ambiguity}, stationarity and
Lemma~\ref{lem:dyadic-information} give, uniformly in $i$,
\[
 \begin{aligned}
 \imath(X\mid\mathcal G_i,\mathbf E_n^+)
 &=\imath(X\mid U_n,a,[Y-a]_i)\\
 &=\imath(X\mid U_n)+O_{L^1}(1)\\
 &=\imath([V\circ T^n]_\ell\mid U_n)+O_{L^1}(1)\\
 &=\ell\gamma_\mu+o_{L^1}(\ell).
 \end{aligned}
\]
For $i\zeta\ge\ell$, $L^1$ contraction of conditional expectation given $\mathcal G_i$ and \eqref{eq:info-tail} yield
\[
 \begin{aligned}
 \mathbb E|h_\ell(\Pi,\widetilde\rho_i)-\ell\gamma_\mu|
 &\le I(X;\mathbf E_n^+\mid\mathcal G_i)+o(\ell)\\
 &=H(X\mid\mathcal G_i)-\ell\gamma_\mu+o(\ell)\\
 &\le H([V]_{i+\ell}\mid U,[V]_i)-\ell\gamma_\mu+o(\ell).
 \end{aligned}
\]
Since $H([V]_i\mid U)=i\gamma_\mu+o(i)$, telescoping for fixed $\ell$ gives
\[
 \begin{aligned}
 &\limsup_{L\to\infty}\frac1L\sum_{i<L}
       \mathbb E|h_\ell(\Pi,\widetilde\rho_i)-\ell\gamma_\mu|\\
 &\quad\le\lim_{L\to\infty}\frac1L\sum_{r=0}^{\ell-1}
       H([V]_{L+r}\mid U,[V]_r)-\ell\gamma_\mu+o(\ell)=o(\ell).
 \end{aligned}
\]

By the chain rule, independence of $a$ and \eqref{eq:alg-mutual},
\[
 \begin{aligned}
 I([Y-a]_i;\mathbf E^-\mid\Theta,a)
 \le I(\mathbf E_n^+;\mathbf E^-\mid\Theta)
       +H([Y-a]_i\mid\Theta,a,\mathbf E_n^+)
 =o(i).
 \end{aligned}
\]
Since $U=(\mathbf E^-,\Theta)$ and $[Y-a]_{i+j}\simeq([Y-a]_i,[\xi_i]_j)$,
approximation of $1$-Lipschitz functions by constants on the cells of $\mathcal D_j$,
Pinsker's inequality and the chain rule give, for each fixed $j\ge1$,
\[
 \begin{aligned}
 &\frac1L\sum_{i<L}\mathbb E d_{\mathrm{BL}}(\rho_i,\widetilde\rho_i)^2\\
 &\quad\lesssim 2^{-2j}+\frac1L\sum_{i<L}\mathbb E
       \left(\sum_{J\in\mathcal D_j}|\rho_i(J)-\widetilde\rho_i(J)|\right)^2\\
 &\quad\lesssim 2^{-2j}+\frac1L\sum_{i<L}
       I([\xi_i]_j;\mathbf E^-\mid\Theta,a,[Y-a]_i)\\
 &\quad\le 2^{-2j}+\frac jL I([Y-a]_{L+j};\mathbf E^-\mid\Theta,a)\\
 &\quad\xrightarrow[L\to\infty]{}2^{-2j}\xrightarrow[j\to\infty]{}0.
 \end{aligned}
\]
The conditional law
$\operatorname{Law}(\rho_i,\Pi\mid B,a)=\delta_{\rho_i}\times\sigma_B$
and uniform continuity of each $h_\ell(\pi,\rho)$ for $\|\pi\|\le\|\Pi\|_\infty$
and all probability measures $\rho$ on $[0,1]^m$ give
\[
 \begin{aligned}
 &\limsup_{L\to\infty}\frac1L\sum_{i<L}
 \mathbb E\int|h_\ell(\pi,\rho_i)-\ell\gamma_\mu|\,\mathrm d\sigma_B(\pi)\\
 &\quad=\limsup_{L\to\infty}\frac1L\sum_{i<L}
 \mathbb E|h_\ell(\Pi,\rho_i)-\ell\gamma_\mu|\\
 &\quad=\limsup_{L\to\infty}\frac1L\sum_{i<L}
 \mathbb E|h_\ell(\Pi,\widetilde\rho_i)-\ell\gamma_\mu|
 =o(\ell)\qquad(\ell\to\infty).
 \end{aligned}
\]
\end{proof}

\begin{proof}[Proof of Lemma~\ref{lem:alg-magnifications}]
We use the notation $h_Q$ and $d_Q(\pi)$ of \S\ref{app:cp-linear}.
Since $[Y-a]_i\simeq([Y-a]_0,[\xi_0]_i)$ and $a$ is uniform and
independent of $Y$, the definitions give
\[
 \begin{aligned}
 &\operatorname{Law}(\xi_0\mid Y)=\operatorname{Law}(a),\qquad
 \operatorname{Law}(\xi_0\mid\rho_0)=\rho_0,\\
 &(\rho_i,\xi_i)=\mathcal M^i(\rho_0,\xi_0),
 \end{aligned}
\]
where $\mathcal M$ is the dyadic magnification defined in
\S\ref{app:cp-magnification}. Fix a closed ball $K$ containing the
range of $\Pi$. Lemma~\ref{lem:cp-components}\,\refpart{(ii)} with
$s=\sigma_B\in\mathcal P(K)$ gives, along some $L_k\to\infty$,
\[
 \frac1{L_k}\sum_{i<L_k}\operatorname{Law}(\rho_i,\xi_i,\sigma_B)
 \xrightarrow{\mathrm{w}}\mathbb E[Q\times\delta_{\sigma_B}]
\]
for a random ergodic dyadic CP-distribution $Q$ on an extension
of the original probability space.

For each $\pi\in K$, the interval $\pi([0,1]^m)$ meets
$O(2^\ell)$ cells of $\mathcal D_\ell$, uniformly in $\pi$.
Together with $|h_\ell(\pi,\rho)-H(\pi_*\rho,\mathcal D_\ell)|\le1$
and \eqref{eq:alg-linear}, this gives
\[
 0\le h_\ell(\pi,\rho)\le\ell+O(1),\qquad
 \frac{h_\ell(\pi,\rho)}{\ell}
 \xrightarrow[\ell\to\infty]{L^1(Q)}d_Q(\pi).
\]
By Lemma~\ref{lem:mag-local}, continuity of $h_\ell$ for fixed $\ell$
and dominated convergence,
\[
 \begin{aligned}
 0
 &=\lim_{\ell\to\infty}\lim_{k\to\infty}\frac1{L_k}\sum_{i<L_k}
 \mathbb E\int\left|\frac{h_\ell(\pi,\rho_i)}{\ell}-\gamma_\mu\right|
 \,\mathrm d\sigma_B(\pi)\\
 &=\lim_{\ell\to\infty}\mathbb E
 \iint\left|\frac{h_\ell(\pi,\rho)}{\ell}-\gamma_\mu\right|
 \,\mathrm dQ(\rho,\xi)\,\mathrm d\sigma_B(\pi)\\
 &=\mathbb E\int|d_Q(\pi)-\gamma_\mu|\,\mathrm d\sigma_B(\pi).
 \end{aligned}
\]
Thus almost surely
\[
 d_Q(\pi)=\gamma_\mu\qquad\text{for $\sigma_B$-almost every }\pi.
\]

By \eqref{eq:alg-linearization}, $Y\mapsto(x,V)$ is uniformly Lipschitz
given $U$, so $H([V]_L,[x]_L\mid U,a,[Y-a]_L)=O(1)$.
Lemma~\ref{lem:cp-components}\,\refpart{(ii)}, the chain rule and
Lemmas~\ref{lem:alg-max} and~\ref{lem:dyadic-information}
give
\[
 \begin{aligned}
 \mathbb E h_Q
 &=\lim_{k\to\infty}\frac1{L_k}\sum_{i<L_k}
       \mathbb E H(\rho_i,\mathcal D_1)\\
 &=\lim_{k\to\infty}
 \frac{H([Y-a]_{L_k}\mid\Theta,a)-H([Y-a]_0\mid\Theta,a)}{L_k}\\
 &\ge\liminf_{L\to\infty}\frac{H([Y-a]_L\mid U,a)}{L}\\
 &\ge\liminf_{L\to\infty}\frac{H([V]_L,[x]_L\mid U)}{L}\\
 &\ge\lim_{L\to\infty}
     \frac{H([V]_L\mid U)+H([x]_L\mid U,V)}{L}\\
 &=\gamma_\mu+e_\mu>\gamma_\mu.
 \end{aligned}
\]

By Theorem~\ref{thm:alg-cp}, the set
$\mathcal E_Q=\{\pi:d_Q(\pi)<\min\{1,h_Q\}\}$ is a countable
union of proper linear subspaces. Since $\gamma_\mu<1$,
\[
 0<\mathbb P\{h_Q>\gamma_\mu\}=\mathbb P\{\sigma_B(\mathcal E_Q)=1\}\le\mathbb P\{\max_H\sigma_B(H)>0\},
\]
as required.
\end{proof}

\section{Proof of Theorem B for algebraic bases}\label{sec:contracting}

\begin{proposition}\label{prop:no-slope}
Suppose that $d_\mu>0$ and $L(B)\ne\{0\}$ almost surely. There is no
$B$-measurable family of polynomials $P_B$ satisfying
\[
 \operatorname{wt}P_B\le\delta,\qquad Z=P_B(y)
 \qquad\text{almost surely}.
\]
\end{proposition}

By Lemma~\ref{lem:alg-span} and ergodicity, we may fix $i$ such that
$\dim L_i(B)>0$ almost surely. By Lemma~\ref{lem:alg-max},
$S_z=\operatorname{supp}\nu_U-x$ is almost surely a perfect compact
set with
\[
 \dim_{\mathrm H}S_z\ge d_\mu>0.
\]

Suppose, to the contrary, that
\[
 Z=P_B(y)\qquad\text{almost surely}
\]
for a $B$-measurable family of polynomials of weight at most $\delta$.

\subsection{Stable derivatives and horizontal magnification}

For $j\in\mathbb Z$ and $v\in V_i$, put
\[
 f_{z,j}(t)=\lambda^j\phi(z_j+b^jt),\qquad
 \ell_j(v)=b^{-j}\pi_1A^jv=b^{-(1+\tau_i)j}\pi_1O_i^jv.
\]
Since
\[
 \lambda^j\phi(\theta_j(x+t,y+rv))=f_{z,j}(t+r\ell_j(v)),
\]
for every $n\ge1$,
\[
 \begin{aligned}
 \left.\partial_v^n\partial_u\bigl(\lambda^j\phi(\theta_j(u,s))\bigr)
 \right|_{(u,s)=(x+t,y)}
 &=\ell_j(v)^n f_{z,j}^{(n+1)}(t)\\
 &=b^{(\delta-n\tau_i)j}(\pi_1O_i^jv)^n
   \phi^{(n+1)}(z_j+b^jt).
 \end{aligned}
\]

Write $\mathcal P_r$ for the polynomials in $t$ of degree at most $r$
and $T_r$ for Taylor truncation at $0$ through degree $r$.
For $\beta_n=n\tau_i-\delta>0$ and $p=\lfloor\beta_n\rfloor$, put
\begin{equation}\label{eq:horiz-series}
 \begin{aligned}
 \Phi_{z,v}^{[n]}(t)
 =\sum_{j<0}\ell_j(v)^n(1-T_p)f_{z,j}^{(n+1)}(t)
 +\sum_{j\ge0}\ell_j(v)^n f_{z,j}^{(n+1)}(t).
 \end{aligned}
\end{equation}
For a compact interval $I$ containing $0$, $\|v\|\le1$ and integers
$0\le d<\beta_n$, Taylor's formula and the derivative identity above give
\[
 \left\|\ell_j(v)^n
 (1-\mathbf1_{\{j<0\}}T_p)f_{z,j}^{(n+1)}\right\|_{C^d(I)}
 \lesssim_{I,n}
 \begin{cases}
 b^{(p+1-\beta_n)j},&j<0,\\
 b^{(d-\beta_n)j},&j\ge0.
 \end{cases}
\]
Since $d<\beta_n<p+1$, the series in \eqref{eq:horiz-series}
converges absolutely in $C^d(I)$.

\begin{lemma}\label{lem:horiz-restriction}
For $\mu$-almost every $z$, every unit vector $v\in L_i(B)$ and
every integer $n$ with $\beta_n>0$,
\[
 \Phi_{z,v}^{[n]}|_{S_z}\in\mathcal P_p|_{S_z},
 \qquad p=\lfloor\beta_n\rfloor.
\]
\end{lemma}

\begin{proof}
For distinct points $t_1,\ldots,t_{p+2}\in\mathbb R$, write
$\mathbf t=(t_1,\ldots,t_{p+2})$ and
\[
 D_{\mathbf t}g=\sum_{r=1}^{p+2}
 \frac{g(t_r)}{\prod_{c\ne r}(t_r-t_c)}.
\]
Since $D_{\mathbf t}$ annihilates $\mathcal P_p$, polynomial interpolation
and \eqref{eq:horiz-series} reduce the assertion to proving
\begin{equation}
 D_{\mathbf t}\Phi_{z,v}^{[n]}
 =\sum_{j\in\mathbb Z}\ell_j(v)^nD_{\mathbf t}f_{z,j}^{(n+1)}=0
\end{equation}
for every such tuple in $S_z$.

Given $B$, take independent samples $z^{(1)}=z,z^{(2)},\ldots$
with law $\mu(\cdot\mid B)$. Almost surely,
\[
 \overline{\{y^{(\iota)}:\iota\ge1\}}=\operatorname{supp}\nu_B,
\]
and Proposition~\ref{prop:alg-cancellation} applies to
$(z^{(1)},\ldots,z^{(q)})$ for every $q\ge1$.
For any $n,v$ as in the lemma and any polynomial
$Q\colon V_{\mathrm s}\to\mathbb R$ of weight at most $n\tau_i$,
Lemma~\ref{lem:alg-span} and $\mathbb Rv\subset L(B)=\mathcal A(B)-y$ give
\[
 Q(y^{(\iota)}-y)=0\quad(\iota\ge1)
 \quad\Longrightarrow\quad Q|_{L(B)}=0
 \quad\Longrightarrow\quad \partial_v^nQ(0)=0.
\]
Since the space of polynomials of weight at most $n\tau_i$ is
finite dimensional, there exist $q$ and weights
$\omega_1,\ldots,\omega_q$ such that
\begin{equation}
 \begin{aligned}
 &\sum_{\iota=1}^q\omega_\iota Q(y^{(\iota)}-y)
 =\partial_v^nQ(0)\qquad(\operatorname{wt}Q\le n\tau_i),\\
 &\sum_{\iota=1}^q\omega_\iota\mathbf m(y^{(\iota)})
 =\partial_v^n\mathbf m(y)=0,
 \end{aligned}
\end{equation}
since each entry of $s\mapsto\mathbf m(y+s)$ has weight at most
$\delta<n\tau_i$.

For distinct $t_1,\ldots,t_{p+2}\in S_z$, Proposition~\ref{prop:alg-cancellation}
with the weights $\omega_\iota$ and $a=\beta_n$ gives
a sequence $m\to\infty$ common to all $t_r$
and tuples $\mathbf t_m=(t_{1,m},\ldots,t_{p+2,m})$ such that
\[
 \begin{aligned}
 &(T^mz,O^m,\mathbf t_m)\longrightarrow(z,I,\mathbf t),\\
 &\Psi_m(u):=b^{\beta_n m}\sum_{\iota=1}^q\omega_\iota
 F^{(\iota)}(x+b^{-m}u,y^{(\iota)}),\\
 &\Psi_m(t_{r,m})\longrightarrow0\qquad(1\le r\le p+2).
 \end{aligned}
\]
Since $t_1,\ldots,t_{p+2}$ are distinct,
\begin{equation}
 D_{\mathbf t_m}\Psi_m\longrightarrow0.
\end{equation}

For $k\ge0$, $\theta_k$ is $B$-measurable, so the weights
$\omega_\iota$ cancel the Taylor polynomials in \eqref{eq:alg-T}.
Reindexing by $k=m+j$ gives
\[
 \Psi_m(t)=\sum_{j\in\mathbb Z}b^{n\tau_i m+\delta j}
 \sum_{\iota=1}^q\omega_\iota\phi'(z_{m+j}^{(\iota)}+b^jt).
\]
Writing $\Psi_{m,j}$ for the $j$th summand, we have
\[
 \Psi_{m,j}(t)=b^{-\beta_n j}G_{m+j}(b^jt),\qquad
 G_k(u)=b^{n\tau_i k}\sum_{\iota=1}^q\omega_\iota
 \phi'(z_k^{(\iota)}+u).
\]

For $k\ge0$ we have $z_k^{(\iota)}=z_k+\pi_1A^k(y^{(\iota)}-y)$.
Taylor expansion at $s=0$ through total degree $K$ with
$(K+1)\min_\ell\tau_\ell>n\tau_i$ and the defining identity for the
weights $\omega_\iota$ give
\[
 \begin{aligned}
 &\begin{aligned}[t]
   G_k(u)
   &=b^{n\tau_i k}\sum_{\iota=1}^q\omega_\iota
   \left[\mathcal T_{\le n\tau_i}
   \phi'(z_k+u+\pi_1A^ks)\right]_{s=y^{(\iota)}-y}+R_k(u)\\
   &=b^{n\tau_i k}
   \left.\partial_v^n\phi'(z_k+u+\pi_1A^ks)\right|_{s=0}+R_k(u)\\
   &=(\pi_1O_i^kv)^n\phi^{(n+1)}(z_k+u)+R_k(u),
 \end{aligned}\\
 &\|R_k\|_{C^{p+1}(\mathbb T)}
 \lesssim\sum_{\substack{|\mathbf a|\le K+1\\|\mathbf a|_\tau>n\tau_i}}
 b^{(n\tau_i-|\mathbf a|_\tau)k}\xrightarrow[k\to\infty]{}0.
 \end{aligned}
\]
Since $\|G_k\|_{C^{p+1}}\lesssim b^{n\tau_i k}$ for $k<0$,
we have $\sup_k\|G_k\|_{C^{p+1}}<\infty$.

For each fixed $j$, the return $(T^mz,O^m)\to(z,I)$ gives, locally
uniformly in $t$,
\[
 \begin{aligned}
 \Psi_{m,j}(t)
 &=\ell_j(O_i^mv)^n f_{T^mz,j}^{(n+1)}(t)+o(1)\\
 &\longrightarrow\ell_j(v)^n f_{z,j}^{(n+1)}(t).
 \end{aligned}
\]
As $\mathbf t_m\to\mathbf t$ with pairwise distinct $t_r$, the
definition of $D_{\mathbf t_m}$ and the mean value theorem for divided
differences give
\begin{equation}
 \begin{aligned}
 &D_{\mathbf t_m}\Psi_{m,j}\longrightarrow
 \ell_j(v)^nD_{\mathbf t}f_{z,j}^{(n+1)}
 \qquad\text{for each fixed }j,\\
 &\begin{aligned}[t]
 |D_{\mathbf t_m}\Psi_{m,j}|
 &\lesssim_{\mathbf t}\min\{\|\Psi_{m,j}\|_\infty,
 \|\Psi_{m,j}^{(p+1)}\|_\infty\}\\
 &\lesssim_{\mathbf t} b^{-\beta_n j}\min\{1,b^{(p+1)j}\},
 \end{aligned}
 \end{aligned}
\end{equation}
with the bound uniform in $j$ and all sufficiently large $m$.

Since $0<\beta_n<p+1$, the bound is summable in $j$. By dominated convergence,
\[
 \begin{aligned}
 D_{\mathbf t}\Phi_{z,v}^{[n]}
 &=\sum_{j\in\mathbb Z}\ell_j(v)^nD_{\mathbf t}f_{z,j}^{(n+1)}\\
 &=\sum_{j\in\mathbb Z}\lim_{m\to\infty}D_{\mathbf t_m}\Psi_{m,j}\\
 &=\lim_{m\to\infty}D_{\mathbf t_m}\Psi_m=0.
 \end{aligned}
\]
Since $z^{(1)}$ has law $\mu$, the lemma follows.
\end{proof}

\subsection{Moment identities and polynomial interpolation}

Fix $0<\varepsilon<\tau_i/(2(1+\tau_i))$. For integers $N\ge1$, put
$m=\lfloor\varepsilon N\rfloor$ and $r=\lceil(1+\tau_i)N\rceil$.
Equip $C(S_z)/(\mathcal P_r|_{S_z})$ with the quotient norm and
denote by $[g]$ the class of $g|_{S_z}$. Set
\[
 a_j=\left[\frac{f_{z,j}^{(N)}}{N!}\right]\qquad(j\in\mathbb Z).
\]

\begin{lemma}\label{lem:horizontal-moments}
There exist $c,C>0$ such that for $\mu$-almost every $z$ and
every unit vector $v\in L_i(B)$,
\begin{equation}
 \sum_{j\in\mathbb Z}\ell_j(v)^n a_j=0,\qquad
 \|\ell_j(v)^n a_j\|\le\mathrm e^{CN-cN|j|}
\end{equation}
for all large $N$ and all integers $n$ with $N-1-2m\le n\le N-1$.
\end{lemma}

\begin{proof}
Keep the total order $n+1+d=N$ fixed as $n$ varies. Then $0\le d\le2m$,
so the choice of $\varepsilon$ and $r$ gives, for some $c_0>0$ and all large $N$,
\[
 c_0N\le s:=\beta_n-d
 =\tau_i N-(1+\tau_i)d-\tau_i-\delta\le r+1-c_0N.
\]
Since $d<\beta_n$, the series in \eqref{eq:horiz-series} converges
absolutely in $C^d_{\mathrm{loc}}$. Since $S_z$ has no isolated points, $\Phi_{z,v}^{[n]}$ and
the polynomial in Lemma~\ref{lem:horiz-restriction} have the same
derivatives on $S_z$ through order $d$. Thus
\[
 \partial_t^d\Phi_{z,v}^{[n]}
 =\sum_{j\in\mathbb Z}\ell_j(v)^n
 (1-\mathbf1_{\{j<0\}}T_{\lfloor s\rfloor})f_{z,j}^{(N)},
 \qquad
 \left.\partial_t^d\Phi_{z,v}^{[n]}\right|_{S_z}
 \in\mathcal P_{\lfloor s\rfloor}|_{S_z}.
\]
As $\lfloor s\rfloor=\lfloor\beta_n\rfloor-d\le r$, passing to the
quotient gives
\[
 0=\left[\frac{\partial_t^d\Phi_{z,v}^{[n]}}{N!}\right]
 =\sum_{j\in\mathbb Z}\ell_j(v)^n
   \left[\frac{f_{z,j}^{(N)}}{N!}\right]
 =\sum_{j\in\mathbb Z}\ell_j(v)^n a_j.
\]

By analyticity and periodicity, $\|\phi^{(u)}\|_\infty\le C_0^{u+1}u!$.
Since $S_z\subseteq[-R,R]$ almost surely for $R=2\|x\|_\infty$,
the quotient norm and Taylor's formula give
\[
 \begin{aligned}
 \|\ell_j(v)^n a_j\|
 &\le\frac{|\ell_j(v)|^n}{N!}
 \min_{P\in\{0,T_rf_{z,j}^{(N)}\}}
 \|f_{z,j}^{(N)}-P\|_{C(S_z)}\\
 &\le\frac{|\ell_j(v)|^n}{N!}
 \min\left\{\|f_{z,j}^{(N)}\|_\infty,
 \frac{R^{r+1}}{(r+1)!}\|f_{z,j}^{(N+r+1)}\|_\infty\right\}\\
 &\le b^{-sj}|\pi_1O_i^jv|^n
 \min\left\{\frac{\|\phi^{(N)}\|_\infty}{N!},
 \frac{(Rb^j)^{r+1}\|\phi^{(N+r+1)}\|_\infty}{N!(r+1)!}\right\}\\
 &\le\mathrm e^{O(N)}b^{-sj}\min\{1,b^{(r+1)j}\}\\
 &\le\mathrm e^{CN-cN|j|}.
 \end{aligned}
\]
\end{proof}

\begin{lemma}\label{lem:time-separate}
There exist $z$ with $S_z$ compact and $\dim_{\mathrm H}S_z>0$,
a finite set $\mathcal J\subset\mathbb Z$ containing $0$, and a constant
$c>0$ such that the function
\begin{equation}
 f_{\mathcal J}=\sum_{j\in\mathcal J}f_{z,j}
\end{equation}
satisfies, for all sufficiently large $N$,
\begin{equation}
 \left\|\sum_{j\in\mathcal J}a_j\right\|
 =\inf_{Q\in\mathcal P_r}
 \left\|\frac{f_{\mathcal J}^{(N)}}{N!}-Q\right\|_{C(S_z)}
 \le\mathrm e^{-cN^2}.
\end{equation}
\end{lemma}

\begin{proof}
For $z\sim\mu$, take $v$ conditionally uniform on the unit sphere
of $L_i(B)$. Write $q=b^{1+\tau_i}$ and $\ell_j=\ell_j(v)=q^{-j}\pi_1O_i^jv$.
By Lemma~\ref{lem:alg-span}, $(z,v)\mapsto(Tz,O_iv)$ preserves the joint law.
In the companion matrix basis the coordinates of $v$ are
$\pi_1M^jv=b^{-\tau_i j}\pi_1O_i^jv$ for $0\le j<k$.
Thus for every $h\in\mathbb Z$,
\[
 \begin{aligned}
 \mathbb E\#\{j:q^h\le|\ell_j|<q^{h+1}\}
 &=\sum_{j\in\mathbb Z}\mathbb P(q^{h+j}\le|\pi_1v|<q^{h+j+1})\\
 &=\mathbb P(\ell_0\ne0)\\
 &=\frac1k\sum_{j=0}^{k-1}\mathbb P(\pi_1M^jv\ne0)\ge\frac1k.
 \end{aligned}
\]
Almost surely these counts are finite for every $h$, so on $\{\ell_0\ne0\}$,
\[
 \#\{j:|\ell_j-\ell_0|\le|\ell_0|/2\}
 \le\#\{j:|\ell_0|/2\le|\ell_j|\le2|\ell_0|\}<\infty.
\]
Hence with probability at least~$1/k$,
\begin{equation}
 \begin{aligned}
 &\ell_0\ne0,\qquad \mathcal J:=\{j\in\mathbb Z:\ell_j=\ell_0\}\ni0,
 \qquad \#\mathcal J<\infty,\\
 &\eta:=\inf_{j\notin\mathcal J}|\ell_j-\ell_0|>0.
 \end{aligned}
\end{equation}

On this event, put $s=N-1-2m$. For all large $N$ we have
$0\in\mathcal J\subset[-m,m]$, so we can write
\[
 P_N(X)=\left(\frac{X}{\ell_0}\right)^s
 \prod_{\substack{|j|\le m\\j\notin\mathcal J}}
 \frac{X-\ell_j}{\ell_0-\ell_j}
 =\sum_{n=s}^{N-1}c_nX^n.
\]
For $|j|\le m$ we have $P_N(\ell_j)=\mathbf1_{\mathcal J}(j)$,
so by Lemma~\ref{lem:horizontal-moments}, almost surely for all large $N$,
\begin{equation}
 \begin{aligned}
 \sum_{j\in\mathcal J}a_j
 =\sum_{|j|\le m}P_N(\ell_j)a_j
 =\sum_{n=s}^{N-1}c_n\sum_{|j|\le m}\ell_j^na_j
 =-\sum_{n=s}^{N-1}c_n\sum_{|j|>m}\ell_j^na_j.
 \end{aligned}
\end{equation}

The bound in Lemma~\ref{lem:horizontal-moments} and $m\asymp N$ give
\[
 \begin{aligned}
 \left\|\sum_{j\in\mathcal J}a_j\right\|
 &\le\sum_{n=s}^{N-1}|c_n|\sum_{|j|>m}\|\ell_j^na_j\|\\
 &\le\mathrm e^{CN}\sum_{|j|>m}\mathrm e^{-cN|j|}
      \sum_{n=s}^{N-1}|c_n|\\
 &\le\mathrm e^{-c_0N^2}|\ell_0|^{-s}
 \prod_{\substack{|j|\le m\\j\notin\mathcal J}}
 \frac{1+|\ell_j|}{|\ell_0-\ell_j|}\\
 &\le\mathrm e^{-c_0N^2}|\ell_0|^{-s}
 \left(1+\frac{1+|\ell_0|}{\eta}\right)^{2m}\\
 &\le\mathrm e^{-c_0N^2+O_v(N)}\le\mathrm e^{-c_0N^2/2}
 \end{aligned}
\]
for some $c_0>0$.
\end{proof}

\subsection{Analytic rigidity on sets of positive dimension}

\begin{lemma}\label{lem:analytic-rigidity}
Let $f\colon\mathbb R\to\mathbb R$ be real analytic and
$S\subset\mathbb R$ compact with $\dim_{\mathrm H}S>0$.
Suppose that for some $c,C>0$,
\[
 \inf_{P\in\mathcal P_{\lceil CN\rceil}}
 \left\|\frac{f^{(N)}}{N!}-P\right\|_{C(S)}
 \le \mathrm e^{-cN^2}\qquad\text{for all large }N.
\]
Then $f^{(u)}\to0$ locally uniformly on $\mathbb R$ as $u\to\infty$.
\end{lemma}

\begin{proof}
By real analyticity and compactness, $S$ has a finite cover by
closed intervals $I$ on which, for some $C_0>1$,
\[
 h:=|I|<(2C_0)^{-1},\qquad
 \|f^{(\ell)}\|_{C(I)}\le C_0^{\ell+1}\ell!\qquad(\ell\ge0).
\]
Fix one such $I$ with $\dim_{\mathrm H}(S\cap I)>1/p$ for some $p>0$.

For large $m$, $N_{m^{-p}}(S\cap I)>m$. Let $L_m$ be the Lagrange
interpolation operator at $m$ points $t_j\in S\cap I$ with
$|t_i-t_j|\ge m^{-p}$ for $i\ne j$.
For $g\in C^m(I)$, $1\le s<m$ and $P\in\mathcal P_{s-1}$,
\[
 g^{(s)}=(g-P)^{(s)}
 =(L_m(g-P))^{(s)}+((1-L_m)g)^{(s)}.
\]
By Rolle's theorem $((1-L_m)g)^{(s)}$ has at least $m-s$ distinct zeros
in $I$. Lagrange's formula at the $t_j$ and the remainder formula at
these zeros give
\[
 \begin{aligned}
 &\begin{aligned}[t]
   \|(L_m(g-P))^{(s)}\|_{C(I)}
   &\le\sum_{j=1}^m\frac{m^s h^{m-1-s}|g(t_j)-P(t_j)|}
                            {\prod_{i\ne j}|t_j-t_i|}\\
   &\le m^{(p+1)m}\|g-P\|_{C(S\cap I)},
 \end{aligned}\\
 &\|((1-L_m)g)^{(s)}\|_{C(I)}
 \le\frac{h^{m-s}}{(m-s)!}\|g^{(m)}\|_{C(I)}.
 \end{aligned}
\]
Hence, uniformly for $1\le s<m$,
\begin{equation}
 \|g^{(s)}\|_{C(I)}
 \le \mathrm e^{O(m\log m)}
 \inf_{P\in\mathcal P_{s-1}}\|g-P\|_{C(S\cap I)}
 +\frac{h^{m-s}}{(m-s)!}\|g^{(m)}\|_{C(I)}.
\end{equation}

Put $r=\lceil CN\rceil$ and $m=\lfloor N^{3/2}\rfloor$.
Since $\mathcal P_r\subseteq\mathcal P_{s-1}$ for $r<s\le2r<m$,
the interpolation inequality with $g=f^{(N)}/N!$ gives
\[
 \begin{aligned}
 \max_{N+r<u\le N+2r}\|f^{(u)}\|_{C(I)}
 &\le N!\,\mathrm e^{-cN^2+O(m\log m)}
      +h^{m-2r}C_0^{N+m+1}\frac{(N+m)!}{(m-2r)!}\\
 &\le \mathrm e^{-cN^2+O(m\log m)}
      +(C_0h)^m\mathrm e^{O(N)}(N+m)^{N+2r}\\
 &\le \mathrm e^{-cN^2+o(N^2)}
      +(C_0h)^m\mathrm e^{o(m)}\longrightarrow0.
 \end{aligned}
\]
As $N+1+\lceil C(N+1)\rceil\le N+2r$ for all large $N$, these intervals
cover all sufficiently large integers. Thus $\|f^{(u)}\|_{C(I)}\to0$.

The Taylor series at any $t_*\in I$ has infinite radius of
convergence and equals $f$ on $\mathbb R$ by real analyticity.
For every $R>0$,
\[
 \sup_{|t-t_*|\le R}|f^{(u)}(t)|
 \le\sum_{\ell\ge0}\frac{R^\ell}{\ell!}|f^{(u+\ell)}(t_*)|
 \le\mathrm e^R\sup_{k\ge u}|f^{(k)}(t_*)|\longrightarrow0.
\]
\end{proof}

\begin{proof}[Proof of Proposition~\ref{prop:no-slope}]
For $z$ and $\mathcal J$ as in Lemma~\ref{lem:time-separate},
Lemma~\ref{lem:analytic-rigidity} with $C=1+\tau_i$ gives
$\|f_{\mathcal J}^{(u)}\|_{C[0,1]}\to0$.

Put $j_*=\max\mathcal J$. Since $0\in\mathcal J$, we have $b^{j_*}\ge1$.
By periodicity, for $u\ge1$,
\[
 \begin{aligned}
 \|f_{\mathcal J}^{(u)}-f_{z,j_*}^{(u)}\|_{C[0,1]}
 &\le \sum_{j\in\mathcal J\setminus\{j_*\}}\|f_{z,j}^{(u)}\|_{C[0,1]}\\
 &\le \|\phi^{(u)}\|_\infty\sum_{k=1}^\infty b^{(u-\alpha)(j_*-k)}
 =\frac{\|f_{z,j_*}^{(u)}\|_{C[0,1]}}{b^{u-\alpha}-1}.
 \end{aligned}
\]
Hence
\[
 \|f_{\mathcal J}^{(u)}\|_{C[0,1]}
 =(1+O(b^{-u}))b^{(u-\alpha)j_*}\|\phi^{(u)}\|_\infty.
\]

Since $\phi$ is nonconstant and each $\phi^{(\ell)}$, $\ell\ge1$,
has a zero in every period, the mean value theorem gives
\[
 0<\|\phi'\|_\infty\le\cdots\le\|\phi^{(u)}\|_\infty
 =(1+O(b^{-u}))b^{-(u-\alpha)j_*}\|f_{\mathcal J}^{(u)}\|_{C[0,1]}
 \longrightarrow0,
\]
a contradiction.
\end{proof}

\begin{proof}[Proof of Theorem~\ref{thm:sharp} for algebraic $b$]
Suppose that $e_\mu>0$ and $\gamma_\mu<1$.

On the one hand, by Proposition~\ref{prop:alg-slope}, $Z=P_B(y)$ almost
surely for a $B$-measurable family of polynomials of weight at most
$\delta$. Since $d_\mu\ge e_\mu>0$, Proposition~\ref{prop:no-slope}
implies that this is possible only if
\[
 \mu\{L(B)=\{0\}\}>0.
\]

On the other hand, by Corollary~\ref{cor:alg-nonzero}, $\nu_B$ is
almost surely non-atomic, so
\[
 \mu\{L(B)=\{0\}\}=\mu\{\nu_B\text{ is a point mass}\}=0,
\]
a contradiction.
\end{proof}

\section{Proof of Theorem B for transcendental bases}\label{tr:section}

Suppose that
$b$ is transcendental and fix an ergodic $\mu$ satisfying \eqref{eq:gap}.
Thus
\[
 d_\mu=e_\mu+\alpha\gamma_\mu,\qquad e_\mu>0,\qquad \gamma_\mu<1.
\]
For $F=U$ or $\mathcal C=(U,V)$ write
$\nu_F=\operatorname{Law}_\mu(x\mid F)$.
By Proposition~\ref{prop:information-rates}, both laws are
almost surely nonatomic. In particular,
\[
 S_z=\operatorname{supp}\nu_U-x
\]
is almost surely a perfect compact set.

For a Lipschitz function $g$ of period one and a bounded real sequence
$\boldsymbol u=(u_j)_{j\in\mathbb Z}$ put
\[
 \Delta_z^{g,\boldsymbol u}(t)=\sum_{j\in\mathbb Z}\lambda^ju_j
 \bigl(g(z_j+b^jt)-g(z_j)\bigr).
\]
Thus $\Delta_z^{\phi,\boldsymbol 1}=\Delta_z$. Write
$(T\boldsymbol u)_j=u_{j+1}$ and use $\odot$ for coordinatewise multiplication.
For a closed subspace $L$ of the real Hilbert space $\ell^2(\mathbb Z)$ put
\[
 L^{\odot n}=\overline{\operatorname{span}}
 \{\boldsymbol p_1\odot\cdots\odot\boldsymbol p_n:
   \boldsymbol p_1,\ldots,\boldsymbol p_n\in L\}
 \qquad(n\ge1).
\]

\begin{proposition}\label{prop:tr-products}
There is a measurable family $z\mapsto L(z)$ of closed subspaces of
$\ell^2(\mathbb Z)$ such that
\begin{equation}\label{eq:tr-subspace}
 L(Tz)=TL(z)\quad\text{almost surely},\qquad
 \mu\{z:L(z)\ne\{0\}\}>0,
\end{equation}
and for $\mu$-almost every $z$,
\begin{equation}
 \left.\Delta_z^{\phi^{(2n)},\boldsymbol u}\right|_{S_z}=0
 \qquad(n\ge1,\ \boldsymbol u\in L(z)^{\odot n}).
\end{equation}
\end{proposition}

\begin{lemma}\label{lem:tr-isolate}
Let $z\mapsto L(z)$ be any measurable family of closed subspaces of
$\ell^2(\mathbb Z)$ satisfying \eqref{eq:tr-subspace}.
For some $n\ge1$ there is a set of positive $\mu$-measure on which
$L(z)^{\odot n}$ contains a nonzero finitely supported vector.
\end{lemma}

\begin{proof}[Proof of Theorem~\ref{thm:sharp} for transcendental $b$]
Apply Lemma~\ref{lem:tr-isolate} to the family in
Proposition~\ref{prop:tr-products}. For some $n\ge1$ and every $z$
in a set of positive $\mu$-measure, there exists $0\ne\boldsymbol u\in L(z)^{\odot n}$ with finite
support $\mathcal J$ such that
\[
 \sum_{j\in\mathcal J}\lambda^ju_j
 \bigl(\phi^{(2n)}(z_j+b^jt)-\phi^{(2n)}(z_j)\bigr)=0
 \qquad(t\in S_z).
\]
Fix such a $z$ with $S_z$ perfect.
By real analyticity, the identity holds on $\mathbb R$.

Since $b$ is transcendental, $\{b^j:j\in\mathcal J\}$ is linearly
independent over $\mathbb Q$. By the character criterion for density,
\[
 \overline{\{(z_j+b^jt)_{j\in\mathcal J}:t\in\mathbb R\}}
 =\mathbb T^{\mathcal J}.
\]
Taking extrema independently in each coordinate gives
\[
 \begin{aligned}
 0&=\operatorname{osc}_{\mathbb R}\Delta_z^{\phi^{(2n)},\boldsymbol u}\\
  &=\operatorname{osc}_{\theta\in\mathbb T^{\mathcal J}}
    \sum_{j\in\mathcal J}\lambda^ju_j\phi^{(2n)}(\theta_j)\\
  &=\biggl(\sum_{j\in\mathcal J}\lambda^j|u_j|\biggr)
    \operatorname{osc}_{\mathbb T}\phi^{(2n)}>0,
 \end{aligned}
\]
a contradiction, since $\phi$ is periodic and nonconstant.
\end{proof}

In Section~\ref{sec:tr-entropy} we construct the generators of $L(z)$.
We prove Proposition~\ref{prop:tr-products} in
Section~\ref{sec:tr-differentiation} using the slope estimate of
Section~\ref{sec:tr-comparison}. We prove Lemma~\ref{lem:tr-isolate}
in Section~\ref{sec:tr-final}.

\subsection{A shift-equivariant family of subspaces}\label{sec:tr-entropy}

We construct the subspaces in Proposition~\ref{prop:tr-products} in the form
\[
 L(z)=\overline{\operatorname{span}}
 \{\boldsymbol v^{[s]}(z):s\in\mathbb Z\},
 \qquad
 \boldsymbol v^{[s]}(z)=T^{-s}\boldsymbol v(T^sz),
\]
where $\boldsymbol v\in L^2(\mu;\ell^2(\mathbb Z))$
is given by Lemma~\ref{lem:tr-direction} below.

By Lemma~\ref{lem:tr-carries}\,\refpart{(ii)}, the $\sigma$-algebras
$\sigma(U_j)$ are increasing. Write
\[
 \mathcal U_{-\infty}=\bigcap_{r\ge0}\sigma(U_{-r})
\]
for their $T$-invariant past tail.
For $N\ge1$ let $M=\lfloor N\log_2 b\rfloor$ and put
\[
 R=[x]_M,\qquad Q=([w_\ell]_{\lfloor\sqrt N\rfloor})_{1\le\ell\le N}.
\]
We shall obtain $\boldsymbol v$ from the offset differences of two phases
$z^{(1)},z^{(2)}$. Write $F^{(\iota)}=F(z^{(\iota)})$.

The coordinate identities of Section~\ref{sec:tr-law} give, for $j\ge0$,
\begin{equation}\label{eq:tr-shift}
 \begin{aligned}
 &t_j=x-b^{-j}x_j=\sum_{\ell=1}^j b^{-\ell}c_\ell,\\
 &b^jt_j+\bar w_j\in\mathbb Z,\qquad
 w\circ T^j=T^jw+\mathbf q_b(b^jt_j).
 \end{aligned}
\end{equation}
By Lemma~\ref{lem:tr-carries}\,\refpart{(i)} and \eqref{eq:tr-shift},
$t_1,\ldots,t_j$ are constant on each atom of $(\Theta,\mathbf S_j)$.
Put $\varepsilon=2^{-\lfloor\sqrt N\rfloor}$. For all sufficiently large
$N$, every atom $A$ of $(Q,\mathbf S_j)$, $0\le j\le N$, satisfies
\[
 \operatorname{osc}_A t_\ell\le b^{-\ell}\varepsilon\qquad(0\le\ell\le j).
\]
Indeed, let $\rho<1$ be the maximum length of the intervals defining $S$.
We have $t_0=0$ and, for $1\le\ell\le j$, the induction hypothesis gives
\[
 \begin{aligned}
 \operatorname{osc}_A(b^\ell t_\ell+\bar w_\ell)
 &=\operatorname{osc}_A(b^\ell t_{\ell-1}+c_\ell+\bar w_\ell)\\
 &\le b^\ell\operatorname{osc}_A t_{\ell-1}+\rho+\varepsilon
 \le (1+b)\varepsilon+\rho<1.
 \end{aligned}
\]
The integer $b^\ell t_\ell+\bar w_\ell$ is therefore constant on $A$,
so
$b^\ell\operatorname{osc}_A t_\ell=\operatorname{osc}_A\bar w_\ell
\le\varepsilon$, completing the induction.
By \eqref{eq:tr-shift},
\[
 \begin{aligned}
 &\operatorname{osc}_A x=\operatorname{osc}_A(t_N+b^{-N}x_N)
 \le(1+\varepsilon)b^{-N} &&(j=N),\\
 &\operatorname{osc}_A c_\ell=b^\ell\operatorname{osc}_A(t_\ell-t_{\ell-1})
 \le(1+b)\varepsilon &&(1\le\ell\le j),\\
 &\operatorname{osc}_A(w_h\circ T^j)
 =\operatorname{osc}_A(w_{j+h}+b^{j+h}t_j)
 \le(1+b^h)\varepsilon
 &&(1\le h\le N-j),
 \end{aligned}
\]
with the last oscillation taken in $\mathbb T$.

These estimates allow us to compare $H_\mu(R\mid Q)$ and
$H_\mu(R\mid U)$ via the coding by $\mathbf S_N$.

\begin{lemma}\label{lem:tr-offset-entropy}
As $N\to\infty$, $I_\mu(R;U\mid Q)=o(N)$.
\end{lemma}

\begin{proof}
Since $(1+\varepsilon)b^{-N}<2\cdot2^{-M}$, $R$ takes at most three
values on each atom of $(Q,\mathbf S_N)$. For fixed $r\ge0$ and $h\ge1$,
the oscillation bounds above apply to the coordinates $c_{j-r}$ and
$w_h\circ T^j$ of $U_j$ whenever $j>r$ and $N-j\ge h$. Hence
\[
 \sup_A\operatorname{diam} U_j(A)\longrightarrow0
 \qquad\text{as }\min\{j,N-j\}\to\infty,
\]
where $A$ ranges over the atoms of $(Q,\mathbf S_j)$ and the diameter
is taken in the product metric. Choose $\widehat U_j$ constant on each
$A$ with value in $U_j(A)$. Since $(S_j,U_j)$ has the same law as
$(S,U)$, it follows that
\[
 \frac1N\sum_{j=0}^{N-1}\operatorname{Law}_\mu(S_j,\widehat U_j)
 \xrightarrow{\mathrm{w}}\operatorname{Law}_\mu(S,U).
\]
Since $Q$ is $U$-measurable and $(U,\mathbf S_j)\simeq U_j$ by
Lemma~\ref{lem:tr-carries}\,\refpart{(ii)}, the chain rule and
Lemma~\ref{lem:mean-entropy} give
\begin{align*}
 0&\le\limsup_{N\to\infty}\frac1N I_\mu(R;U\mid Q)\\
 &\le\limsup_{N\to\infty}\frac{I_\mu(\mathbf S_N;U\mid Q)+\log_2 3}{N}\\
 &=\limsup_{N\to\infty}\frac1N\sum_{j=0}^{N-1}
 \bigl(H_\mu(S_j\mid Q,\mathbf S_j)-H_\mu(S\mid U)\bigr)\\
 &\le\limsup_{N\to\infty}\frac1N\sum_{j=0}^{N-1}
 \bigl(H_\mu(S_j\mid\widehat U_j)-H_\mu(S\mid U)\bigr)
 \le0.
\end{align*}
\end{proof}

We next consider the entropy gained by successive refinements
of $Q$, conditional on $R$ and the past tail.
For each integer $q\le0$ we refine $Q$ by setting
\[
 \begin{aligned}
 &Q_q=([w_\ell]_{k_\ell(q)})_{1\le\ell\le N},\\
 &k_\ell(q)=\left\lfloor\max\{\sqrt N,\min\{q+\ell\log_2 b,
                         \alpha(N-\ell)\log_2 b\}\}\right\rfloor.
 \end{aligned}
\]
Let $J=J(q)$ be the largest integer $\ell$ for which
$q+\ell\log_2 b\le\alpha(N-\ell)\log_2 b$. Thus
\begin{equation}
 q+(1+\alpha)J\log_2 b=\alpha M+O(1).
\end{equation}

\begin{lemma}\label{lem:tr-gain}
There exists $c>0$ such that for every integer $k\ge1$ the bound
\begin{equation}
 H_\mu\bigl(([w_\ell]_{k_\ell(q)+k})_{\ell\in I}
      \mid\mathcal U_{-\infty},Q_q,R\bigr)\ge ckN
\end{equation}
holds for arbitrarily large $N$, with an integer $q\le-k$ and an
interval $I\subseteq\{1,\ldots,J\}$ satisfying
\[
 1\le J<N,\qquad \#I\ge cN,\qquad
 \min\{q+\ell\log_2 b,J-\ell\}\gtrsim N\quad(\ell\in I).
\]
\end{lemma}

\begin{proof}
Let $m\to\infty$ as in Proposition~\ref{prop:tr-separation} and set
\[
 a=\left\lceil\frac{m}{\alpha\log_2 b}\right\rceil,\qquad
 N=2a+m,\qquad n=\left\lfloor\frac{c_bm^2}{\log b}\right\rfloor.
\]
For two phases in the same fiber of $(U_{a-n},Q_0,R)$ put
$v=b^n(x_{a-n}^{(2)}-x_{a-n}^{(1)})$. By Lemma~\ref{lem:tr-fibers}\,\refpart{(i)},
$w\circ T^{a-n}$ is constant on the fiber, so $z=w+\mathbf q_b(x)$ gives
\[
 \begin{aligned}
 \max_{0\le j\le m}\|b^jv\|_{\mathbb T}
 &=\max_{a\le\ell\le a+m}\|z_\ell^{(2)}-z_\ell^{(1)}\|_{\mathbb T}\\
 &\le\max_{a\le\ell\le a+m}
 \bigl(2^{-k_\ell(0)}+b^\ell2^{-M}\bigr)
 \le 2^{-m}+2b^{-a}<2^{-m/2}.
 \end{aligned}
\]
As $|v|\le b^n\le\mathrm e^{c_bm^2}$, Proposition~\ref{prop:tr-separation}
gives $|v|<1/2$. Thus
$[x_{a-n}]_{\lfloor n\log_2 b\rfloor}$ takes at most two values on each fiber.

Using $\mathcal U_{-\infty}\subseteq\sigma(U_{a-n})$, stationarity
and \eqref{eq:position-rate}, we obtain
\[
 \begin{aligned}
 H_\mu(Q_0\mid\mathcal U_{-\infty},Q,R)
 &\ge H_\mu(Q_0,R\mid U_{a-n})-H_\mu(Q,R)\\
 &\ge H_\mu([x]_{\lfloor n\log_2 b\rfloor}\mid U)-1-H_\mu(Q,R)\\
 &=d_\mu n\log_2 b+o(n)\gtrsim N^2,
 \end{aligned}
\]
where $H_\mu(Q,R)=O(N^{3/2})$, $n\asymp N^2$ and $d_\mu>0$.

Fix $k\ge1$. Since the $Q_q$ are nested and $Q_q=Q$ for $q\le-N\log_2 b$,
\[
 \sum_{r=1}^{\lceil N\log_2 b/k\rceil}
 H_\mu(Q_{-(r-1)k}\mid\mathcal U_{-\infty},Q_{-rk},R)
 =H_\mu(Q_0\mid\mathcal U_{-\infty},Q,R)\gtrsim N^2.
\]
By averaging, we can choose an integer $q\le-k$ such that
\[
 H_\mu(Q_{q+k}\mid\mathcal U_{-\infty},Q_q,R)\ge2ckN,
\]
where $c>0$ is independent of $k$.

Let $s=\lfloor cN/2\rfloor$ and
$I=(-q/\log_2 b+s,J-s]\cap\{1,\ldots,N\}$. Since $k<\sqrt N$
for large $N$,
\[
 0\le k_\ell(q+k)-k_\ell(q)
 \le k\mathbf1_{\{-q/\log_2 b<\ell\le J\}}
 \qquad(1\le\ell\le N).
\]
At most $2s$ indices outside $I$ contribute, so the chain rule gives
\begin{align*}
 k\#I&\ge H_\mu\bigl(([w_\ell]_{k_\ell(q)+k})_{\ell\in I}
       \mid\mathcal U_{-\infty},Q_q,R\bigr)\\
 &\ge H_\mu(Q_{q+k}\mid\mathcal U_{-\infty},Q_q,R)
       -\sum_{\substack{1\le\ell\le N\\\ell\notin I}}
       \bigl(k_\ell(q+k)-k_\ell(q)\bigr)\\
 &\ge 2ckN-2sk\ge ckN.
\end{align*}
Thus $\#I\ge cN$. In particular, $0<q+J\log_2 b\le\alpha(N-J)\log_2 b$,
so $1\le J<N$. For $\ell\in I$ we have $q+\ell\log_2 b>s\log_2 b$
and $J-\ell\ge s\asymp N$.
\end{proof}

For $N,q,J,I$ as in Lemma~\ref{lem:tr-gain}, put
$\mathcal G=\mathcal U_{-\infty}\vee\sigma(Q_q)$.
We sample the two phases independently given
$(\mathcal G,R)$, obtaining the coupling
\[
 \mathbb P=\int\mu(\cdot\mid\mathcal G,R)^{\otimes2}\,\mathrm d\mu.
\]
For $\ell\in\mathbb Z$ write $\delta_\ell=\bar w_\ell^{(2)}-\bar w_\ell^{(1)}$.

\begin{lemma}\label{lem:tr-coupling}
Under $\mathbb P$, the following hold.
\begin{enumerate}
\item For every $\mathcal U_{-\infty}$-measurable $F\colon K_b\to\mathbb R$,
\begin{equation}
 \begin{aligned}
 &R^{(1)}=R^{(2)},\qquad F^{(1)}=F^{(2)}
 \qquad\mathbb P\text{-almost surely},\\
 &I(x^{(\iota)};U^{(3-\iota)}\mid U^{(\iota)})=o(N)
 \qquad(\iota=1,2).
 \end{aligned}
\end{equation}
\item Almost surely,
\begin{equation}
 |\delta_\ell|\le
 \begin{cases}
 2\min\{1,2^{-q}b^{-\ell}\},&\ell\le J,\\
 2b^{-\alpha(N-\ell)},&J<\ell\le N.
 \end{cases}
\end{equation}
\end{enumerate}
\end{lemma}

\begin{proof}
\textup{(i)} The almost sure equalities hold by construction. Since
$\sigma(Q)\subseteq\mathcal G\subseteq\sigma(U)$, conditional independence
given $(\mathcal G,R)$ and Lemma~\ref{lem:tr-offset-entropy} give
\[
 \begin{aligned}
 I(x^{(1)};U^{(2)}\mid U^{(1)})
 &\le I(z^{(1)};U^{(2)}\mid\mathcal G)\\
 &=I(R;U^{(2)}\mid\mathcal G)
 =H_\mu(R\mid\mathcal G)-H_\mu(R\mid U)\\
 &\le I_\mu(R;U\mid Q)=o(N).
 \end{aligned}
\]
The other bound follows by symmetry.

\textup{(ii)} Since $Q_q^{(1)}=Q_q^{(2)}$, we have $|\delta_\ell|\le2^{-k_\ell(q)}$
for $1\le\ell\le N$. Together with $|\delta_\ell|\le1$
and the definition of $J$, this proves \textup{(ii)}.
\end{proof}

Fix an integer $k$ with $ck\ge4$ and choose a sequence $N\to\infty$
with corresponding $q,J,I$ as in Lemma~\ref{lem:tr-gain}.
Define $\boldsymbol a=(a_\ell)_{\ell\in\mathbb Z}$ by
\[
 a_\ell=2^qb^\ell\delta_\ell\mathbf1_{\{\ell\le J\}}.
\]
By Lemma~\ref{lem:tr-coupling}\,\refpart{(ii)} and $|\delta_\ell|\le1$,
$|a_\ell|\le\min\{2,b^\ell\}\mathbf1_{\{\ell\le J\}}$,
so $\boldsymbol a$ is square integrable.
Let $i$ be uniform on $I$, independently of the phases, and put
\[
 Z_N=T^iz^{(1)},\qquad \boldsymbol A_N=T^i\boldsymbol a=(a_{i+j})_{j\in\mathbb Z}.
\]
As $Z_N$ has law $\mu$, each bounded family of weights $(\omega_r)_{r\in\mathbb Z}$
determines a $\mathcal U_{-\infty}$-measurable function $\boldsymbol v_N$ by
\[
 \boldsymbol v_N(Z_N)
 =\mathbb E(\boldsymbol A_N\omega_i\mid Z_N^{-1}\mathcal U_{-\infty}).
\]
Since the phases agree on the past tail, symmetry gives
$\boldsymbol v_N=0$ for $\omega_r\equiv1$.

\begin{lemma}\label{lem:tr-direction}
After passing to a subsequence, we can choose uniformly bounded
$(U^{(1)},U^{(2)})$-measurable
weights $\omega_r$, $r\in\mathbb Z$, such that
\begin{equation}
 \boldsymbol v_N\rightharpoonup\boldsymbol v
 \qquad\text{in }L^2(\mu;\ell^2(\mathbb Z)),
\end{equation}
where $\boldsymbol v$ is measurable with respect to $\mathcal U_{-\infty}$
and
\[
 \int v_0\,\mathrm d\mu>0,\qquad
 \sup_{j\in\mathbb Z}\|v_j\|_\infty<\infty.
\]
\end{lemma}

\begin{proof}
Put
\[
 \begin{aligned}
 &D_\ell=[w_\ell^{(2)}]_{k_\ell(q)+k}\quad(\ell\in I),\qquad
 \mathcal F_r=\sigma(U^{(1)},D_\ell:\ell\in I,\ \ell\le r),\\
 &\boldsymbol d_r=\mathbb E(\boldsymbol a\mid\mathcal F_r)
 -\mathbb E(\boldsymbol a\mid\mathcal F_{r-1}),\qquad
 \omega_r=(T^r\boldsymbol d_r)_0=(\boldsymbol d_r)_r\quad(r\in\mathbb Z).
 \end{aligned}
\]
Since $U$ determines $w$ and $|a_r|\le2$, the $\omega_r$ are
$(U^{(1)},U^{(2)})$-measurable with $|\omega_r|\le4$,
whence $|(\boldsymbol v_N)_j|\le8$.

Since $\mathbb E(\omega_r\mid\mathcal F_{r-1})=0$ and
$\sigma(U^{(1)})\subseteq\mathcal F_{r-1}$,
\[
 \begin{aligned}
 \mathbb E(\omega_r\boldsymbol a\mid U^{(1)})
 =\mathbb E\bigl(\omega_r\mathbb E(\boldsymbol a\mid\mathcal F_r)\mid U^{(1)}\bigr)
 =\mathbb E(\omega_r\boldsymbol d_r\mid U^{(1)}).
 \end{aligned}
\]
By $T$-invariance of the tail, $Z_N^{-1}\mathcal U_{-\infty}
\subseteq\sigma(i,U^{(1)})$.
As $i$ is independent of the phases, conditioning first on
$(i,U^{(1)})$ gives
\[
 \begin{aligned}
 \boldsymbol v_N(Z_N)
 =\mathbb E\bigl(\omega_i T^i\boldsymbol d_i\mid Z_N^{-1}\mathcal U_{-\infty}\bigr),\quad
 (\boldsymbol v_N)_0(Z_N)
 =\mathbb E\bigl(\omega_i^2\mid Z_N^{-1}\mathcal U_{-\infty}\bigr).
 \end{aligned}
\]
Jensen's inequality and orthogonality of the martingale differences give
\[
 \|\boldsymbol v_N\|_{L^2(\mu;\ell^2)}^2
 \le16\mathbb E\|\boldsymbol d_i\|_2^2
 =\frac{16}{\#I}\sum_{r\in I}\mathbb E\|\boldsymbol d_r\|_2^2
 \le\frac{16}{\#I}\mathbb E\|\boldsymbol a\|_2^2
 \lesssim\frac{1+J}{\#I}\lesssim1.
\]
Passing to a subsequence, we obtain
\[
 \boldsymbol v_N\rightharpoonup\boldsymbol v
 \qquad\text{in }L^2(\mu;\ell^2(\mathbb Z)).
\]
By weak closedness the limit $\boldsymbol v$ is
$\mathcal U_{-\infty}$-measurable with $\sup_j\|v_j\|_\infty\le8$.

It remains to show that $\int v_0\,\mathrm d\mu>0$.
For $\ell\in I$ and all sufficiently large $N$,
$k_\ell(q)=\lfloor q+\ell\log_2 b\rfloor$ by
Lemma~\ref{lem:tr-gain}. Since $\bar w_\ell^{(1)}$ is
$\mathcal F_{\ell-1}$-measurable,
\[
 \begin{aligned}
 \omega_\ell
 &=2^qb^\ell\bigl(\mathbb E(\bar w_\ell^{(2)}\mid\mathcal F_\ell)
 -\mathbb E(\bar w_\ell^{(2)}\mid\mathcal F_{\ell-1})\bigr)\\
 &\in 2^qb^\ell\bigl(\overline{D_\ell}
 -\mathbb E(\bar w_\ell^{(2)}\mid\mathcal F_{\ell-1})\bigr),
 \qquad 2^qb^\ell|D_\ell|\ge2^{-k}.
 \end{aligned}
\]
Given $\mathcal F_{\ell-1}$, at most two of the $2^k$ subcells of the
common coarse cell can therefore give $|\omega_\ell|<2^{-k-1}$.
By Lemma~\ref{lem:tr-gain}, conditional independence and the chain rule
(allowing one bit for each such event),
\[
 \begin{aligned}
 ckN
 &\le H_\mu\bigl(([w_\ell]_{k_\ell(q)+k})_{\ell\in I}\mid\mathcal G,R\bigr)
 =H((D_\ell)_{\ell\in I}\mid z^{(1)})\\
 &\le\sum_{\ell\in I}H(D_\ell\mid\mathcal F_{\ell-1})\\
 &\le\sum_{\ell\in I}
 \bigl(2+k\mathbb P\{|\omega_\ell|\ge2^{-k-1}\}\bigr)\\
 &=\#I\bigl(2+k\mathbb P\{|\omega_i|\ge2^{-k-1}\}\bigr).
 \end{aligned}
\]
Testing against $\mathbf e_0$ and using $\#I\le N$ and $ck\ge4$ gives
\begin{align*}
 \int v_0\,\mathrm d\mu
 &=\lim_{N\to\infty}\mathbb E\omega_i^2\\
 &\ge2^{-2k-2}\liminf_{N\to\infty}
 \mathbb P\{|\omega_i|\ge2^{-k-1}\}\\
 &\ge2^{-2k-2}(c-2/k)>0.
\end{align*}
\end{proof}

\subsection{A differentiation lemma for weighted increments}\label{sec:tr-differentiation}

In the notation for increments, we write $\boldsymbol\psi$
for the weight sequence $\boldsymbol\psi(z)$.
For a Lipschitz function $g$ of period one and weights $\boldsymbol\psi$
with uniformly bounded $U$-measurable coordinates,
\[
 \Delta_z^{g,\boldsymbol\psi}(t)
 =\Delta_w^{g,\boldsymbol\psi}(x+t)-\Delta_w^{g,\boldsymbol\psi}(x).
\]
Since $U$ determines $w$ and $x+S_z=\operatorname{supp}\nu_U$,
disintegration over $U$ and continuity give
\[
 \left.\Delta_z^{g,\boldsymbol\psi}\right|_{S_z}=0\quad\text{almost surely}
 \quad\Longleftrightarrow\quad
 \Delta_w^{g,\boldsymbol\psi}(x)\ \text{is }U\text{-measurable}.
\]
For a sequence of weights $\boldsymbol\psi$ and $r\in\mathbb Z$, write
\[
 \boldsymbol\psi^{[r]}(z)=T^{-r}\boldsymbol\psi(T^rz).
\]

\begin{lemma}\label{lem:tr-differentiate}
Let $g\in C^3(\mathbb T)$ and let $\boldsymbol\psi=(\psi_j)_{j\in\mathbb Z}$
have uniformly bounded $\mathcal U_{-\infty}$-measurable coordinates.
Suppose that for some $\widetilde V\in\{V,0\}$,
\[
 \Delta_w^{g,\boldsymbol\psi^{[r]}}(x)-\widetilde V
 \quad\text{is }U\text{-measurable}\qquad(r\in\mathbb Z).
\]
Then
\begin{equation}
 \Delta_w^{g'',\boldsymbol\psi\odot\boldsymbol v^{[s]}}(x)
 \quad\text{is }U\text{-measurable}\qquad(s\in\mathbb Z).
\end{equation}
\end{lemma}

\begin{proof}[Proof of Proposition~\ref{prop:tr-products}]
Let $L(z)$ be as in Section~\ref{sec:tr-entropy}.
The family $z\mapsto L(z)$ is measurable by Gram--Schmidt orthogonalization
of its generators.
Since $\boldsymbol v^{[s]}(Tz)=T\boldsymbol v^{[s+1]}(z)$ and
$\int v_0\,\mathrm d\mu>0$ by Lemma~\ref{lem:tr-direction},
\[
 \begin{aligned}
 &L(Tz)=\overline{\operatorname{span}}
 \{T\boldsymbol v^{[s+1]}(z):s\in\mathbb Z\}=TL(z),\\
 &\mu\{z:L(z)\ne\{0\}\}\ge\mu\{z:v_0(z)\ne0\}>0.
 \end{aligned}
\]

For $\mathbf s=(s_1,\ldots,s_n)\in\mathbb Z^n$ put
\[
 \boldsymbol\psi_{\mathbf s}
 =\boldsymbol v^{[s_1]}\odot\cdots\odot\boldsymbol v^{[s_n]}.
\]
By Lemma~\ref{lem:tr-direction} and $T$-invariance of the tail,
these products have uniformly bounded $\mathcal U_{-\infty}$-measurable
coordinates for each fixed $n$. We show by induction that
\[
 \Delta_w^{\phi^{(2n)},\boldsymbol\psi_{\mathbf s}}(x)
 \quad\text{is }U\text{-measurable}\qquad(n\ge1,\ \mathbf s\in\mathbb Z^n).
\]
Since $\Delta_w^{\phi,\boldsymbol 1}(x)=V$, the case $n=1$ follows
from Lemma~\ref{lem:tr-differentiate} with
$(g,\boldsymbol\psi,\widetilde V)=(\phi,\boldsymbol 1,V)$.
Suppose the assertion holds for $n$. Since
\[
 \boldsymbol\psi_{\mathbf s}^{[r]}
 =\boldsymbol\psi_{(s_1+r,\ldots,s_n+r)}\qquad(r\in\mathbb Z),
\]
Lemma~\ref{lem:tr-differentiate} applies with
$(g,\boldsymbol\psi,\widetilde V)=(\phi^{(2n)},\boldsymbol\psi_{\mathbf s},0)$.
Hence
\[
 \Delta_w^{\phi^{(2n+2)},\boldsymbol\psi_{(\mathbf s,s)}}(x)
 =\Delta_w^{\phi^{(2n+2)},\boldsymbol\psi_{\mathbf s}\odot\boldsymbol v^{[s]}}(x)
 \quad\text{is }U\text{-measurable}\qquad(s\in\mathbb Z).
\]

By countability and the equivalence preceding Lemma~\ref{lem:tr-differentiate},
almost surely
\[
 \left.\Delta_z^{\phi^{(2n)},\boldsymbol\psi_{\mathbf s}(z)}\right|_{S_z}=0
 \qquad(n\ge1,\ \mathbf s\in\mathbb Z^n).
\]
Since $S_z\subseteq[-1,1]$,
\[
 \begin{aligned}
 &\|\boldsymbol p_1\odot\cdots\odot\boldsymbol p_n\|_2
 \le\prod_{j=1}^n\|\boldsymbol p_j\|_2,\\
 &\|\Delta_z^{\phi^{(2n)},\boldsymbol u}\|_{C(S_z)}
 \lesssim_n\sum_{j\in\mathbb Z}\lambda^j\min\{1,b^j\}|u_j|
 \lesssim_n\|\boldsymbol u\|_2.
 \end{aligned}
\]
Thus, by multilinearity and continuity,
\[
 L(z)^{\odot n}
 =\overline{\operatorname{span}}
 \{\boldsymbol\psi_{\mathbf s}(z):\mathbf s\in\mathbb Z^n\}
 \subseteq\Bigl\{\boldsymbol u\in\ell^2(\mathbb Z):
 \left.\Delta_z^{\phi^{(2n)},\boldsymbol u}\right|_{S_z}=0\Bigr\}.
\]
\end{proof}

We begin the proof of Lemma~\ref{lem:tr-differentiate} by localizing
the information bound in Lemma~\ref{lem:tr-coupling}\,\refpart{(i)}
at a random time.

\begin{lemma}\label{lem:tr-local}
Along a sequence $N\to\infty$ let $\mathbb P$ be a coupling of $\mu$
with itself and let $K$ be a nonnegative integer independent of
$(z^{(1)},z^{(2)})$. Suppose that
\[
 I(x^{(1)};U^{(2)}\mid U^{(1)})=o(N),\qquad
 \max_k\mathbb P(K=k)=O(1/N).
\]
Put $Z=T^Kz^{(1)}$. For every bounded Borel function $f$ on $K_b$,
\begin{enumerate}
\item $\displaystyle
 \mathbb E(f(Z)\mid K,F_K^{(1)},U^{(2)})
 =\mathbb E_\mu(f\mid F)(Z)+o_{L^1}(1)
 \quad(F=U\text{ or }\mathcal C).$
\item $\displaystyle
 \mathbb E(f(Z)\mid K,U^{(1)},U^{(2)})
 =\mathbb E_\mu(f\mid\mathcal U_{-\infty})(Z)+o_{L^1}(1).$
\end{enumerate}
\end{lemma}

\begin{proof}
For $F=U$ or $\mathcal C$, Lemmas~\ref{lem:tr-fibers}\,\refpart{(i)},
\ref{lem:tr-carries}\,\refpart{(ii)} and \ref{lem:word-count}\,\refpart{(i)}
give
\[
 F_{j+1}\simeq(F_j,S_j)\quad(j\in\mathbb Z),\qquad
 \bigvee_{j\ge0}\sigma(F_j)=\mathcal B(K_b)\quad\bmod\mu.
\]
Indeed, $(F,\mathbf S_n)$ determines $x$ to within $b^{-n}$,
and $(U,x)$ determines $z$.
Writing $d_j^F=\mathbb E_\mu(f\mid F_{j+1})-\mathbb E_\mu(f\mid F_j)$,
we obtain by forward and reverse martingale convergence in $L^2(\mu)$
\[
 \begin{aligned}
 &f-\mathbb E_\mu(f\mid F)=\sum_{j\ge0}d_j^F,\\
 &f-\mathbb E_\mu(f\mid\mathcal U_{-\infty})=\sum_{j\in\mathbb Z}d_j^U.
 \end{aligned}
\]

Fix $j\in\mathbb Z$. By stationarity, $d_j^F(T^kz^{(1)})$ is a function
of $(F_{k+j}^{(1)},S_{k+j}^{(1)})$ with conditional mean zero given
$F_{k+j}^{(1)}$. Since $(U,x)$ determines $V$ and all the symbols,
Pinsker's inequality and the chain rule give
\[
 \begin{aligned}
 \sum_{\substack{k\ge0\\k+j\ge0}}
 \big\|\mathbb E\big(d_j^F(T^kz^{(1)})\mid F_{k+j}^{(1)},U^{(2)}\big)\big\|_2^2
 &\lesssim\|f\|_\infty^2
 \sum_{m\ge0}I(S_m^{(1)};U^{(2)}\mid F_m^{(1)})\\
 &\le\|f\|_\infty^2 I(x^{(1)};U^{(2)}\mid F^{(1)})\\
 &\le\|f\|_\infty^2 I(x^{(1)};U^{(2)}\mid U^{(1)})=o(N).
 \end{aligned}
\]

Since $K$ is independent of the two phases and
$\|d_j^F\|_\infty\le 2\|f\|_\infty$, we obtain
\[
 \begin{aligned}
 &\big\|\mathbb E\bigl(d_j^F(Z)\mid
 K,F_{\max\{K+j,0\}}^{(1)},U^{(2)}\bigr)\big\|_2^2\\
 &\quad=\sum_{k\ge0}\mathbb P(K=k)
 \big\|\mathbb E\bigl(d_j^F(T^kz^{(1)})\mid
 F_{\max\{k+j,0\}}^{(1)},U^{(2)}\bigr)\big\|_2^2\\
 &\quad\le 4\|f\|_\infty^2\mathbb P(K+j<0)
 +\max_k\mathbb P(K=k)\,o(N)\\
 &\quad=O_f(|j|/N)+o(1)=o(1).
 \end{aligned}
\]
Since the $\sigma$-algebras $\sigma(F_k)$ are increasing,
$L^2$-contraction gives
\[
 \begin{aligned}
 &\mathbb E(d_j^F(Z)\mid K,F_K^{(1)},U^{(2)})=o_{L^2}(1)
 &&(j\ge0),\\
 &\mathbb E(d_j^U(Z)\mid K,U^{(1)},U^{(2)})=o_{L^2}(1)
 &&(j\in\mathbb Z).
 \end{aligned}
\]

By $F(Z)=F_K^{(1)}$ and $T$-invariance of the past tail,
\[
 \begin{aligned}
 &\mathbb E_\mu(f\mid F)(Z)
 \quad\text{is }F_K^{(1)}\text{-measurable},\\
 &\mathbb E_\mu(f\mid\mathcal U_{-\infty})(Z)
 \quad\text{is }(K,U^{(1)})\text{-measurable}.
 \end{aligned}
\]
As $Z$ has law $\mu$, both expansions at $Z$ converge in $L^2$ uniformly
in $N$. The assertions follow by $L^2$-contraction and approximation
by finite sums.
\end{proof}

\begin{corollary}\leavevmode\label{cor:tr-direction}
With the choices in Lemma~\ref{lem:tr-direction}, let $g$ be a Lipschitz
function of period one and let $\boldsymbol\psi=(\psi_j)_{j\in\mathbb Z}$
have uniformly bounded measurable coordinates. Suppose that for some
$(i,U_i^{(1)},U^{(2)})$-measurable random variables $B_N$,
\[
 \Delta_{w(Z_N)}^{g,\boldsymbol A_N\odot\boldsymbol\psi(Z_N)}(x(Z_N))
 -B_N\longrightarrow0
\]
in probability with respect to the joint law of $(z^{(1)},z^{(2)},i)$.
Then
\[
 \Delta_w^{g,\boldsymbol\psi\odot\boldsymbol v^{[s]}}(x)
 \quad\text{is }U\text{-measurable}\qquad(s\in\mathbb Z).
\]
\end{corollary}

\begin{proof}
Denote the increment in the hypothesis by $Y_N$.
Fix $s\in\mathbb Z$ and a bounded Borel function $f$ with
$\mathbb E_\mu(f\mid U)=0$. We show that
\[
 0=\lim_{N\to\infty}\mathbb E[f(Z_N)\omega_{i+s}Y_N]
 =\int f\,\Delta_w^{g,\boldsymbol\psi\odot\boldsymbol v^{[s]}}(x)
 \,\mathrm d\mu.
\]
We use $Y_N-B_N\to0$ in probability for the first equality and
$\boldsymbol v_N\rightharpoonup\boldsymbol v$ for the second.

Define $\boldsymbol h=(h_j)_{j\in\mathbb Z}$ by
\[
 h_j(z)=f(z)\lambda^j\psi_j(z)\bigl(g(z_j)-g(w_j(z))\bigr).
\]
Since $z_j=w_j(z)+b^jx(z)$ in $\mathbb T$, the Lipschitz
continuity of $g$ and the bound $|a_\ell|\le2$ give, for every bounded
real sequence $\boldsymbol u$,
\[
 \begin{aligned}
 &f\,\Delta_w^{g,\boldsymbol u\odot\boldsymbol\psi}(x)
 =\sum_j u_jh_j=\langle\boldsymbol u,\boldsymbol h\rangle,\\
 &\sup_N\|Y_N\|_\infty+\sum_j\|h_j\|_\infty
 \lesssim_{f,g,\boldsymbol\psi}\sum_j\lambda^j\min\{1,b^j\}<\infty.
 \end{aligned}
\]
After truncating $B_N$ to $[-\|Y_N\|_\infty,\|Y_N\|_\infty]$,
we thus have $\|Y_N-B_N\|_1=o(1)$.

By Lemma~\ref{lem:tr-coupling}\,\refpart{(i)} and $\#I\asymp N$,
Lemma~\ref{lem:tr-local} applies with $K=i$.
Since $\sigma(U^{(1)})\subseteq\sigma(i,U_i^{(1)})$,
part~\refpart{(i)} with $F=U$ gives
\[
 \begin{aligned}
 \mathbb E[f(Z_N)\omega_{i+s}Y_N]
 &=\mathbb E[f(Z_N)\omega_{i+s}B_N]+o(1)\\
 &=\mathbb E\big[\omega_{i+s}B_N
 \mathbb E(f(Z_N)\mid i,U_i^{(1)},U^{(2)})\big]+o(1)\\
 &=o(1).
 \end{aligned}
\]

Let $\widetilde{\boldsymbol h}=(\widetilde h_j)_{j\in\mathbb Z}$ have measurable coordinates
$\widetilde h_j\colon K_b\to\mathbb R$ with $\sum_j\|\widetilde h_j\|_\infty<\infty$.
Since $\omega_i\boldsymbol A_N$ has uniformly bounded
$(i,U^{(1)},U^{(2)})$-measurable coordinates, we may apply
Lemma~\ref{lem:tr-local}\,\refpart{(ii)} coordinatewise and sum by
dominated convergence. Thus, by the definition of
$\boldsymbol v_N$ and Lemma~\ref{lem:tr-direction},
\[
 \begin{aligned}
 \mathbb E\langle\omega_i\boldsymbol A_N,\widetilde{\boldsymbol h}(Z_N)\rangle
 &=\mathbb E\big\langle\omega_i\boldsymbol A_N,
 \mathbb E_\mu(\widetilde{\boldsymbol h}\mid\mathcal U_{-\infty})(Z_N)\big\rangle+o(1)\\
 &=\int\langle\boldsymbol v_N,\widetilde{\boldsymbol h}\rangle\,\mathrm d\mu+o(1)
 \longrightarrow\int\langle\boldsymbol v,\widetilde{\boldsymbol h}\rangle\,\mathrm d\mu.
 \end{aligned}
\]
For $\widetilde{\boldsymbol h}=\boldsymbol h^{[-s]}$,
reindexing by $i+s$ and stationarity give
\begin{equation}
 \begin{aligned}
 \mathbb E[f(Z_N)\omega_{i+s}Y_N]
 &=\mathbb E\langle\omega_i\boldsymbol A_N,\boldsymbol h^{[-s]}(Z_N)\rangle
 +O(|s|/\#I)\\
 &\longrightarrow\int\langle\boldsymbol v,\boldsymbol h^{[-s]}\rangle\,\mathrm d\mu
 =\int\langle\boldsymbol v^{[s]},\boldsymbol h\rangle\,\mathrm d\mu\\
 &=\int f\,\Delta_w^{g,\boldsymbol\psi\odot\boldsymbol v^{[s]}}(x)
 \,\mathrm d\mu.
 \end{aligned}
\end{equation}
This proves $U$-measurability by orthogonality.
\end{proof}

We now complete the proof of Lemma~\ref{lem:tr-differentiate} using
the slope estimate of Proposition~\ref{prop:tr-compare}, proved in the
next subsection.

\begin{proof}[Proof of Lemma~\ref{lem:tr-differentiate}]
By Corollary~\ref{cor:tr-direction} applied to $g''$, it suffices to find
$(i,U_i^{(1)},U^{(2)})$-measurable random variables $B_N$ such that,
under the joint law of $(z^{(1)},z^{(2)},i)$,
\begin{equation}\label{eq:tr-approx}
 \Delta_{w(Z_N)}^{g'',\boldsymbol A_N\odot\boldsymbol\psi(Z_N)}(x(Z_N))
 -B_N\longrightarrow0\qquad\text{in probability}.
\end{equation}

For $i\in I$, invariance of the past tail and Lemma~\ref{lem:tr-coupling} give
\[
 \boldsymbol\psi^{[i]}(z^{(1)})=\boldsymbol\psi^{[i]}(z^{(2)})
 =T^{-i}\boldsymbol\psi(Z_N)\qquad\mathbb P\text{-almost surely}.
\]
With $\eta_\ell=\psi_{\ell-i}(Z_N)\mathbf1_{\{\ell\le J\}}$, put
\[
 \Phi_i(t)=\Delta_{w^{(2)}}^{g,\boldsymbol\eta}(t)
 -\Delta_{w^{(1)}}^{g,\boldsymbol\eta}(t),\qquad
 B_N=-2^qb^{\alpha i}\Phi_i'(t_i^{(1)}).
\]
For fixed $i$, $U_i^{(1)}$ determines $U^{(1)}$ and $t_i^{(1)}$
by Lemma~\ref{lem:tr-carries}\,\refpart{(ii)}, so $B_N$ has
the required measurability. We have
\begin{equation}\label{eq:tr-derivative}
 \Delta_{w(Z_N)}^{g'',\boldsymbol A_N\odot\boldsymbol\psi(Z_N)}(x(Z_N))
 -B_N=2^qb^{\alpha i}\Phi_i'(x^{(1)})+o(1).
\end{equation}
Indeed, since $\sum_{\ell\le J}(\lambda b)^\ell<\infty$, termwise
differentiation and the fundamental theorem of calculus give
\[
 2^q\Phi_i'(t)=\sum_{\ell\in\mathbb Z}\lambda^\ell a_\ell\psi_{\ell-i}(Z_N)
 \int_0^1g''(w_\ell^{(1)}+b^\ell t+\theta\delta_\ell)\,\mathrm d\theta.
\]
For $\ell=i+j$ and $0\le\theta\le1$, the identity
$t_i^{(1)}=x^{(1)}-b^{-i}x(Z_N)$ and the Lipschitz continuity of $g''$ give
\[
 \begin{aligned}
 &\left[g''(w_\ell^{(1)}+b^\ell t+\theta\delta_\ell)\right]_{t=t_i^{(1)}}^{t=x^{(1)}}\\
 &\quad=g''(w_j(Z_N)+b^jx(Z_N)+\theta\delta_\ell)
 -g''(w_j(Z_N)+\theta\delta_\ell)\\
 &\quad=g''((Z_N)_j)-g''(w_j(Z_N))
 +O\bigl(\min\{1,b^j,|\delta_\ell|\}\bigr).
 \end{aligned}
\]
By Lemma~\ref{lem:tr-coupling}\,\refpart{(ii)} and the bound
$q+i\log_2 b\gtrsim N$ in Lemma~\ref{lem:tr-gain},
\[
 \begin{aligned}
 &b^{\alpha i}\sum_{j\in\mathbb Z}\lambda^{i+j}
 |a_{i+j}\psi_j(Z_N)|\min\{1,b^j,|\delta_{i+j}|\}\\
 &\quad\lesssim\sum_{j\in\mathbb Z}\lambda^j
 \min\{1,b^j,2^{-q}b^{-i-j}\}=o(1)
 \end{aligned}
\]
uniformly for $i\in I$, by dominated convergence.

Put
\[
 p=\lfloor J\log_2 b\rfloor,\qquad
 x_{\mathrm L}=\inf[x^{(1)}]_p,\qquad D_i=2^{-p}\Phi_i'(x_{\mathrm L}).
\]

\textbf{Claim.} For every sufficiently small $\varepsilon>0$,
\begin{equation}\label{eq:tr-small}
 \max_{i\in I}\mathbb P\{|D_i|\ge 2^{-\alpha M+\varepsilon N}\}\longrightarrow0.
\end{equation}

To approximate $\widetilde V^{(2)}-\widetilde V^{(1)}$
by $A_i+D_iX$, put
\[
 \begin{aligned}
 &d_i=\Delta_w^{g,\boldsymbol\psi^{[i]}}(x)-\widetilde V,\qquad
 X=2^p(x^{(1)}-x_{\mathrm L}),\\
 &A_i=d_i^{(1)}-d_i^{(2)}+\Phi_i(x_{\mathrm L}).
 \end{aligned}
\]
Since $d_i$ is $U$-measurable by hypothesis, $A_i,D_i$ are
$(U^{(1)},U^{(2)},[x^{(1)}]_p)$-measurable for fixed $i$.

By the choice of $J$ and Lemma~\ref{lem:tr-gain}, $p,M-p\asymp N$ and,
for all sufficiently small $\varepsilon>0$,
\[
 \begin{aligned}
 &(1+\alpha)p+q=\alpha M+O(1),\\
 &\min\{(1-\alpha)(p+q),\alpha(p-i\log_2 b)\}\ge 2\varepsilon N
 \qquad(i\in I).
 \end{aligned}
\]
The formula for $\Phi_i'$ and the bound
$|a_\ell|\le\min\{2,2^qb^\ell\}$ give, uniformly for $i\in I$,
\[
 \begin{aligned}
 &|D_i|\lesssim 2^{-p-q}\sum_\ell\lambda^\ell\min\{1,2^qb^\ell\}\\
 &\qquad\lesssim 2^{-\alpha p-(1-\alpha)(p+q)}
 =o(2^{-\alpha p-\varepsilon N}),\\[5pt]
 &2^{-p}\operatorname{osc}_{[x^{(1)}]_p}\Phi_i'
 \lesssim 2^{-p-q}\sum_\ell\lambda^\ell\min\{1,2^{-p}b^\ell\}\\
 &\qquad\lesssim 2^{-(1+\alpha)p-q}\asymp 2^{-\alpha M}.
 \end{aligned}
\]
Taylor's formula and Lemma~\ref{lem:tr-coupling} now give
\[
 \begin{aligned}
 |\widetilde V^{(2)}-\widetilde V^{(1)}-A_i-D_iX|
 &\lesssim |x^{(2)}-x^{(1)}|^\alpha
 +\sum_{J<\ell\le N}\lambda^\ell|\delta_\ell|+\lambda^N\\
 &\quad{}+2^{-p}\operatorname{osc}_{[x^{(1)}]_p}\Phi_i'
 \lesssim N2^{-\alpha M}.
 \end{aligned}
\]
Choose a deterministic $i_N\in I$ attaining the maximum
in \eqref{eq:tr-small}.
The claim follows from Lemma~\ref{lem:tr-coupling}\,\refpart{(i)}
and Proposition~\ref{prop:tr-compare} applied to $A_{i_N},D_{i_N}$.

By the oscillation estimate,
\[
 \begin{aligned}
 2^qb^{\alpha i}|\Phi_i'(x^{(1)})|
 \lesssim 2^{p+q}b^{\alpha i}(|D_i|+2^{-\alpha M})
 \mathrel{\lesssim} 2^{-2\varepsilon N}(2^{\alpha M}|D_i|+1).
 \end{aligned}
\]
Hence for every $\tau>0$ and all large $N$,
\[
 \begin{aligned}
 \frac1{\#I}\sum_{i\in I}
 \mathbb P\{2^qb^{\alpha i}|\Phi_i'(x^{(1)})|>\tau\}
 \le\max_{i\in I}\mathbb P\{|D_i|\ge 2^{-\alpha M+\varepsilon N}\}
 \longrightarrow0
 \end{aligned}
\]
by the claim. Together with \eqref{eq:tr-derivative}, this proves
\eqref{eq:tr-approx}.
\end{proof}

\subsection{A slope estimate for coupled phases}\label{sec:tr-comparison}

\begin{proposition}\label{prop:tr-compare}
Along a sequence $N\to\infty$, let $\mathbb P$ be a coupling of $\mu$
with itself satisfying $I(x^{(1)};U^{(2)}\mid U^{(1)})=o(N)$.
For $M=\lfloor N\log_2 b\rfloor$ and a deterministic integer $p$
with $p,M-p\asymp N$, put
\[
 B=(U^{(1)},U^{(2)},[x^{(1)}]_p),\qquad
 X=2^px^{(1)}-\lfloor2^px^{(1)}\rfloor.
\]
Suppose that for some $\widetilde V\in\{V,0\}$ and $B$-measurable
random variables $A,D$,
\[
 \|\widetilde V^{(2)}-\widetilde V^{(1)}-A-DX\|_\infty
 \le 2^{-\alpha M+o(N)}.
\]
Then for every $\varepsilon>0$,
\[
 \mathbb P\{2^{-\alpha M+\varepsilon N}\le |D|
              \le 2^{-\alpha p-\varepsilon N}\}\longrightarrow0.
\]
\end{proposition}

\begin{proof}
Fix $\varepsilon>0$ and suppose that the event $E$ in the conclusion
has probability bounded away from zero along a subsequence.
Let $\nu=\mathbb P(\cdot\mid E)$.

Put $n=\lfloor\varepsilon N/3\rfloor$. On $E$ choose the integer $s$
such that $1\le 2^s|D|<2$. Then for large $N$,
\[
 \alpha(p+n)\le s<s+n\le\alpha M-\varepsilon N/2.
\]
With $y_{\mathrm L}=\inf[\widetilde V^{(1)}]_s$, normalize the affine
relation by $D$ to obtain
\[
 \begin{aligned}
 &G=(B,[\widetilde V^{(1)}]_s),\qquad
 Y=\frac{\widetilde V^{(1)}-y_{\mathrm L}}D,\\
 &Z=X+Y=\frac{\widetilde V^{(2)}-A-y_{\mathrm L}}D+O(2^{-n}).
 \end{aligned}
\]
Thus $X,Y,Z$ are uniformly bounded.
Since both marginals of $\mathbb P$ are $\mu$, \eqref{eq:height-rate} gives
\[
 \tau\mathrel{:=}\lim_{m\to\infty}
 \frac{H_\mu([\widetilde V]_m\mid U)}m
 =\lim_{m\to\infty}
 \frac{H_{\mathbb P}([\widetilde V^{(\iota)}]_m\mid U^{(\iota)})}m
 \in\{0,\gamma_\mu\},\qquad \iota=1,2.
\]
Since $\tau\le\gamma_\mu<1$, it suffices by Corollary~\ref{cor:sum-entropy}
to prove the following two claims under $\nu$.

\textbf{Claim 1.} We have
\[
 \begin{aligned}
 &\max_{\xi\in\{Y,Z\}}H_\nu([\xi]_n\mid G)\le\tau n+o(n),\\
 &H_\nu([Y]_n\mid G,[X]_n)\ge\tau n-o(n).
 \end{aligned}
\]

Put $r=\lfloor\alpha(p+n)\rfloor$. For $\iota=1,2$ and any $\sigma$-algebra
$\mathcal F\supseteq\sigma(B)$, set
\[
 \begin{aligned}
 &W=\widetilde V^{(\iota)},\qquad
 L_v=\imath_{\mathbb P}([W]_v\mid U^{(\iota)}),\\
 &R_v=\mathbb E\bigl(L_v-\imath_{\mathbb P}([W]_v\mid\mathcal F)
       \mid\mathcal F\bigr).
 \end{aligned}
\]
Since $L_v\le L_M$ for $v\le M$, \eqref{eq:height-rate}
and uniform integrability of $L_M/M$ give
\[
 \bigl|\mathbb E_\nu(L_{s+n}-L_s)
 -\tau n\bigr|\le\frac{2}{\mathbb P(E)}
 \mathbb E\max_{0\le v\le M}|L_v-\tau v|=o(n).
\]
Since $E\cap\{s=v\}\in\mathcal F$ for every $v$, the chain rule
and monotonicity of relative entropy give
\[
 \begin{aligned}
 &H_\nu([W]_{s+n}\mid\mathcal F,[W]_s)
 =\mathbb E_\nu(L_{s+n}-L_s)-\mathbb E_\nu(R_{s+n}-R_s)\\
 &\quad=\tau n-\mathbb E_\nu(R_{s+n}-R_s)+o(n),\\[4pt]
 &0\le\mathbb P(E)\mathbb E_\nu(R_{s+n}-R_s)
 \le\mathbb E(R_M-R_r)\\
 &\quad=I([W]_M;\mathcal F\mid U^{(\iota)},[W]_r).
 \end{aligned}
\]

For $\iota=1$, take
\[
 \mathcal F=\sigma(B,[X]_n)=\sigma(U^{(1)},U^{(2)},[x^{(1)}]_{p+n}).
\]
The uniform $\alpha$-H\"older bound on $\Delta_w$ gives
$H_\mu([\widetilde V]_r\mid U,[x]_{p+n})=O(1)$.
As $(U,x)$ determines $\widetilde V$, the chain rule,
\eqref{eq:position-rate}--\eqref{eq:height-rate} and
$d_\mu-e_\mu=\alpha\gamma_\mu$ give
\[
 \begin{aligned}
 I([W]_M;\mathcal F\mid U^{(1)},[W]_r)
 &\le I_\mu([x]_{p+n};\widetilde V\mid U,[\widetilde V]_r)
       +I(x^{(1)};U^{(2)}\mid U^{(1)})\\
 &=I_\mu([x]_{p+n};\widetilde V\mid U)
       -H_\mu([\widetilde V]_r\mid U)+o(N)\\
 &=\alpha\tau(p+n)-\tau r+o(N)=o(n).
 \end{aligned}
\]

Take $(\iota,\xi)=(1,Y)$ or $(2,Z)$.
Given $G$, there are $O(1)$ choices for $[W]_s$, and the cells
$[W]_{s+n}$ and $[\xi]_n$ determine each other
up to $O(1)$ choices. Thus
\[
 \begin{aligned}
 &H_\nu([\xi]_n\mid G)
 \le H_\nu([W]_{s+n}\mid B,[W]_s)+O(1)\\
 &\quad\le\tau n+o(n),\\[4pt]
 &H_\nu([Y]_n\mid G,[X]_n)
 =H_\nu([\widetilde V^{(1)}]_{s+n}\mid B,[X]_n,[\widetilde V^{(1)}]_s)+O(1)\\
 &\quad=\tau n+o(n).
 \end{aligned}
\]

\textbf{Claim 2.} Condition \eqref{eq:local-spread} holds under $\nu$.

Under $\mathbb P$, choose $i$ uniformly in $\{0,\ldots,n-1\}$
independently of the phases. Since $E$ depends only on the phases,
$i$ remains uniform and independent of them under $\nu$.
In the notation of \S\ref{app:entropy-addition},
\[
 X_i=2^{p+i}x^{(1)}-\lfloor2^{p+i}x^{(1)}\rfloor,\qquad
 \eta=\operatorname{Law}_\nu(X_i\mid G,i,[X]_i).
\]
Put
\[
 K=\lfloor(p+i)/\log_2 b\rfloor,\qquad
 \kappa_i=\lfloor2^{p+i}x^{(1)}\rfloor,\qquad
 \mathcal H=\sigma(i,\mathcal C_K^{(1)},U^{(2)}).
\]
By Lemma~\ref{lem:tr-carries}\,\refpart{(ii)},
$\mathcal H$ determines $\mathcal C^{(1)}$ and $t_K^{(1)}$, and
\[
 \begin{aligned}
 &\kappa_i+X_i=2^{p+i}t_K^{(1)}+2^{p+i}b^{-K}x_K^{(1)},\qquad
 1\le 2^{p+i}b^{-K}<b,\\
 &\#\{k\in\mathbb Z:\mathbb P(\kappa_i=k\mid\mathcal H)>0\}
 \lesssim_b1\qquad\mathbb P\text{-almost surely}.
 \end{aligned}
\]
Since $\sigma(i,\kappa_i)=\sigma(i,[x^{(1)}]_{p+i})$,
\[
 E\in\mathcal H\vee\sigma(\kappa_i),\qquad
 \left.\sigma(G,i,[X]_i)\right|_E\subseteq\left.(\mathcal H\vee\sigma(\kappa_i))\right|_E.
\]
For fixed $m$, conditional Jensen's inequality and
$2^{p+i}b^{-K}\ge1$ give
\[
 \begin{aligned}
 &\mathbb P(E)\,\mathbb E_\nu C_{2^{-m-1}}(\eta)\\
 &\quad\le\mathbb E\sum_{k\in\mathbb Z}\sup_{t\in\mathbb R}
       \mathbb P(\kappa_i=k,\,|X_i-t|\le 2^{-m-1}\mid\mathcal H)\\
 &\quad\le2\mathbb E\sum_{k\in\mathbb Z}\max_{J\in\mathcal D_m}
       \mathbb P(\kappa_i=k,x_K^{(1)}\in J\mid\mathcal H)\\
 &\quad\lesssim_b\mathbb E\max_{J\in\mathcal D_m}
       \mathbb P(x_K^{(1)}\in J\mid\mathcal H).
 \end{aligned}
\]

We have $\max_k\mathbb P(K=k)=O_b(1/N)$, and $i$ is independent
of the phases given $K$.
By Lemma~\ref{lem:tr-local}\,\refpart{(i)} with $F=\mathcal C$
and stationarity,
\[
 \begin{aligned}
 &\mathbb E\max_{J\in\mathcal D_m}
       \mathbb P(x_K^{(1)}\in J\mid\mathcal H)\\
 &\quad=\mathbb E\max_{J\in\mathcal D_m}
       \mathbb E_\mu(\mathbf1_{\{x\in J\}}\mid\mathcal C)(T^Kz^{(1)})+o(1)\\
 &\quad=\mathbb E_\mu\max_{J\in\mathcal D_m}\nu_{\mathcal C}(J)+o(1).
 \end{aligned}
\]
By nonatomicity of $\nu_{\mathcal C}$ and dominated convergence,
\[
 \begin{aligned}
 \lim_{r\downarrow0}\limsup_{N\to\infty}\mathbb E_\nu C_r(\eta)
 &=\lim_{m\to\infty}\limsup_{N\to\infty}\mathbb E_\nu C_{2^{-m-1}}(\eta)\\
 &\lesssim\lim_{m\to\infty}\mathbb E_\mu
       \max_{J\in\mathcal D_m}\nu_{\mathcal C}(J)\\
 &=\mathbb E_\mu\lim_{m\to\infty}
       \max_{J\in\mathcal D_m}\nu_{\mathcal C}(J)=0.
 \end{aligned}
\]

By Claims~1 and~2, Corollary~\ref{cor:sum-entropy} gives $\tau=1$,
a contradiction.
\end{proof}

\subsection{Coordinatewise products and finite support}\label{sec:tr-final}

\begin{proof}[Proof of Lemma~\ref{lem:tr-isolate}]
Let $\mathbf e_j$ be the $j$th coordinate vector and write
$P(z)=\pi_{L(z)}$, $\pi_{ij}(z)=\langle P(z)\mathbf e_j,\mathbf e_i\rangle$.
By orthogonality and equivariance,
\[
 \sum_j\pi_{ij}^2=\pi_{ii}\le1,\qquad
 \pi_{ij}(Tz)=\pi_{i+1,j+1}(z)\quad\text{almost surely}.
\]
Thus $\mathbb E_\mu\pi_{00}>0$, since otherwise all diagonal entries
would vanish almost surely, contrary to \eqref{eq:tr-subspace}.

For integers $m\ge1$ put
\[
 \mathcal I_m(z)=\left\{i\in\mathbb Z:
 \pi_{ii}^2-\sum_{|j-i|\ge m}\pi_{ij}^2\ge\frac1m\right\}.
\]

\textbf{Claim 1.} If $\mathcal J\subseteq\mathcal I_m(z)$ and
$|i-j|\ge m$ for distinct $i,j\in\mathcal J$, then
\[
 \left.L(z)^{\odot 2}\right|_{\mathcal J}=\ell^2(\mathcal J).
\]

By symmetry and the row sum bound, $A=(\pi_{ij}^2)_{i,j\in\mathbb Z}$
is a contraction on $\ell^2(\mathbb Z)$. Since
$A\mathbf e_j=(P\mathbf e_j)\odot(P\mathbf e_j)$,
$\operatorname{ran}A\subseteq L(z)^{\odot 2}$.
For $A_{\mathcal J}=(\pi_{ij}^2)_{i,j\in\mathcal J}$, we have
\[
 \begin{aligned}
 \langle A_{\mathcal J}\boldsymbol c,\boldsymbol c\rangle
 \ge\sum_{i\in\mathcal J}\left(\pi_{ii}^2-
 \sum_{\substack{j\in\mathcal J\\j\ne i}}\pi_{ij}^2\right)|c_i|^2
 \ge\frac1m\|\boldsymbol c\|_2^2
 \qquad(\boldsymbol c\in\ell^2(\mathcal J)).
 \end{aligned}
\]
Thus $A_{\mathcal J}$ is invertible by self-adjointness, and
\[
 \ell^2(\mathcal J)=\operatorname{ran}A_{\mathcal J}
 \subseteq\left.(\operatorname{ran}A)\right|_{\mathcal J}
 \subseteq\left.L(z)^{\odot 2}\right|_{\mathcal J}.
\]

\textbf{Claim 2.} For some $m\ge1$ there is a set of positive $\mu$-measure
on which $L(z)$ contains a vector $\boldsymbol h$ with
\[
 h_0>0,\qquad \operatorname{supp}\boldsymbol h\subseteq\mathcal I_m(z).
\]

Since the rows are square summable,
\[
 \mathcal B_m(z)=\{i:\pi_{ii}(z)>0\}\setminus\mathcal I_m(z)
 \downarrow\varnothing\qquad(m\to\infty).
\]
Choose $m$ such that $2\mu\{0\in\mathcal B_m\}<\mathbb E_\mu\pi_{00}$.
Let $\widetilde P_N(z)$ be the orthogonal projection onto
\[
 \operatorname{span}\{P(z)\mathbf e_j:j\in\mathcal B_m(z),\ |j|\le N\}.
\]
The projections $\widetilde P_N$ are measurable by Gram--Schmidt orthogonalization
and converge strongly to a projection $\widetilde P\le P$.
For $|i|\le N$, \eqref{eq:tr-subspace} gives
\[
 \begin{aligned}
 &T^{-i}\operatorname{ran}\widetilde P_N(T^iz)\\
 &\quad=\operatorname{span}\{P(z)\mathbf e_{j+i}:
       j+i\in\mathcal B_m(z),\ |j|\le N\}\\
 &\quad\subseteq\operatorname{ran}\widetilde P_{2N}(z).
 \end{aligned}
\]
Hence, by stationarity and $T^{-i}\mathbf e_0=\mathbf e_i$,
\[
 \begin{aligned}
 (2N+1)\mathbb E_\mu\|\widetilde P_N\mathbf e_0\|_2^2
 &=\mathbb E_\mu\sum_{|i|\le N}\|\widetilde P_N(T^iz)\mathbf e_0\|_2^2\\
 &\le\mathbb E_\mu\sum_{|i|\le N}\|\widetilde P_{2N}\mathbf e_i\|_2^2\\
 &\le\mathbb E_\mu\operatorname{rank}\widetilde P_{2N}\\
 &\le(4N+1)\mu\{0\in\mathcal B_m\}.
 \end{aligned}
\]
Put $\boldsymbol h=(P-\widetilde P)\mathbf e_0$.
Letting $N\to\infty$ gives
\[
 \begin{aligned}
 \mathbb E_\mu h_0
 &=\mathbb E_\mu\pi_{00}-\mathbb E_\mu\|\widetilde P\mathbf e_0\|_2^2\\
 &\ge\mathbb E_\mu\pi_{00}-2\mu\{0\in\mathcal B_m\}>0.
 \end{aligned}
\]
For $j\notin\mathcal I_m(z)$ we have $P\mathbf e_j\in\operatorname{ran}\widetilde P$,
so $h_j=\langle\boldsymbol h,P\mathbf e_j\rangle=0$.

Fix $z$ with $h_0>0$. For $r=0,\ldots,m-1$ put
\[
 \mathcal J_r=\{0\}\cup
 \{j\in\mathcal I_m(z):|j|\ge m,\ j\equiv r\pmod m\}.
\]
For each $r$, Claim~1 gives $\boldsymbol p_r\in L(z)^{\odot 2}$
with $\left.\boldsymbol p_r\right|_{\mathcal J_r}=\mathbf e_0$.
By continuity of $\odot$ on $\ell^2$,
\[
 \boldsymbol u=\boldsymbol h\odot\boldsymbol p_0\odot\cdots\odot\boldsymbol p_{m-1}
 \in L(z)^{\odot(2m+1)}.
\]
Since $u_0=h_0>0$ and $\operatorname{supp}\boldsymbol u\subseteq(-m,m)$,
$n=2m+1$ suffices.
\end{proof}

\section{Rigidity and stability in the variational principle}

The key to Theorem~\ref{thm:C} is a sharp relation between the
conditional entropy deficit and the Fourier coefficients of invariant measures.
Write $e(u)=\exp(2\pi i u)$.

\subsection{Exponential moments and Fourier coefficients}\leavevmode
For a Borel probability measure $\nu$ on $K_b$ and $\chi\in\widehat K_b$,
write
\[
 \widehat\nu(\chi)=\int\overline{\chi(z)}\,\mathrm d\nu(z),\qquad
 \chi_0(z)=e(z_0).
\]

\begin{proposition}\label{prop:moment-variational}
For every $t\ge0$,
\begin{equation}\label{eq:moment-rate}
 \begin{aligned}
 \Lambda_b(t)
 &:=\lim_{n\to\infty}\frac1n\log
 \int_0^1\exp\left(t\sum_{j=0}^{n-1}\cos(2\pi b^ju)\right)\,\mathrm du\\
 &=\max_{\nu\in\mathcal M_T(K_b)}
 \left\{tM(\nu)-(1-d_\nu)\log b\right\}\\
 &=\max_{\nu\ \mathrm{ergodic}}
 \left\{t\operatorname{Re}\widehat\nu(\chi_0)-(1-d_\nu)\log b\right\}.
 \end{aligned}
\end{equation}
\end{proposition}

Write $I_n(t)$ for the integral in \eqref{eq:moment-rate} and put
\[
 B_n(u)=\sum_{j=0}^{n-1}\operatorname{Re}(\omega_j\,e(ab^ju))
 \qquad(a\in\mathbb R,\ \omega_j\in\mathbb C).
\]

\begin{lemma}\label{lem:moment-comparison}
For $n\ge1$ and $t\ge0$,
\[
 \frac12(1+t^2/4)^n\le I_n(t)
 \le\sup_{\substack{1\le |a|<b\\|\omega_j|\le1}}
 \int_0^1 e^{tB_n(u)}\,\mathrm du
 \le8I_n(t).
\]
\end{lemma}

\begin{proof}
Let $\rho$ be the convolution of two uniform probabilities on
$[-1/2,1/2]$. Then $\mathrm d\rho(u)=(1-|u|)_+\,\mathrm du$,
$\widehat\rho(0)=1$ and
$\widehat\rho(\xi)=(\sin(\pi\xi)/(\pi\xi))^2\ge0$ for $\xi\ne0$.
For $\boldsymbol\omega=(\omega_j)_{j=0}^{n-1}$ with $|\omega_j|\le1$,
absolute convergence and the triangle inequality give
\begin{equation}\label{eq:Z}
 \begin{aligned}
 \mathcal Z_n(\boldsymbol\omega)
 &:=\int\exp\left(t\sum_{j=0}^{n-1}
     \operatorname{Re}(\omega_j\,e(b^ju))\right)\,\mathrm d\rho(u)\\
 &=\sum_{\substack{k_j,l_j\ge0\\0\le j<n}}
 \widehat\rho\left(\sum_{j=0}^{n-1}(l_j-k_j)b^j\right)
 \prod_{j=0}^{n-1}\frac{(t\omega_j/2)^{k_j}(t\overline{\omega_j}/2)^{l_j}}
                         {k_j!\,l_j!}\\
 &\le\mathcal Z_n(\boldsymbol 1)\le2I_n(t).
 \end{aligned}
\end{equation}
Keeping only the terms with $k_j=l_j\in\{0,1\}$ gives
\[
 I_n(t)\ge\frac12\mathcal Z_n(\boldsymbol 1)
 \ge\frac12(1+t^2/4)^n.
\]

For $1\le|a|<b$, by \eqref{eq:Z} and
$\mathrm d\rho(u)\ge\frac12\,\mathrm du$ on $[-1/2,1/2]$,
\[
 \begin{aligned}
 \int_0^1 e^{tB_n(u)}\,\mathrm du
 &=\frac1{|a|}\int_{a[0,1]}e^{tB_n(u/a)}\,\mathrm du\\
 &\le\frac{\lceil |a|\rceil}{|a|}\sup_{c\in\mathbb R}
      \int_{-1/2}^{1/2}e^{tB_n((u+c)/a)}\,\mathrm du\\
 &\le\frac{2\lceil |a|\rceil}{|a|}\sup_{c\in\mathbb R}
      \mathcal Z_n\bigl((\omega_j\,e(b^jc))_{j=0}^{n-1}\bigr)\\
 &\le4\mathcal Z_n(\boldsymbol 1)\le8I_n(t).
 \end{aligned}
\]
\end{proof}

\begin{proof}[Proof of Proposition~\ref{prop:moment-variational}]
Fix $t\ge0$ and put $m=\lceil n\log_2 b\rceil$ for $n\ge1$.

\textbf{Claim 1.} For the cut at zero and every $\nu\in\mathcal M_T(K_b)$,
\[
 tnM(\nu)-(m-H_\nu([x]_m\mid w))\log 2
 \le\log I_n(t)+O_b(1+t).
\]

Let $1\ne\chi\in\widehat K_b$.
Since $\mathbf q_b(\mathbb R)$ is dense in $K_b$,
$\chi\circ\mathbf q_b$ is a nontrivial character of $\mathbb R$,
say $\chi(\mathbf q_b(u))=e(au)$ with $a\ne0$.
For $k\in\mathbb Z$,
\[
 (\chi\circ T^k)(\mathbf q_b(u))=e(ab^ku),\qquad
 \widehat\nu(\chi\circ T^k)=\widehat\nu(\chi).
\]
Thus we may assume $1\le |a|<b$.
Choose $|\omega|=1$ with
$\omega\int\chi\,\mathrm d\nu=|\widehat\nu(\chi)|$.
Let $B_{n,w}$ be $B_n$ with $\omega_j=\omega\chi(T^jw)$.
By invariance and $z=w+\mathbf q_b(x)$,
\[
 n|\widehat\nu(\chi)|
 =\mathbb E_\nu\operatorname{Re}\left(
   \omega\sum_{j=0}^{n-1}\chi(T^jz)\right)
 =\mathbb E_\nu B_{n,w}(x).
\]
Jensen's inequality, conditioning
on $w$ and Lemma~\ref{lem:moment-comparison} give
\[
 \begin{aligned}
 &tn|\widehat\nu(\chi)|-(m-H_\nu([x]_m\mid w))\log 2\\
 &\quad=\mathbb E_\nu\log
       \frac{2^{-m}e^{tB_{n,w}(x)}}{\nu_w([x]_m)}\\
 &\quad\le\log\mathbb E_\nu
       \sum_{\substack{J\in\mathcal D_m\\ \nu_w(J)>0}}
       2^{-m}\exp(t\sup_J B_{n,w})\\
 &\quad\le\log\mathbb E_\nu
       \int_0^1 e^{tB_{n,w}(u)}\,\mathrm du
       +t2^{-m}\sup_w\|B'_{n,w}\|_\infty\\
 &\quad\le\log(8I_n(t))+2\pi t|a|2^{-m}\sum_{j=0}^{n-1}b^j
       =\log I_n(t)+O_b(1+t).
 \end{aligned}
\]
Taking the supremum over $\chi\ne1$ proves Claim~1.

Let $\sigma$ be the image of Lebesgue
measure on $[0,1]$ under $\mathbf q_b$. For $f=\operatorname{Re}\chi_0$, put
\[
 \frac{\mathrm d\sigma_n}{\mathrm d\sigma}(z)
 =\frac1{I_n(t)}\exp\left(t\sum_{j=0}^{n-1}f(T^jz)\right),
 \qquad
 \overline\sigma_n=\frac1n\sum_{j=0}^{n-1}(T^j)_*\sigma_n.
\]

\textbf{Claim 2.} For every cut $\vartheta\in(0,1)$,
\[
 \log I_n(t)\le nt\int f\,\mathrm d\overline\sigma_n-n\log b
 +(\log 2)H_{\sigma_n}(\mathbf S_n\mid U)+O_{b,\vartheta}(1).
\]

For $z=\mathbf q_b(u)$ with $u\in[0,1]$, put
\[
 m_k=\lfloor b^{-k}u-\vartheta\rfloor
     =-\mathbf1_{\{u<b^k\vartheta\}}\qquad(k\ge0).
\]
Then $w=\mathbf q_b(m_0)$ and $c_{-k}=m_k-bm_{k+1}$, so
\[
 H_{\sigma_n}(U)\le\sum_{k\ge0}H_{\sigma_n}(m_k)
 \le\#\{k\ge0:b^k\vartheta\le1\}=O_{b,\vartheta}(1).
\]
Since $x=u-m_0$ is uniform on $[\vartheta,\vartheta+1)$ under $\sigma$,
Lemma~\ref{lem:word-count}\,\refpart{(i)} gives $\sigma(A)\le b^{-n}$
for every atom $A$ of $(U,\mathbf S_n)$. By monotonicity of relative entropy,
\[
 \begin{aligned}
 nt\int f\,\mathrm d\overline\sigma_n-\log I_n(t)
 &=\int\log\frac{\mathrm d\sigma_n}{\mathrm d\sigma}\,\mathrm d\sigma_n\\
 &\ge\sum_{\sigma_n(A)>0}\sigma_n(A)
          \log\frac{\sigma_n(A)}{\sigma(A)}\\
 &\ge\sum_{\sigma_n(A)>0}\sigma_n(A)
          \log\frac{\sigma_n(A)}{b^{-n}}\\
 &=n\log b-(\log 2)H_{\sigma_n}(U,\mathbf S_n)\\
 &=n\log b-(\log 2)H_{\sigma_n}(\mathbf S_n\mid U)+O_{b,\vartheta}(1).
 \end{aligned}
\]
This proves Claim~2.

By compactness and $\|T_*\overline\sigma_n-\overline\sigma_n\|_{\mathrm{TV}}\le2/n$,
choose $n_k\to\infty$ such that
\[
 \frac{\log I_{n_k}(t)}{n_k}\longrightarrow
 \limsup_{n\to\infty}\frac{\log I_n(t)}n,\qquad
 \overline\sigma_{n_k}\xrightarrow{\mathrm w}\nu\in\mathcal M_T(K_b).
\]
Choose $\vartheta\in(0,1)$ with $\nu\{z_0=\vartheta\}=0$.
For this cut, choose the partition defining $S$ so that
$\nu\{c_1=a\}=0$ for every endpoint $a$.
Then $(S,U)$ is continuous $\nu$-almost everywhere, so
\eqref{eq:word-chain} and Lemma~\ref{lem:mean-entropy} give
\begin{equation}\label{eq:tilt-entropy}
 \begin{aligned}
 \limsup_{k\to\infty}\frac{H_{\sigma_{n_k}}(\mathbf S_{n_k}\mid U)}{n_k}
 &=\limsup_{k\to\infty}\frac1{n_k}
   \sum_{j=0}^{n_k-1}H_{(T^j)_*\sigma_{n_k}}(S\mid U)\\
 &\le H_\nu(S\mid U)=d_\nu\log_2 b.
 \end{aligned}
\end{equation}
For the ergodic decomposition $\nu=\int\mu\,\mathrm d\kappa(\mu)$,
Claim~2, \eqref{eq:tilt-entropy} and \eqref{eq:affine} give
\[
 \begin{aligned}
 \limsup_{n\to\infty}\frac{\log I_n(t)}n
 &\le t\operatorname{Re}\widehat\nu(\chi_0)-(1-d_\nu)\log b\\
 &=\int\bigl(t\operatorname{Re}\widehat\mu(\chi_0)
             -(1-d_\mu)\log b\bigr)\,\mathrm d\kappa(\mu)\\
 &\le\sup_{\mu\ \mathrm{ergodic}}
       \left\{t\operatorname{Re}\widehat\mu(\chi_0)-(1-d_\mu)\log b\right\}\\
 &\le\sup_{\mu\in\mathcal M_T(K_b)}
       \left\{tM(\mu)-(1-d_\mu)\log b\right\}\\
 &\le\liminf_{n\to\infty}\frac{\log I_n(t)}n,
 \end{aligned}
\]
where the last inequality follows from Claim~1 and
Lemma~\ref{lem:offset-rates}.
Thus the limit exists and $\kappa$-almost every
$\mu$ attains both maxima in \eqref{eq:moment-rate}.
\end{proof}

\subsection{Proof of Theorem~\ref*{thm:C}}

Let $0<\eta\le1$ and let $P(u)=\sum_\xi c_\xi\,e(\xi u)$ be a
finite sum with real frequencies. If $P\ge0$ on $\mathbb R$ and
$c_\xi=0$ for $0<|\xi|<\eta$, then
\begin{equation}\label{eq:weight}
 \int_0^1 P(u)\,\mathrm du\le C_\eta c_0,\qquad
 C_\eta=\frac{\pi^2}{4\eta}.
\end{equation}
Indeed, put $I_\eta=[-\eta/2,\eta/2]$ and
$g_\eta(u)=\int_{I_\eta}e(uv)\,\mathrm dv$.
For $0<|u|\le1/2$,
${g_\eta(u)=\sin(\pi\eta u)/(\pi u)\ge 2\eta/\pi}$.
Thus by Plancherel's identity,
\[
 \begin{aligned}
 \frac{4\eta^2}{\pi^2}\int_0^1 P(u)\,\mathrm du
 &\le\int_{\mathbb R}P(u+1/2)|g_\eta(u)|^2\,\mathrm du\\
 &=\sum_\xi c_\xi\,e(\xi/2)\,|I_\eta\cap(I_\eta+\xi)|
 =\eta c_0.
 \end{aligned}
\]

\begin{lemma}\label{lem:small}
As $t\downarrow0$, $\Lambda_b(t)\sim t^2/4$.
\end{lemma}

\begin{proof}
Let $Y_j(u)=\cos(2\pi b^ju)$ and $B_n=\sum_{j=0}^{n-1}Y_j$.
Put $\eta=\frac12\min\{1,b-1\}$ and choose an integer $h\ge1$ with
$2\sum_{m>h}b^{-m}\le\eta$.
For $t>0$ and an integer $L\ge1$, put $p=L+h$, $v=pt/L$ and
\[
 E_r=\{0\le j<n:(j-r)\bmod p<L\},\qquad 0\le r<p.
\]
Fix $r$ and let $B$ range over the maximal blocks of consecutive
integers in $E_r$. Then $\#B\le L$ and
$\operatorname{dist}(B,B')>h$ for $B\ne B'$.
Put $U_B=\sum_{j\in B}Y_j$. Since $|U_B|\le L$, Taylor's formula gives
\[
 e^{vU_B}\le 1+vU_B+\frac{v^2e^{Lv}}2 U_B^2=:P_B.
\]

For any choice of frequencies $\xi_B$ of $P_B$,
\[
 \xi_B\ne0\quad\Longrightarrow\quad
 2\eta b^{\min B}\le|\xi_B|\le2b^{\max B}.
\]
If some $\xi_B\ne0$, let $B_*$ be the last such block and put
$i=\min B_*$. Then
\[
 \left|\sum_B\xi_B\right|
 \ge b^i\left(2\eta-2\sum_{m>h}b^{-m}\right)
 \ge\eta.
\]
By \eqref{eq:weight},
\[
 \begin{aligned}
 \int_0^1\exp\left(v\sum_{j\in E_r}Y_j\right)\,\mathrm du
 &\le\int_0^1\prod_B P_B\,\mathrm du\\
 &\le C_\eta c_0\left(\prod_B P_B\right)
 =C_\eta\prod_B c_0(P_B)\\
 &=C_\eta\prod_B\left(1+\frac{v^2e^{Lv}}4\#B\right)\\
 &\le C_\eta\exp\left(\frac{v^2e^{Lv}}4\#E_r\right).
 \end{aligned}
\]

Each index belongs to $E_r$ for exactly $L$ values of $r$.
By H\"older's inequality,
\[
 \begin{aligned}
 \int_0^1 e^{tB_n}\,\mathrm du
 &=\int_0^1\prod_{r=0}^{p-1}
   \exp\left(\frac vp\sum_{j\in E_r}Y_j\right)\,\mathrm du\\
 &\le\prod_{r=0}^{p-1}\left(\int_0^1
   \exp\left(v\sum_{j\in E_r}Y_j\right)\,\mathrm du\right)^{1/p}\\
 &\le C_\eta\exp\left(\frac{v^2e^{Lv}}{4p}
                      \sum_{r=0}^{p-1}\#E_r\right)\\
 &=C_\eta\exp\left(\frac{np}{4L}t^2e^{pt}\right).
 \end{aligned}
\]
Together with Lemma~\ref{lem:moment-comparison}, this gives
\[
 \log(1+t^2/4)\le\Lambda_b(t)
 \le\frac{L+h}{4L}t^2e^{(L+h)t}.
\]
Divide by $t^2$ and let $t\downarrow0$, then $L\to\infty$.
\end{proof}

\begin{proof}[Proof of Theorem~\ref{thm:C}]
Put $s=1-\alpha$ and
\[
 F(t)=\inf_{\substack{\nu\in\mathcal M_T(K_b)\\ M(\nu)\ge t}}
 (s-e_\nu)\log b \qquad(0\le t\le1).
\]
We prove \eqref{eq:optimal} in the form $F(t)\sim t^2$ as $t\downarrow0$.

Fix $0\le r\le s\log b$. For the ergodic decomposition
$\nu=\int\mu\,\mathrm d\kappa(\mu)$, the convexity of $M$,
\eqref{eq:affine}, Theorem~\ref{thm:sharp} and \eqref{eq:moment-rate} give
\[
 \begin{aligned}
 rM(\nu)-(s-e_\nu)\log b
 &\le\int\bigl(rM(\mu)-\min\{s,1-d_\mu\}\log b\bigr)\,\mathrm d\kappa(\mu)\\
 &\le\max\{r-s\log b,\Lambda_b(r)\}=\Lambda_b(r).
 \end{aligned}
\]
Let $\nu_r$ attain the first maximum in \eqref{eq:moment-rate} and put
$t_r=M(\nu_r)$. Then
\begin{equation}\label{eq:level-moment-rate}
 \begin{aligned}
 \Lambda_b(r)
 &=rt_r-(1-d_{\nu_r})\log b\\
 &\le rt_r-(s-e_{\nu_r})\log b\\
 &\le rt_r-F(t_r)\le\sup_{0\le t\le1}\{rt-F(t)\}\\
 &=\sup_{\substack{\nu\in\mathcal M_T(K_b)\\0\le t\le M(\nu)}}
 \bigl\{rt-(s-e_\nu)\log b\bigr\}\\
 &=\sup_{\nu\in\mathcal M_T(K_b)}
 \bigl\{rM(\nu)-(s-e_\nu)\log b\bigr\}\le\Lambda_b(r).
 \end{aligned}
\end{equation}

For fixed $u>0$, \eqref{eq:level-moment-rate} and Lemma~\ref{lem:small} give
\[
 \begin{aligned}
 (u-1)rt_r
 &=urt_r-F(t_r)-\Lambda_b(r)\\
 &\le\Lambda_b(ur)-\Lambda_b(r)
 =\frac{u^2-1}{4}r^2+o(r^2).
 \end{aligned}
\]
Dividing by $r^2$ and letting $r\downarrow0$ and then $u\to1^\pm$
yields $t_r\sim r/2$, whence
\[
 F(t_r)=rt_r-\Lambda_b(r)\sim r^2/4\sim t_r^2.
\]

Fix $0<\varepsilon<1$ and put $r_\pm=2(1\pm\varepsilon)t$.
For all sufficiently small $t>0$, $t_{r_-}<t<t_{r_+}$.
By monotonicity of $F$,
\[
 (1-\varepsilon)^2t^2+o(t^2)=F(t_{r_-})
 \le F(t)\le F(t_{r_+})=(1+\varepsilon)^2t^2+o(t^2).
\]
Dividing by $t^2$ and letting $t\downarrow0$ and then
$\varepsilon\downarrow0$ proves \eqref{eq:optimal}.

By \eqref{eq:level-moment-rate} at $r=0$, $\max_{\nu\in\mathcal M_T(K_b)}e_\nu=s$.
Thus \eqref{eq:optimal} forces $M(\nu)=0$ for every maximizer $\nu$,
so $\nu=m_b$ by uniqueness of the Fourier transform.
\end{proof}

\subsection{Haar measure and zero sets of maximal dimension}\leavevmode
By Theorem~\ref{thm:geometric-variational} for $K=K_b$
and \eqref{eq:largest-zero},
\[
 \max_{\nu\ \mathrm{ergodic}}e_\nu
 =\max_{\nu\in\mathcal M_T(K_b)}e_\nu
 =\max_{z\in K_b}\dim_{\mathrm H}Z_z=1-\alpha.
\]
By Theorem~\ref{thm:C}, $m_b$ is the unique maximizer
of $e_\nu$ and hence is ergodic.

\begin{corollary}
For $m_b$-almost every $z\in K_b$ and every $c>0$,
\[
 \dim_{\mathrm H}\{u\in[-c,c]:\Delta_z(u)=0\}=1-\alpha.
\]
\end{corollary}

\begin{proof}
As in the proof of Theorem~\ref{thm:geometric-variational},
$e_{m_b}\le\dim_{\mathrm H}Z_z$ for $m_b$-almost every $z$.
By $T$-invariance, this holds simultaneously at all $T^kz$, $k\in\mathbb Z$.
Given $c>0$, choose $k\in\mathbb Z$ with $b^{-k}\le c<b^{1-k}$.
Then \eqref{phys:recenter-all} gives
\[
 \begin{aligned}
 1-\alpha=e_{m_b}
 &\le\dim_{\mathrm H}\bigl(b^{-k}Z_{T^kz}\bigr)\\
 &\le\dim_{\mathrm H}\{u\in[-c,c]:\Delta_z(u)=0\}\\
 &\le\dim_{\mathrm H}\bigl(b^{1-k}Z_{T^{k-1}z}\bigr)
 \le1-\alpha.
 \end{aligned}
\]
\end{proof}

By Corollary~\ref{cor:thin-bands}, some $Z_z$ supports
a $(1-\alpha)$-Frostman probability.

\begin{corollary}
Let $\rho$ be a $(1-\alpha)$-Frostman probability measure on $Z_z$
for some $z\in K_b$. Then
\[
 \frac1n\sum_{j=0}^{n-1}(T^j)_*\eta
 \xrightarrow{\mathrm w}m_b,\qquad
 \eta=(u\mapsto z+\mathbf q_b(u))_*\rho.
\]
\end{corollary}

\begin{proof}
By Lemma~\ref{lem:zero-entropy}\,\refpart{(i)}, every weak accumulation
point $\mu$ of these averages belongs to $\mathcal M_T(K_b)$ and satisfies
\[
 1-\alpha\le e_\mu\le\max_{\nu\in\mathcal M_T(K_b)}e_\nu=1-\alpha.
\]
Hence $\mu=m_b$ by uniqueness. Compactness gives convergence.
\end{proof}

\appendix

\section{Conditional information and entropy}

We first relate conditional information on dyadic cubes to local
dimension. We then prove Corollary~\ref{cor:sum-entropy}, which we use
to compare two heights in \S\ref{sec:tr-comparison} and two nearby
projections in the proof of Theorem~\ref{thm:alg-cp}.

\subsection{Conditional information and local dimension}

For finite-valued $X$, put $L=\imath(X\mid Y)-\imath(X\mid Y,Z)$.
Since $\mathbb E(2^{-L}\mid Y,Z)\le1$, Markov's inequality and
integration of the negative tail give
\begin{equation}\label{eq:info-tail}
 \mathbb P(L<-t)\le2^{-t},\qquad
 \mathbb E|L|\le I(X;Z\mid Y)+2/\log 2\qquad(t>0).
\end{equation}
For finite-valued $X_1,X_2$, applying the chain rule in both orders gives
\begin{equation}\label{eq:ambiguity}
 \mathbb E|\imath(X_1\mid Y)-\imath(X_2\mid Y)|
 \le H(X_1\mid Y,X_2)+H(X_2\mid Y,X_1).
\end{equation}

\begin{lemma}\label{lem:dyadic-information}
Let $X$ be a bounded random vector in $\mathbb R^n$ and let $Y$
take values in a standard Borel space. Suppose that
$\rho=\operatorname{Law}(X\mid Y)$ is almost surely exact dimensional
of dimension $d$. Then
\[
 \frac{\imath([X]_m\mid Y)}m\longrightarrow d
 \qquad\text{almost surely and in }L^1.
\]
\end{lemma}

\begin{proof}
Let $B_m=B(X,2^{-m})$ in the maximum norm and let $3J$ denote the
concentric triple of $J$. Since $[X]_m\subset B_m\subset 3[X]_m$,
\[
 0\le a_m:=-\log_2\rho(B_m)
 \le\imath_m:=\imath([X]_m\mid Y)=-\log_2\rho([X]_m).
\]
Put $\mathcal J_m=\{J\in\mathcal D_m:\rho(J)>0\}$. The triples $3J$
have overlap at most $3^n$, and $\#\mathcal J_m\lesssim 2^{nm}$ since
$X$ is bounded. Thus, for $t>0$,
\[
 \begin{alignedat}{2}
 &\mathbb P(\imath_m-a_m>mt\mid Y)
 &&\le 2^{-mt}\mathbb E\left(
 \frac{\rho(3[X]_m)}{\rho([X]_m)}\,\middle|\,Y\right)\\
 &&&=2^{-mt}\sum_{J\in\mathcal J_m}\rho(3J)
 \le 3^n2^{-mt},\\[3pt]
 &\mathbb P(\imath_m>m(n+t)\mid Y)
 &&\le 2^{-m(n+t)}\mathbb E(2^{\imath_m}\mid Y)\\
 &&&=2^{-m(n+t)}\#\mathcal J_m\lesssim 2^{-mt}.
 \end{alignedat}
\]
By exact dimensionality and Borel--Cantelli, almost surely
\[
 \frac{\imath_m}{m}
 =\frac{a_m}{m}+\frac{\imath_m-a_m}{m}\longrightarrow d.
\]
The second bound gives uniform integrability of $\imath_m/m$, hence
convergence in $L^1$.
\end{proof}

\subsection{Conditional entropy under addition}\label{app:entropy-addition}

Along a sequence $n\to\infty$, let $X,Y$ be uniformly
bounded real random variables, $Z=X+Y$ and $G$ a further random
variable. Choose $i$ uniformly
in $\{0,\ldots,n-1\}$, independently of $(G,X,Y)$, and put
\[
 X_i=2^iX-\lfloor2^iX\rfloor,\qquad
 \mathcal F=\sigma(G,i,[X]_i),\qquad
 \eta=\operatorname{Law}(X_i\mid\mathcal F).
\]
For a probability measure $\rho$ on $\mathbb R$ and $r>0$, put
\[
 C_r(\rho)=\sup_{t\in\mathbb R}\rho([t-r,t+r]).
\]
We use the following non-concentration condition at a random dyadic scale
\begin{equation}\label{eq:local-spread}
 \lim_{r\downarrow0}\limsup_{n\to\infty}\mathbb E C_r(\eta)=0.
\end{equation}
For $\rho$ as above and $\varepsilon>0$, put
\[
 \begin{aligned}
 &\Delta_{\mathrm{half}}(\rho)=\sum_{j\in\mathbb Z}
 \big|\rho([j,j+1/2))-\rho([j+1/2,j+1))\big|,\\
 &E_\varepsilon=\tfrac12\mathbb Z+[-\varepsilon,\varepsilon].
 \end{aligned}
\]

\begin{lemma}\label{lem:auxcp-halves}
Let $\rho,\nu$ be probability measures on $\mathbb R$ and $\eta$ a
probability measure on $[0,1)$. For $0<r<\varepsilon<1/4$,
\[
 \Delta_{\mathrm{half}}(\rho)\le 2\rho(E_\varepsilon)+\frac{2C_r(\eta)}{\varepsilon}
 +\frac4{r\varepsilon}\int d_{\mathrm{BL}}(\rho(\cdot-u),\nu)\,\mathrm d\eta(u).
\]
\end{lemma}

\begin{proof}
On each $[j,j+1)$, $j\in\mathbb Z$, set $g=1$ on a half of maximal
$\rho$-mass and $g=-1$ on the other. Then $f(t)=\int_0^t g(s)\,\mathrm ds$
vanishes on $\mathbb Z$, with $\|f\|_\infty\le1/2$ and
$\operatorname{Lip}(f)\le1$. For $0<|v|\le\varepsilon$,
$f(t+v)-f(t)=vg(t)$ off $E_\varepsilon$, so
\[
 \begin{aligned}
 \Delta_{\mathrm{half}}(\rho)=\int g\,\mathrm d\rho
 &\le 2\rho(E_\varepsilon)
 +\int\frac{f(t+v)-f(t)}{v}\,\mathrm d\rho(t)\\
 &\le 2\rho(E_\varepsilon)
 +\frac1{|v|}d_{\mathrm{BL}}(\rho(\cdot-v),\rho).
 \end{aligned}
\]

For independent $u,u'$ of law $\eta$, put $v=u-u'$.
Let $\mathcal P$ partition $[0,1)$ into
$\lceil1/\varepsilon\rceil$ equal intervals. By Cauchy--Schwarz and
the definition of $C_r$,
\[
 \begin{aligned}
 &p:=\mathbb P(|v|\le\varepsilon)
 \ge\sum_{J\in\mathcal P}\eta(J)^2
 \ge\frac1{\#\mathcal P}\ge\frac{\varepsilon}{2},\\
 &\mathbb P(|v|<r)
 \le\int\eta([u-r,u+r])\,\mathrm d\eta(u)\le C_r(\eta).
 \end{aligned}
\]
Splitting $\{|v|\le\varepsilon\}$ at $|v|=r$ and using
$\Delta_{\mathrm{half}}(\rho)\le1$ for $|v|<r$, we obtain by translation
invariance and the triangle inequality
\[
 \begin{aligned}
 p\Delta_{\mathrm{half}}(\rho)
 &\le 2p\rho(E_\varepsilon)+\mathbb P(|v|<r)
 +\frac1r\mathbb E\,
 d_{\mathrm{BL}}(\rho(\cdot-u),\rho(\cdot-u'))\\
 &\le 2p\rho(E_\varepsilon)+C_r(\eta)
 +\frac2r\int
 d_{\mathrm{BL}}(\rho(\cdot-u),\nu)\,\mathrm d\eta(u).
 \end{aligned}
\]
Dividing by $p\ge\varepsilon/2$ proves the claim.
\end{proof}

\begin{lemma}\label{lem:tr-add}
Suppose that \eqref{eq:local-spread} holds and
\[
 I([X]_n;[Y]_n\mid G)+I([X]_n;[Z]_n\mid G)=o(n).
\]
Then $H([Y]_n\mid G)=n+o(n)$.
\end{lemma}

\begin{proof}
Put
\[
 \begin{aligned}
 &\rho=\operatorname{Law}(2^iY\mid\mathcal F),\\
 &\nu=\operatorname{Law}(2^iY+X_i\mid\mathcal F)
 =\operatorname{Law}(2^iZ-\lfloor2^iX\rfloor\mid\mathcal F).
 \end{aligned}
\]

\textbf{Claim.} We have
\[
 D_n:=\mathbb E\int d_{\mathrm{BL}}(\rho(\cdot-u),\nu)\,\mathrm d\eta(u)
 \longrightarrow0.
\]

Let $\mathcal F_k=\mathcal F\vee\sigma([X_i]_k)$ for $k\ge0$, so
$\mathcal F_0=\mathcal F$. Define $\rho_k,\nu_k$ as above with
$\mathcal F_k$ in place of $\mathcal F$. For $W\in\{Y,Z\}$, put
\[
 \begin{aligned}
 &P_{W,k}=\operatorname{Law}([W]_n\mid\mathcal F_k),\\
 &M_j=I([X]_j;[W]_n\mid G).
 \end{aligned}
\]
Since $(i,[X]_i,[X_i]_k)\simeq(i,[X]_{i+k})$ and
$M_{j+1}-M_j\le H([X]_{j+1}\mid[X]_j)\le1$, Pinsker's inequality
and the chain rule give, for fixed $k\ge1$,
\[
 \begin{aligned}
 n\mathbb E\|P_{W,k}-P_{W,0}\|_{\mathrm{TV}}^2
 &\lesssim nI([X_i]_k;[W]_n\mid\mathcal F)\\
 &=\sum_{j=0}^{n-1}(M_{j+k}-M_j)
 =\sum_{j=0}^{k-1}(M_{n+j}-M_j)\\
 &\le kM_n+\frac{k(k-1)}2=o(n).
 \end{aligned}
\]

Given $\mathcal F_k$, $X_i$ lies in an interval of length $2^{-k}$,
while replacing $W$ by the midpoint of $[W]_n$ changes $2^iW$ by at
most $2^{i-n-1}$. Hence
\[
 \begin{aligned}
 D_n&=\mathbb E\,d_{\mathrm{BL}}(\rho(\cdot-X_i),\nu)\\
 &\le\mathbb E\,d_{\mathrm{BL}}(\rho_k(\cdot-X_i),\nu_k)
 +\mathbb E\bigl(d_{\mathrm{BL}}(\rho_k,\rho)+d_{\mathrm{BL}}(\nu_k,\nu)\bigr)\\
 &\le 2^{-k}+2\mathbb E\,2^{i-n}
 +\sum_{W\in\{Y,Z\}}\mathbb E\|P_{W,k}-P_{W,0}\|_{\mathrm{TV}}\\
 &=2^{-k}+o(1).
 \end{aligned}
\]
Since $k$ is arbitrary, the claim follows.

Let $a$ be uniform on $[0,1)$, independent of $(G,X,Y,i)$, and put
\[
 \widetilde Y=Y+a,\qquad
 \widetilde\rho=\rho(\cdot-2^ia),\qquad
 \widetilde\nu=\nu(\cdot-2^ia).
\]
Fix $0<r<\varepsilon<1/4$.
Given $a$ and $[Y]_n$, $[\widetilde Y]_n$ takes at most two values.
By the chain rule and the binary entropy bound
\[
 -p\log_2p-(1-p)\log_2(1-p)\ge1-|2p-1|\qquad(0\le p\le1),
\]
we obtain
\[
 \begin{aligned}
 \frac{H([Y]_n\mid G)+1}{n}
 &\ge\frac{H([\widetilde Y]_n\mid G,a)-H([\widetilde Y]_0\mid G,a)}{n}\\
 &=H([\widetilde Y]_{i+1}\mid G,a,i,[\widetilde Y]_i)\\
 &\ge H([\widetilde Y]_{i+1}\mid\mathcal F,a,[\widetilde Y]_i)\\
 &=\mathbb E\bigl(H(\widetilde\rho,\mathcal D_1)
 -H(\widetilde\rho,\mathcal D_0)\bigr)\\
 &\ge1-\mathbb E\Delta_{\mathrm{half}}(\widetilde\rho)\\
 &\ge1-8\varepsilon-\frac2\varepsilon\mathbb E C_r(\eta)
 -\frac4{r\varepsilon}D_n,
 \end{aligned}
\]
where the last step uses Lemma~\ref{lem:auxcp-halves} for
$(\widetilde\rho,\widetilde\nu,\eta)$, translation invariance of
$d_{\mathrm{BL}}$ and the identity
$\mathbb E\widetilde\rho(E_\varepsilon)=4\varepsilon$, which holds
since $2^ia$ is uniform modulo one given $\mathcal F$.
Since $H([Y]_n\mid G)\le n+O(1)$, the result follows from the claim
and \eqref{eq:local-spread} by letting $n\to\infty$, $r\downarrow0$
and $\varepsilon\downarrow0$ in this order.
\end{proof}

\begin{corollary}\label{cor:sum-entropy}
Suppose that \eqref{eq:local-spread} holds and that for some $\tau$,
\[
 \begin{aligned}
 &\max_{W\in\{Y,Z\}}H([W]_n\mid G)\le\tau n+o(n),\\
 &H([Y]_n,[Z]_n\mid G,[X]_n)\ge\tau n-o(n).
 \end{aligned}
\]
Then $\tau=1$.
\end{corollary}

\begin{proof}
Since $\lfloor2^nZ\rfloor-\lfloor2^nX\rfloor-\lfloor2^nY\rfloor
\in\{0,1\}$, the chain rule gives, for each $W\in\{Y,Z\}$,
\[
 \begin{aligned}
 \tau n-o(n)
 &\le H([Y]_n,[Z]_n\mid G,[X]_n)\\
 &\le H([W]_n\mid G,[X]_n)+1\\
 &=H([W]_n\mid G)-I([X]_n;[W]_n\mid G)+1\\
 &\le\tau n-I([X]_n;[W]_n\mid G)+o(n).
 \end{aligned}
\]
Thus $I([X]_n;[W]_n\mid G)=o(n)$ for both choices of $W$.
By Lemma~\ref{lem:tr-add},
\[
 \tau n+o(n)=H([Y]_n\mid G)=n+o(n),
\]
so $\tau=1$.
\end{proof}

\section{A projection theorem for CP-distributions}

We study the limits of the averaged laws of dyadic magnifications
in \S\ref{sec:alg-magnifications} and prove the projection theorem
used in the proof of Lemma~\ref{lem:alg-magnifications}.

\subsection{Dyadic magnifications and ergodic components}\label{app:cp-magnification}

Let $\rho$ be a probability measure on $[0,1)^m$. For $\xi\in[0,1)^m$,
$i\ge0$ and Borel $E\subset[0,1)^m$, put
\[
 \begin{aligned}
 &a_i=2^{-i}\lfloor2^i\xi\rfloor,\qquad
 [\xi]_i=a_i+2^{-i}[0,1)^m,\qquad \xi_i=2^i(\xi-a_i),\\
 &\rho_i(E)=\frac{\rho(a_i+2^{-i}E)}{\rho([\xi]_i)}
 \qquad\text{if }\rho([\xi]_i)>0,
 \end{aligned}
\]
where the integer part is taken coordinatewise.
For pairs $(\rho,\xi)$ with $\rho([\xi]_1)>0$, define the dyadic
magnification by
\[
 \mathcal M(\rho,\xi)=(\rho_1,\xi_1).
\]
Then for $\rho$-almost every $\xi$,
\[
 \mathcal M^i(\rho,\xi)=(\rho_i,\xi_i)\qquad(i\ge0).
\]

The law of a random pair $(\rho,\xi)$ is \emph{adapted} if
$\operatorname{Law}(\xi\mid\rho)=\rho$. In this case,
\[
 \operatorname{Law}(\xi_i\mid\rho,[\xi]_i)
 =\rho_i=\operatorname{Law}(\xi_i\mid\rho_i)\qquad(i\ge0).
\]
An adapted law $Q$ is a \emph{dyadic CP-distribution} if
$\mathcal M_*Q=Q$ and $\rho$ gives zero mass to all dyadic
boundaries $Q$-almost surely.

\begin{lemma}\label{lem:cp-components}
Let $(\rho,\xi)$ have an adapted law and let $s$ be a random variable
taking values in a standard Borel space $S$.
\begin{enumerate}
\item Suppose that the law of $(\rho,\xi,s)$ is invariant under
$\mathcal M\times\mathrm{id}$ and that $\rho$ gives zero mass to
dyadic boundaries almost surely. Then almost every ergodic component
is of the form $Q\times\delta_t$, where $Q$ is an ergodic dyadic
CP-distribution and $t\in S$.
\item Suppose that $S$ is a compact metric space and $\xi$ is uniform
on $[0,1)^m$. Then there exist $L_k\to\infty$ and, on an extension
of the original probability space, a random ergodic dyadic
CP-distribution $Q$ such that
\[
 \begin{aligned}
 &\frac1{L_k}\sum_{i<L_k}\operatorname{Law}(\rho_i,\xi_i,s)
 \xrightarrow{\mathrm{w}}\mathbb E[Q\times\delta_s],\\
 &\frac1{L_k}\sum_{i<L_k}\mathbb E H(\rho_i,\mathcal D_1)
 \longrightarrow\mathbb E H_Q([\xi]_1\mid\rho).
 \end{aligned}
\]
\end{enumerate}
\end{lemma}

\begin{proof}
(i) Since $s$ is invariant, almost every ergodic component of the joint
law has the form $Q\times\delta_t$ with $Q$ ergodic for $\mathcal M$.
By uniqueness, projecting these components onto $(\rho,\xi)$ gives the
ergodic decomposition of the marginal. Almost every $Q$ inherits the
boundary condition, so it remains to prove adaptedness.

Let $\mathcal I$ be the $\mathcal M$-invariant $\sigma$-algebra
of $(\rho,\xi)$.

\textbf{Claim 1.} $\mathcal I\subseteq\sigma(\rho)$ modulo null sets.

For $A\in\mathcal I$, stationarity, invariance of
$A$ and adaptedness give
\[
 \begin{aligned}
 \|\mathbf1_A-\mathbb E(\mathbf1_A\mid\rho)\|_2
 &=\|\mathbf1_A-\mathbb E(\mathbf1_A\mid\rho_i)\|_2\\
 &=\|\mathbf1_A-\mathbb E(\mathbf1_A\mid\rho,[\xi]_i)\|_2\\
 &\xrightarrow[i\to\infty]{}0,
 \end{aligned}
\]
where the limit follows by martingale convergence since
$\sigma(\rho,[\xi]_i)\uparrow\sigma(\rho,\xi)$.
This proves Claim~1. Consequently,
\[
 \operatorname{Law}(\xi\mid\rho,\mathcal I)
 =\operatorname{Law}(\xi\mid\rho)=\rho,
\]
so almost every $Q$ is adapted, proving (i).

(ii) Let $\mathcal P(K)$ denote the space of Borel probabilities on
$K=[0,1]^m$. By compactness of $\mathcal P(K)\times K\times S$,
we may choose $L_k\to\infty$ such that
\[
 \mathbb P_{L_k}\xrightarrow{\mathrm{w}}\mathbb P_\infty,\qquad
 \text{where }\mathbb P_L=\frac1L\sum_{i<L}\operatorname{Law}(\rho_i,\xi_i,s).
\]

\textbf{Claim 2.} $\mathbb P_\infty$ satisfies the hypotheses of (i).

For $f\in C(\mathcal P(K)\times K)$, adaptedness gives
\[
 \mathbb E_L f(\rho,\xi)
 =\mathbb E_L\int f(\rho,x)\,\mathrm d\rho(x).
\]
The map $\rho\mapsto\int f(\rho,x)\,\mathrm d\rho(x)$ is continuous,
so the identity passes to the weak limit $\mathbb P_\infty$.
Thus its $(\rho,\xi)$-marginal is adapted.
Since each $\xi_i$ is uniform,
\[
 \mathbb E_\infty\rho=\operatorname{Law}_\infty(\xi)
 =\operatorname{Law}(\xi_0).
\]
Hence $\mathbb P_\infty$-almost surely, $\rho$ gives zero mass to
dyadic boundaries, $\xi\in\operatorname{int}[\xi]_1$ and
$\rho([\xi]_1)>0$.

At such pairs both $\mathcal M$ and the bounded function
$H(\rho,\mathcal D_1)$ are continuous. By weak convergence and
\[
 \begin{aligned}
 \|(\mathcal M\times\mathrm{id})_*\mathbb P_L-\mathbb P_L\|_{\mathrm{TV}}
 &=\frac1L\big\|\operatorname{Law}(\rho_L,\xi_L,s)
 -\operatorname{Law}(\rho,\xi,s)\big\|_{\mathrm{TV}}\\
 &\le\frac2L,
 \end{aligned}
\]
$\mathbb P_\infty$ is invariant under $\mathcal M\times\mathrm{id}$,
proving Claim~2.

By Claim~2 and (i), the ergodic decomposition has the form
\[
 \mathbb P_\infty=\int Q\times\delta_t\,\mathrm d\kappa(Q,t).
\]
Disintegrating $\kappa$ over its second marginal $\operatorname{Law}(s)$,
we may realize $(Q,s)$ with law $\kappa$ on an extension of the
original probability space. Thus, by weak convergence and adaptedness of $Q$,
\[
 \begin{aligned}
 &\mathbb P_{L_k}\xrightarrow{\mathrm{w}}\mathbb P_\infty
 =\mathbb E[Q\times\delta_s],\\
 &\frac1{L_k}\sum_{i<L_k}\mathbb E H(\rho_i,\mathcal D_1)
 \longrightarrow\int H(\rho,\mathcal D_1)\,\mathrm d\mathbb P_\infty
 =\mathbb E H_Q([\xi]_1\mid\rho).
 \end{aligned}
\]
\end{proof}

\subsection{Dimensions of linear images and conditional measures}\label{app:cp-linear}

Let $Q$ be an ergodic dyadic CP-distribution on $[0,1)^m$.
For a fixed linear map $A$ from $\mathbb R^m$ to a Euclidean space, put
\[
 \begin{alignedat}{2}
 &h_Q=H_Q([\xi]_1\mid\rho),\qquad
 &&d_Q(A)=I_Q([\xi]_1;A\xi\mid\rho),\\
 &\rho_\xi^A=\operatorname{Law}_Q(\xi\mid\rho,A\xi),\qquad
 &&R=\operatorname{Law}_Q(\rho_\xi^A,\xi).
 \end{alignedat}
\]
Here $\rho_\xi^A$ is the conditional measure of $\rho$ on $\xi+\ker A$,
chosen measurably in $(\rho,A\xi)$. Thus
\[
 h_Q-d_Q(A)=H_Q([\xi]_1\mid\rho,A\xi)
 =\mathbb E_Q H(\rho_\xi^A,\mathcal D_1).
\]

For a subspace $H\subseteq\mathbb R^m$, let $\pi_H$ denote
orthogonal projection onto $H$. Since $A\xi\simeq\pi_H\xi$ for
$H=(\ker A)^\perp$, $d_Q(A)$ depends only on the row space of $A$.
We therefore write $d_Q(H):=d_Q(\pi_H)$.

For a second linear map $B$ with row space $L=(\ker B)^\perp$, put
\[
 \begin{aligned}
 &(A,B)x=(Ax,Bx),\\
 &d_Q(A,B):=d_Q((A,B)).
 \end{aligned}
\]
Since $(A\xi,B\xi)\simeq\pi_{H+L}\xi$, the chain rule gives
\[
 d_Q(H)=d_Q(A)\le d_Q(A,B)=d_Q(H+L)\le d_Q(\mathbb R^m)=h_Q.
\]

\begin{lemma}\label{lem:alg-linear}\leavevmode
\begin{enumerate}
\item The measure $A_*\rho$ is almost surely exact dimensional
of dimension $d_Q(A)$, where
\[
 0\le d_Q(A)\le\min\{h_Q,\operatorname{rank} A\}.
\]
Moreover, almost surely and in $L^1(Q)$,
\begin{equation}\label{eq:alg-linear}
 \begin{alignedat}{2}
 &\frac{\imath_Q([A\xi]_n\mid\rho)}n &&\longrightarrow d_Q(A),\\
 &\frac{H(A_*\rho,\mathcal D_n)}n &&\longrightarrow d_Q(A).
 \end{alignedat}
\end{equation}
\item The law $R$ is an ergodic dyadic CP-distribution.
For each fixed linear map $B$ from $\mathbb R^m$ to a Euclidean space,
$B_*\rho_\xi^A$ is $Q$-almost surely exact dimensional with
\begin{equation}
 \dim(B_*\rho_\xi^A)=d_R(B)=d_Q(A,B)-d_Q(A).
\end{equation}
\end{enumerate}
\end{lemma}

\begin{proof}
(i) By \S\ref{app:cp-magnification},
\[
 \begin{aligned}
 A\xi=Aa_1+\tfrac12 A\xi_1,\quad
 \operatorname{Law}_Q(\xi_1\mid\rho,[\xi]_1)
 =\rho_1=\operatorname{Law}_Q(\xi_1\mid\rho_1).
 \end{aligned}
\]
Since $[\xi]_1$ determines $a_1$, Lemma~\ref{lem:affine-information}
applied to $\mathcal M$ with $(U,S,V)=(\rho,[\xi]_1,A\xi)$ and
$c=1/2$ shows that
$\eta=A_*\rho$ is almost surely exact dimensional with
\[
 \dim\eta=I_Q([\xi]_1;A\xi\mid\rho)=d_Q(A).
\]
The rank bound follows from $\eta(\operatorname{ran}A)=1$.

Lemma~\ref{lem:dyadic-information} gives the first limit in
\eqref{eq:alg-linear}. For the second, write
\[
 \begin{aligned}
 \frac{H(\eta,\mathcal D_n)}n
 =\mathbb E_Q\left(\left.\frac{\imath_Q([A\xi]_n\mid\rho)}n
      \right|\rho\right)
 =\int\frac{-\log_2\eta([y]_n)}n\,\mathrm d\eta(y).
 \end{aligned}
\]
The limit holds in $L^1(Q)$ by contraction and almost surely by
Lemma~\ref{lem:dyadic-information} applied to $\eta$ with trivial
conditioning.

(ii) Put $\nu=\rho_\xi^A$. By the tower property,
\[
 \begin{aligned}
 \operatorname{Law}_Q(\xi\mid\nu)
 =\nu=\operatorname{Law}_Q(\xi\mid\rho,A\xi),
 \quad\mathbb E_Q\nu=\mathbb E_Q\rho.
 \end{aligned}
\]
Thus $R$ is adapted and satisfies the boundary condition.
Disintegrating the common conditional law of $\xi_1$ in \refpart{(i)}
over $A\xi_1$ and using $\mathcal M_*Q=Q$, we obtain $Q$-almost surely
\[
 \begin{aligned}
 \nu_1
 &=\operatorname{Law}_Q(\xi_1\mid\rho,[\xi]_1,A\xi)\\
 &=\operatorname{Law}_Q(\xi_1\mid\rho,[\xi]_1,A\xi_1)\\
 &=\operatorname{Law}_Q(\xi_1\mid\rho_1,A\xi_1)
 =(\rho_1)^A_{\xi_1}.
 \end{aligned}
\]
Hence $(\rho,\xi)\mapsto(\nu,\xi)$ is a factor map, so $R$ is
invariant and ergodic.

By \refpart{(i)}, the conditional law identity above and the chain rule,
\begin{align*}
 \dim(B_*\nu)
 &=d_R(B)=I_Q([\xi]_1;B\xi\mid\nu)\\*
 &=I_Q([\xi]_1;B\xi\mid\rho,A\xi)\\*
 &=I_Q([\xi]_1;(A\xi,B\xi)\mid\rho)-I_Q([\xi]_1;A\xi\mid\rho)\\*
 &=d_Q(A,B)-d_Q(A).
\end{align*}
\end{proof}

For a fixed target space, $(Q,A)\mapsto d_Q(A)$ is Borel
by \eqref{eq:alg-linear}, since $(A,\rho)\mapsto H(A_*\rho,\mathcal D_n)$
is Borel.

\subsection{Exceptional directions}\leavevmode
\begin{theorem}\label{thm:alg-cp}
Let $Q$ be an ergodic dyadic CP-distribution on $[0,1)^m$ and put
$s=\min\{1,h_Q\}$. Then
\[
 \mathcal E_Q=\{\pi\in\mathbb R^m:d_Q(\pi)<s\}
\]
is a countable union of subspaces $H$ with $d_Q(H)<s$.
\end{theorem}

For the planar case, see the proof of Theorem~4.11 in Wu~\cite{wu2025}.

\begin{lemma}\label{lem:auxcp-transverse}
Let $(\rho,\xi)$ have an ergodic dyadic CP-distribution $Q$ on
$[0,1)^m$, and let $H\subsetneq\mathbb R^m$ be a subspace such that
$d_Q(L)>d_Q(H)$ for every subspace $L\supsetneq H$. Put
\[
 K_H=\{u\in H^\perp:\tfrac12\le\|u\|\le1\}.
\]
For $u\in K_H$, let $X=u\xi$ and $X_i=2^iX-\lfloor2^iX\rfloor$. Then
\[
 \lim_{r\downarrow0}\sup_{\substack{u\in K_H\\i\ge0}}
 \mathbb E_Q C_r\bigl(
 \operatorname{Law}_Q(X_i\mid\rho,\pi_H\xi,[X]_i)\bigr)=0.
\]
\end{lemma}

\begin{proof}
Put $\nu=\rho_\xi^{\pi_H}$ and $R=\operatorname{Law}_Q(\nu,\xi)$.
By Lemma~\ref{lem:alg-linear}\,\refpart{(ii)}, $R$ is an ergodic dyadic
CP-distribution and, for each fixed $v\in K_H$,
\[
 \dim(v_*\nu)=d_Q(H+\mathbb R v)-d_Q(H)>0
 \qquad\text{almost surely}.
\]

Let $(\nu_i,\xi_i)=\mathcal M^i(\nu,\xi)$ and
$\mathcal A_i=\sigma(\rho,\pi_H\xi,[\xi]_i)$.
Since $\operatorname{Law}_Q(\xi_i\mid\mathcal A_i)=\nu_i$,
\[
 \mu_i:=\operatorname{Law}_Q(2^iX\mid\mathcal A_i)
 =(x\mapsto ux+2^iua_i)_*\nu_i.
\]
As $\operatorname{diam}(\operatorname{supp}\mu_i)\le\sqrt m$,
only $O_m(1)$ cells in $\mathcal D_0$ have positive $\mu_i$-mass.

By compactness of $K_H$, it suffices to consider $r\downarrow0$
and $u\to v\in K_H$, uniformly in $i$. Since $[X]_i\simeq[2^iX]_0$,
conditional Jensen's inequality, disintegration over $\mathcal D_0$
and invariance of $R$ give
\begin{equation}
 \begin{aligned}
 &\mathbb E_Q C_r\bigl(
   \operatorname{Law}_Q(X_i\mid\rho,\pi_H\xi,[X]_i)\bigr)\\
 &\quad\le\mathbb E_Q C_r\bigl(
   \operatorname{Law}_Q(2^iX\mid\mathcal A_i,[2^iX]_0)\bigr)\\
 &\quad=\mathbb E_Q\sum_{J\in\mathcal D_0}
   \sup_{t\in\mathbb R}\mu_i(J\cap[t-r,t+r])\\
 &\quad\lesssim_m\mathbb E_Q C_r(u_*\nu_i)
   =\mathbb E_R C_r(u_*\nu)\\
 &\quad\le\mathbb E_R C_{r+\sqrt m\|u-v\|}(v_*\nu)\longrightarrow0.
 \end{aligned}
\end{equation}
The limit follows by dominated convergence, since $v_*\nu$ is almost surely nonatomic.
\end{proof}

\begin{proof}[Proof of Theorem~\ref{thm:alg-cp}]
Let $(\rho,\xi)\sim Q$ and write
$H_\ell(v)=H_Q([v\xi]_\ell\mid\rho)$.

\textbf{Claim 1.} If $v_j\to v$, $n_j\to\infty$ and
$d_Q(v_j)\le d_Q(v)+o(1)$, then
\[
 \frac{H_{n_j}(v_j)}{n_j}\longrightarrow d_Q(v).
\]

For bounded $u$, $[\xi]_k$ leaves $O(1)$ choices for $[u\xi]_k$.
By adaptedness, invariance and the one-bit bound for translated dyadic grids,
\[
 \begin{aligned}
 H_{k+\ell}(u)-H_k(u)
 &=H_Q([u\xi]_{k+\ell}\mid\rho,[u\xi]_k)\\
 &\ge H_Q([u\xi]_{k+\ell}\mid\rho,[\xi]_k)-O(1)\\
 &=H_Q([u\xi_k]_\ell\mid\rho,[\xi]_k)+O(1)=H_\ell(u)+O(1).
 \end{aligned}
\]
For fixed $r$, once $\|v_j-v\|\le2^{-r}$, we have
$H_r(v_j)=H_r(v)+O(1)$. Iterating at block lengths $r$ and $n_j$
gives, with $C$ independent of $r$ and $j$,
\[
 \left\lfloor\frac{n_j}{r}\right\rfloor\bigl(H_r(v)-C\bigr)
 \le H_{n_j}(v_j)
 \le\lim_{k\to\infty}\frac{H_{kn_j}(v_j)}{k}+C
 =n_jd_Q(v_j)+C.
\]
Claim~1 follows by letting $j\to\infty$ and then $r\to\infty$,
using Lemma~\ref{lem:alg-linear}\,\refpart{(i)}.

Fix $\pi\in\mathcal E_Q$, put $\tau=d_Q(\pi)$ and choose a subspace
$H\ni\pi$ of maximal dimension with $d_Q(H)=\tau$.
By monotonicity and maximality,
\[
 \pi\in H\subseteq\mathcal E_Q,\qquad
 d_Q(L)>\tau\quad(L\supsetneq H).
\]

\textbf{Claim 2.} We have
\[
 \liminf_{\substack{\pi'\to\pi\\\pi'\notin H}}d_Q(\pi')>\tau.
\]
Otherwise take $\pi'\to\pi$ outside $H$ with $d_Q(\pi')\le\tau+o(1)$.
Choose $n$ so that
\[
 2^{-n-1}<\operatorname{dist}(\pi',H)\le2^{-n},\qquad
 u=2^n\pi_{H^\perp}(\pi')\in K_H.
\]
Since $n\to\infty$, Claim~1 for $\pi'$ and
Lemma~\ref{lem:alg-linear}\,\refpart{(i)} for $\pi_H$ give
\[
 H_Q([J\xi]_\ell\mid\rho)=\ell\tau+o(n)
 \qquad(J=\pi_H,\pi',\quad\ell=n,2n).
\]

Put $k=\lfloor2^n\pi_H\xi\rfloor$ and
\[
 \begin{alignedat}{2}
 &G=(\rho,k),\qquad &&X=u\xi,\\
 &Y=\pi'(2^n\pi_H\xi-k),\qquad &&Z=X+Y=2^n\pi'\xi-\pi'k.
 \end{alignedat}
\]
Then $X,Y,Z$ are uniformly bounded, and \eqref{eq:local-spread}
follows from Lemma~\ref{lem:auxcp-transverse} by conditional Jensen's inequality.

Given $[\xi]_n$, $(k,[X]_n)$ has $O(1)$ possible values, and
$\pi'\xi_n-Z=\pi'(k-\lfloor2^n\xi\rfloor)$.
Thus, for $(J,W)\in\{(\pi_H,Y),(\pi',Z)\}$, adaptedness, invariance
and the chain rule give
\[
 \begin{aligned}
 n\tau+o(n)
 &=H_Q([\pi'\xi]_n\mid\rho)\\
 &=H_Q([\pi'\xi_n]_n\mid\rho,[\xi]_n)\\
 &\le H_Q(k,[X]_n,[Z]_n\mid\rho,[\xi]_n)+O(1)\\
 &\le H_Q([Y]_n,[Z]_n\mid G,[X]_n)+O(1)\\
 &\le H_Q([W]_n\mid G)+O(1)\\
 &\le H_Q([J\xi]_{2n}\mid\rho,[J\xi]_n)+O(1)\\
 &=H_Q([J\xi]_{2n}\mid\rho)-H_Q([J\xi]_n\mid\rho)+O(1)\\
 &=n\tau+o(n).
 \end{aligned}
\]
Corollary~\ref{cor:sum-entropy} gives $\tau=1$, a contradiction.

By Claim~2, each $\pi\in\mathcal E_Q$ admits a rational ball $B$ and
$t\in\mathbb Q$ with
\[
 \pi\in B\cap\{v:d_Q(v)<t\}\subseteq H\subseteq\mathcal E_Q.
\]
Keeping one such $H$ for each pair $(B,t)$ proves the theorem.
\end{proof}

\section{A Diophantine estimate for transcendental bases}

\begin{proposition}\label{prop:tr-separation}
Let $b>1$ be transcendental. There exists $c_b>0$ such that,
for infinitely many $m\in\mathbb N$,
\[
 \min_{1/2\le |v|\le\mathrm e^{c_bm^2}}
 \max_{0\le j\le m}\|b^jv\|_{\mathbb T}>2^{-m/2}.
\]
\end{proposition}

For a nonzero polynomial
$P(X)=\sum_{j=0}^s P_jX^j=P_s\prod_{j=1}^s(X-\zeta_j)$,
write $\|P\|_p$ for the $\ell^p$-norm of its coefficient vector and
\[
 M(P)=|P_s|\prod_{j=1}^s\max\{1,|\zeta_j|\}
\]
for its Mahler measure. Put
\[
 \begin{alignedat}{2}
 &h(P)=\log\|P\|_1,\qquad &&\operatorname{size}(P)=\deg P+h(P).
 \end{alignedat}
\]
For a real matrix $A$, write $\operatorname{vol}(A)=\det(AA^\top)^{1/2}$.

\begin{lemma}\label{lem:sep-hankel}
Let $H=(p_{i+j})_{0\le i,j<\ell}$ be a singular integer Hankel
matrix with $p_0\ne0$. There is a primitive polynomial
$P\in\mathbb Z[X]$ of degree $1\le s\le\operatorname{rank}H$ such that
\[
 \begin{alignedat}{2}
 &\sum_{j=0}^sP_jp_{i+j}=0\quad(0\le i<\ell),\qquad
 &&M(P)^{\ell-s}\le\operatorname{vol}(V),
 \end{alignedat}
\]
where $V$ consists of the first $s$ rows of $H$.
\end{lemma}

\begin{proof}
Let $s$ be minimal such that the first $s+1$ columns of $H$ are linearly
dependent, and choose a primitive integer relation $(P_0,\ldots,P_s)$
among them. This gives the required recurrence. Since $p_0\ne0$ and
$H$ is symmetric, minimality gives
\[
 \begin{alignedat}{2}
 &P_s\ne0,\qquad &&1\le s=\operatorname{rank}V\le\operatorname{rank}H.
 \end{alignedat}
\]
Let the rows of $B$ be the coefficient vectors of
$P,XP,\ldots,X^{\ell-s-1}P$ in the basis $1,X,\ldots,X^{\ell-1}$.
The distinct degrees give $\operatorname{rank}B=\ell-s$.
It remains to show that
\[
 M(P)^{\ell-s}\le\operatorname{vol}(B)\le\operatorname{vol}(V).
\]

For the upper bound, the recurrence gives
\[
 (VB^\top)_{ij}=\sum_{k=0}^sP_kp_{i+j+k}=0
 \qquad(0\le i<s,\ 0\le j<\ell-s).
\]
Write $V_I$ and $B_J$ for the submatrices of $V$ and $B$ with columns
indexed by $I$ and $J$, respectively. By orthogonality, Laplace
expansion, Cauchy--Schwarz and Cauchy--Binet,
\[
 \begin{aligned}
 \operatorname{vol}(V)\operatorname{vol}(B)
 =\left|\det\begin{pmatrix}V\\ B\end{pmatrix}\right|
 \le\sum_{\#I=s}|\det V_I|\,|\det B_{I^c}|
 \le\operatorname{vol}(V)\operatorname{vol}(B).
 \end{aligned}
\]
Equality in Cauchy--Schwarz gives
\[
 |\det V_I|=\frac{\operatorname{vol}(V)}{\operatorname{vol}(B)}
 |\det B_{I^c}|\qquad(\#I=s).
\]
Since $P$ is primitive, the shifts $X^jP$ remain linearly independent
modulo every prime. Thus the maximal minors of $B$ are coprime, and
\[
 \frac{\operatorname{vol}(V)}{\operatorname{vol}(B)}
 =\gcd_{\#I=s}|\det V_I|\ge1.
\]

\begin{samepage}
For the lower bound, applying Gram--Schmidt without normalization to
the rows of $B$ gives the coefficient vectors of $PF_j$, where $F_j$
is monic of degree $j$.
By Parseval's identity and Jensen's formula,
\begin{align*}
 \operatorname{vol}(B)
 &=\prod_{j=0}^{\ell-s-1}\|PF_j\|_2\\*
 &\ge\prod_{j=0}^{\ell-s-1}M(PF_j)\\*
 &=M(P)^{\ell-s}\prod_{j=0}^{\ell-s-1}M(F_j)
 \ge M(P)^{\ell-s}.
\end{align*}
\end{samepage}
\end{proof}

\begin{lemma}\label{lem:sep-factor}
Let $b$ be as in Proposition~\ref{prop:tr-separation} and put
$a=(\log 2)/2$. There exists $K=K(b)>0$ such that for all sufficiently
small $c>0$ and all sufficiently large $m$, if $p_0,\ldots,p_m\in\mathbb Z$
and
\[
 \begin{alignedat}{2}
 &\frac12\le v\le\mathrm e^{cm^2},\qquad
 &&\max_{0\le j\le m}|p_j-vb^j|\le\mathrm e^{-am},
 \end{alignedat}
\]
then there is a primitive irreducible polynomial $R\in\mathbb Z[X]$
with positive leading coefficient satisfying
\begin{equation}\label{eq:tr-factor}
 \begin{alignedat}{2}
 &1\le\operatorname{size}(R)\le K(a+cm),\qquad
 &&-\log|R(b)|\ge\frac{m}{2K}\operatorname{size}(R).
 \end{alignedat}
\end{equation}
\end{lemma}

\begin{proof}
Put $t=a+m^{-1}\log v$. Any nontrivial relation
$\sum_{j=0}^sP_jp_j=0$ with~${s\le m}$ gives
\[
 |P(b)|=\left|\sum_{j=0}^sP_j\left(b^j-\frac{p_j}{v}\right)\right|
 \le\mathrm e^{h(P)-mt}.
\]
We seek such a primitive $P$ with $s+\log M(P)\lesssim_b t$.

Put $\ell=\lfloor m/2\rfloor$. For $1\le k\le\ell$, let $V_k$ have rows
$\boldsymbol u_i=(p_{i+j})_{0\le j<\ell}$, $0\le i<k$.
If $V_k$ has full row rank, integrality of $\det(V_kV_k^\top)$ and
Hadamard's inequality give
\begin{equation}\label{eq:tr-minor}
 \begin{aligned}
 1\le\operatorname{vol}(V_k)
 &\le\|\boldsymbol u_0\|_2
      \prod_{i=1}^{k-1}\|\boldsymbol u_i-b\boldsymbol u_{i-1}\|_2\\
 &\le\ell^{k/2}(vb^{\ell-1}+\mathrm e^{-am})
       \bigl((1+b)\mathrm e^{-am}\bigr)^{k-1}\\
 &\le\exp\bigl(m(t+\log b-ak/2)\bigr).
 \end{aligned}
\end{equation}
Thus every such $k$ satisfies $k\le 2(t+\log b)/a<\ell/2$ for sufficiently
small $c$ and large $m$.

Since $V_\ell$ is singular and $p_0\ne0$, Lemma~\ref{lem:sep-hankel}
gives a primitive polynomial $P$ of degree $s$ satisfying the required
relation, with $1\le M(P)^{\ell-s}\le\operatorname{vol}(V_s)$.
Factor $P=\pm\prod_R R$ into primitive irreducibles with positive
leading coefficients, counted with multiplicity, and put
$S=\sum_R\operatorname{size}(R)$.
By \eqref{eq:tr-minor} and $\|R\|_1\le2^{\deg R}M(R)$,
\[
 \begin{aligned}
 h(P)
 &\le\sum_R h(R)\le S\\
 &\le(1+\log 2)s+\log M(P)\\
 &\le(1+\log 2)s+\frac{m(t+\log b-as/2)}{\ell-s}\\
 &\lesssim_b t.
 \end{aligned}
\]

Taking $K=K(b)$ such that $S\le Kt$, we conclude that
\[
 \begin{aligned}
 \max_R\frac{-\log|R(b)|}{\operatorname{size}(R)}
 &\ge\frac{-\log|P(b)|}{S}\\
 &\ge\frac{mt-h(P)}{S}\\
 &\ge\frac mK-1\ge\frac{m}{2K}.
 \end{aligned}
\]
A maximizing factor satisfies \eqref{eq:tr-factor}, since
$1\le\operatorname{size}(R)\le S\le K(a+cm)$.
\end{proof}

\begin{proof}[Proof of Proposition~\ref{prop:tr-separation}]
Let $a,K$ be as in Lemma~\ref{lem:sep-factor} and fix a sufficiently
small $c_b>0$ with $2K^2c_b<1$. Suppose the conclusion fails for
$c_b$. By symmetry, for each large $m$ we may choose $R_m$ as in
that lemma with $c=c_b$.

We show that $(R_m)$ is eventually constant. If $R_m\ne R_{m+1}$,
denote them by $P,Q$ so that $|P(b)|\ge|Q(b)|$.

Put $r=\deg P$, $s=\deg Q$ and $N=r+s$. Let $C_0,\ldots,C_{N-1}$
be the columns of the Sylvester matrix of $P,Q$ in order of increasing
degree, and put $C=\sum_{j=0}^{N-1}b^{j+1-N}C_j$.
By expansion along the last column and Hadamard's inequality,
\[
 \begin{aligned}
 1\le|\operatorname{Res}(P,Q)|
 &=|\det(C_0,\ldots,C_{N-2},C)|\\
 &\le N\mathrm e^{sh(P)+rh(Q)}\|C\|_\infty\\
 &=N\mathrm e^{sh(P)+rh(Q)}
      \max\{b^{-r}|P(b)|,b^{-s}|Q(b)|\}\\
 &\le\mathrm e^{\operatorname{size}(P)\operatorname{size}(Q)}|P(b)|,
 \end{aligned}
\]
where $N\le1+rs\le\mathrm e^{rs}$. Hence, by \eqref{eq:tr-factor},
\[
 \frac{m}{2K}
 \le\frac{-\log|P(b)|}{\operatorname{size}(P)}
 \le\operatorname{size}(Q)
 \le K(a+c_b(m+1))<\frac{m}{2K}.
\]

Thus $R_m=R$ for all sufficiently large $m$. By \eqref{eq:tr-factor},
$|R(b)|\le\mathrm e^{-m/(2K)}\to\nobreak0$, contrary to the
transcendence of $b$.
\end{proof}

\medskip
\noindent\textbf{Use of generative AI.}
The author developed the overall proof strategy in collaboration with
generative AI, which provided a preliminary proof of the Assouad dimension
formula. The author retained the following elements from that proof.
\begin{itemize}[leftmargin=*,itemsep=0pt]
\item \textbf{Lemma~\ref{lem:zero-entropy}\,\refpart{(i)}.}
The choice of a cut ensuring $H_\eta(\mathcal C)<\infty$.
\item \textbf{Proposition~\ref{prop:alg-slope}.}
The martingale argument for the almost sure identity
$\max_H\sigma_B(H)=1$.
\item \textbf{Lemma~\ref{lem:alg-span}.}
The simultaneous recurrence argument separating the weighted homogeneous
components of a polynomial.
\item \textbf{The \hyperref[eq:alg-split-graph]{Fact} preceding
Lemma~\ref{lem:mag-local}.}
The use of Taylor coefficients of weight at most $\delta$ as additional
graph coordinates.
\item \textbf{Lemmas~\ref{lem:alg-magnifications} and~\ref{lem:cp-components}\,\refpart{(ii)}.}
The construction and ergodic decomposition of a joint limiting distribution
under dyadic magnification with $\sigma_B$ held fixed.
\end{itemize}
The author substantially reworked the preliminary proof and developed
the variational principle for zero sets on both $K_b$ and $K_b^+$
(Theorem~\ref{thm:geometric-variational}), the conditional dimension
formula for arbitrary ergodic measures (Theorem~\ref{thm:sharp}), and
the rigidity and sharp stability results for the maximizing measure
(Theorem~\ref{thm:C}). The author also extended the geometric analysis
to the Hausdorff and lower dimensions and the Assouad and lower spectra
(Theorem~\ref{thm:graph-dimensions}).

\end{document}